\documentclass[11pt,reqno,letterpaper]{amsart}
\usepackage[T1]{fontenc}
\usepackage{lmodern}
\usepackage[textwidth=6.25in,textheight=9.0in,headheight=14pt,
            headsep=18pt,centering]{geometry}
\usepackage{amsmath,amssymb,mathtools}
\usepackage{microtype,booktabs,enumitem,needspace}
\usepackage{xcolor}
\definecolor{linkblue}{HTML}{174460}
\usepackage[colorlinks,linkcolor=linkblue,citecolor=linkblue,
            urlcolor=linkblue,bookmarksnumbered,bookmarksdepth=2,
            pdfdisplaydoctitle]{hyperref}
\hypersetup{pdftitle={On the Coleman\textendash Oort conjecture},
            pdfauthor={Jiaming Chen},pdflang={en},
            pdfsubject={Shimura subvarieties and the Torelli locus},
            pdfkeywords={Coleman\textendash Oort conjecture, Torelli locus,
                         Shimura curve, Hodge theory, Koszul cohomology}}
\usepackage{bookmark}
\usepackage[capitalise,noabbrev]{cleveref}
\setlist{itemsep=2pt,topsep=5pt,parsep=0pt}
\allowdisplaybreaks[2]
\numberwithin{equation}{section}
\newtheorem{theorem}{Theorem}[section]
\newtheorem{proposition}[theorem]{Proposition}
\newtheorem{lemma}[theorem]{Lemma}
\newtheorem{corollary}[theorem]{Corollary}

\newcommand{\CC}{\mathbb C}
\newcommand{\RR}{\mathbb R}
\newcommand{\QQ}{\mathbb Q}
\newcommand{\ZZ}{\mathbb Z}
\newcommand{\PP}{\mathbb P}
\newcommand{\OO}{\mathcal O}
\newcommand{\HH}{\mathcal H}
\newcommand{\TT}{\mathcal T}
\newcommand{\AAc}{\mathcal A}
\newcommand{\MM}{\mathcal M}
\newcommand{\ii}{\mathrm i}
\DeclareMathOperator{\Sym}{Sym}
\DeclareMathOperator{\im}{Im}
\DeclareMathOperator{\re}{Re}
\DeclareMathOperator{\rk}{rk}
\DeclareMathOperator{\ord}{ord}
\DeclareMathOperator{\tr}{tr}
\DeclareMathOperator{\ev}{ev}
\DeclareMathOperator{\id}{id}
\DeclareMathOperator{\diag}{diag}
\DeclareMathOperator{\SL}{SL}
\DeclareMathOperator{\Lie}{Lie}
\DeclareMathOperator{\MT}{MT}
\DeclareMathOperator{\Res}{Res}
\newcommand{\Ad}{\mathrm{ad}}
\newcommand{\der}{\mathrm{der}}
\newcommand{\PGL}{\mathrm{PGL}}
\newcommand{\ltitle}[1]{%
  \par\smallskip\needspace{3\baselineskip}\noindent\textit{#1.}\enspace}

\title{On the Coleman--Oort conjecture}
\author{Jiaming Chen}
\date{}

\begin{document}
\begin{abstract}
We prove that for $g\ge 1000$ no positive-dimensional special
subvariety of $\mathcal A_g$ is generically contained in the
locus of Jacobians of smooth curves. We first treat Shimura curves.
If the lift through the Torelli map is unramified in the interior,
two cohomology classes constructed from the relative Abel map
give an upper bound of four for the moving rank and of $21$ for
the genus. At a ramification point we use the expansion of the
period map to bound the unitary rank. A comparison of degrees
using canonical Koszul cycles then excludes ramification for
$g\ge 1000$. Finally we show that a special subvariety as above
contains a Shimura curve meeting the smooth Torelli locus in the
same genus. The Andr\'e--Oort theorem gives finiteness of smooth
curves with CM Jacobian in each genus $g\ge 1000$.
\end{abstract}
\vspace*{-10pt}
\maketitle
\raggedbottom

\vspace{-14pt}
\pdfbookmark[1]{AI disclosure}{ai-disclosure}
\begingroup
\footnotesize
\noindent\textsc{AI disclosure.}\enspace
Most of this manuscript, including substantial parts of the
mathematical argument, was generated by GPT-6.3 Astra. A first
draft of the proposed proof was obtained by Sunday, 13 December 2026.
I intend to provide a revised version very soon. Given the haste
with which this preliminary version has been prepared, the
contributions of others may not have been adequately attributed
or acknowledged. I sincerely apologize for any such omissions and
welcome corrections.

In these uncertain times, I increasingly question the meaning of
mathematical priority. Yet, as someone who still hopes to make a
life in mathematics, I find myself unable to disregard it. I wish
I knew how better to navigate this tension.
\par
\endgroup

\section{Introduction}\label{intro}

Let $\MM_g$ be the moduli space of smooth projective curves of
genus $g\ge2$ over $\CC$, and let $\AAc_g$ be the moduli space of
principally polarized complex abelian varieties of dimension $g$.
Write
\[
 j_g:\MM_g\longrightarrow\AAc_g,\qquad
 \TT_g^\circ=j_g(\MM_g),\qquad \TT_g=\overline{\TT_g^\circ}
     \ \subset\AAc_g .
\]
A subvariety of $\AAc_g$ is \emph{generically contained in the
smooth Torelli locus} if it lies in $\TT_g$ and meets $\TT_g^\circ$.
Indeed $\TT_g^\circ$ is open in $\TT_g$. A stable limit over an abelian
variety has compact type, and its Jacobian is the polarized product
of the Jacobians of its positive-genus components. A stable tree
with only one such component is smooth, and a smooth Jacobian is
indecomposable.

Coleman's finiteness question for curves with complex multiplication
and Oort's formulation in terms of special subvarieties are related
by the Andr\'e--Oort theorem. We use \emph{special subvariety} in
the sense of Shimura data, including Hecke translates, and call
a one-dimensional special subvariety a Shimura curve. We refer to
\cite{MO} for the history of the problem and these conventions.
Our main result gives an explicit genus threshold.

\begin{theorem}\label{CO}
For every $g\ge1000$ there is no positive-dimensional special
subvariety of $\AAc_g$ generically contained in the smooth Torelli
locus.
\end{theorem}

\begin{corollary}\label[corollary]{CM}
For each fixed $g\ge1000$, only finitely many smooth complex curves
of genus $g$, up to isomorphism, have Jacobian of CM type.
\end{corollary}
\begin{proof}
By Torelli, infinitely many such curves would give infinitely many
distinct special points of $\AAc_g$ in $\TT_g^\circ$.
By Andr\'e--Oort for $\AAc_g$ \cite{AO}, the irreducible components
of their Zariski closure are special. At least one component has
positive dimension, and it meets $\TT_g^\circ$ by density.
This contradicts \cref{CO}.
\end{proof}

The effectivity concerns the genus threshold. We obtain no
estimate for the cardinality or heights of the CM points in a
fixed genus.

\subsection{The two theorems}
We separate the problem of bounding the genus on a Shimura
curve from that of finding such a curve in a given special
subvariety. The second problem admits a solution uniform in $g$.

\begin{theorem}[Shimura curves]\label{main}
If a Shimura curve in $\AAc_g$ is generically contained in the
smooth Torelli locus, then $g<1000$.
\end{theorem}

\begin{theorem}[Reduction in fixed genus]\label{red}
Let $g\ge2$. Every positive-dimensional special subvariety
$Z\subset\TT_g$ meeting $\TT_g^\circ$ contains a Shimura curve
meeting $\TT_g^\circ$.
\end{theorem}

\begin{proof}[Proof of \cref{CO}]
Apply \cref{red} to $Z$. The resulting curve lies in $\TT_g$ and
meets $\TT_g^\circ$, so \cref{main} gives $g<1000$.
\end{proof}

\ltitle{Background}
The genus hypothesis in \cref{main} is essential.
For example, the smooth projective models of
\[
             y^9=x(x-1)(x-\lambda),\qquad \lambda\ne0,1,
\]
have genus seven by Riemann--Hurwitz. Their Jacobians trace an open
subset of a Shimura curve in $\AAc_7$ from Moonen's list of cyclic
covers \cite{MoonenCyclic}. The four local monodromies of the
cover are $1,1,1,6$ in $\ZZ/9$.

Our starting point for the curve problem is the splitting of the
weight-one variation on a Shimura curve \cite{Sat,VZ}. The
relation between this splitting and the geometry of a family of
curves is central to the work of Lu and Zuo, in particular to
their treatment of the hyperelliptic locus \cite{LZ}. We distinguish two cases according to whether the lift to
curve moduli ramifies. When the general curve is hyperelliptic,
the lift is unramified over the interior.

For the higher-dimensional problem, Hain \cite{Hain} studied the
obstructions to lifting locally symmetric families of Jacobians
to families of curves. Moonen \cite{Moonen} reduced the
Coleman--Oort problem to three cases. Our fixed-genus reduction
uses the geometry of a compact-type fiber to analyze a minimal
Shimura surface, whose universal cover is a ball or a bidisk.

\subsection{The curve argument}
A Shimura curve carries a weight-one variation with a moving part
and a unitary part. Denote their ranks in the Hodge bundle by
$r$ and $u$, so $g=r+u$. The moving part is a tensor product
of the standard variation on a disk with an orthogonal local system.
The inverse of Torelli at level can require a double cover of this
disk quotient. We work on the base of that lift, with a semistable
family $f:S\to B$. We call the points over the open Shimura curve
\emph{interior} points. In particular a singular fiber of compact
type can occur in the interior.

The key local fact is an exact formula. In graph coordinates centered
at an interior point, the period map is
\[
                      t\longmapsto t^e P ,
\]
where $P$ is a symmetric partial isometry of rank $r$, and $e=1$ or
$2$ according as the lift is unramified or ramified. The two
cases call for different uses of this formula. In both we use
$g\le5r+2$, obtained by applying Clifford's inequality to the
moving linear series in \cref{sec:setup}.

\ltitle{An unramified lift}
Assume first that there is no interior ramification. The
uniformizing local system on the base then gives a way to test
the second exterior power of the Betti derivative of the relative
Abel map. One projection of this exterior power has coefficients
in the symmetric square of the standard two-plane. We show in
\cref{sec:vertical} that its class is represented by divisors in
the fibers. Its square can therefore be computed from the periods
on the two sides of each interior node. A second projection has
orthogonal coefficients. In \cref{sec:currents} we apply Hodge
index to its trace-zero part and compute the correction at the
cusps. Combining the two calculations gives a sum over nodes.

\needspace{5\baselineskip}
The period block across an interior node has rank one by
\cref{sec:necks}. As a result each such node contributes strictly
positively to the sum if $r>4$, whereas Hodge index makes the sum
nonpositive. We obtain $r\le4$ and $g\le21$, with the stronger
bounds $r\le3$ and $g\le16$ in the presence of a cusp
(\cref{th:unram}). A genus-two example in \cref{example}
illustrates both contributions.

\ltitle{A ramified lift}
Here the vanishing of the first period derivative is decisive.
The central involution acts by $-1$ on homology. In particular,
each component of genus at least two is hyperelliptic. We exploit
the vanishing of all period coefficients of order greater than
two in three steps.
\begin{enumerate}
\item
The rank-one blocks across the nodes restrict the shape of the
dual tree (\cref{sec:path}). On a component of genus $h$ the
first deformation is a functional on binary forms. Its least
support length $a$ measures how many jets on the hyperelliptic line
are needed to represent it. We relate $a$ to the rank of the
period block on the component in \cref{sec:local}.
\item
The $u$ independent differentials with constant periods have
single-valued primitives in each positive order of their expansions.
Relations between these primitives bound $u$ when $a$ is large
(\cref{p:prim}). For small $a$, interpolation of jets gives
test differentials for the higher period coefficients
(\cref{p:sparse}). Together these arguments show that for
$g\ge1000$ every ramified fiber consists of one hyperelliptic
component, possibly with elliptic tails, and $u<0.061g$
(\cref{branch}).
\item
To exploit this large moving rank, we estimate degrees using
Koszul cycles on a $(2p+1)$-dimensional subsystem of the
canonical series. At a branch a limiting cycle must satisfy
both the product relation and its first derivative.
\Cref{sec:cycles} estimates the dimension of this space by
specialization to a pair of polynomial spaces and a Wronskian
calculation. In \cref{sec:compare} we filter the cycles
by the number of moving entries in the exterior power.
In \cref{sec:degree} we use this filtration to obtain a degree
inequality incompatible with the logarithmic surface inequality
\eqref{bmy}. This proves \cref{th:ramification}, the step that
determines our genus threshold.
\end{enumerate}

The comparison can be seen most simply when every interior
fiber is smooth. Let $\mu$ be the slope of the moving summand
and $b$ the number of branch points. The surface inequality
then gives a lower bound for $2b/\mu+\delta_c/(g\mu)$, where
$\delta_c$ counts nodes at the cusps. The degree calculation
gives an upper bound for a different linear combination of the
same two quantities. The dimension estimate on the cycles
makes the two bounds incompatible. For singular interior
fibers one must also compute the contribution of the elliptic
tails to each bound. These contributions are recorded in
\cref{deginequalities} and its proof.

\subsection{The reduction}
The proof of \cref{red} begins on page~\pageref{min}.
It can be read independently of the genus estimates. From the
curve argument it needs only the sign of a Torelli lift and
the first terms of the plumbing expansion
(\cref{sign,sec:cross}). We follow the approach of
\cite[\S\S1--6]{note}, especially the construction of the graph
of shortest paths in a stable tree at a CM point. We give the
argument for every $g\ge2$.

Assuming a minimal example has dimension greater than one, we
first show in \cref{min} that it is a compact surface containing an
isolated decomposable point. An extension argument in Teichm\"uller
space is useful here. At that point the mixed blocks of the period
derivative determine a graph on the indecomposable factors.
\Cref{periods} uses this graph to find a factor of dimension at
most two. In the ball case this is incompatible with the Galois
action on the weights at the CM point (\cref{ball}). In the bidisk
case we use the two conjugate tangent directions to construct a
rational subrepresentation of dimension six, and show that the
quaternionic structure precludes it (\cref{cliques,tree}).

\clearpage
\tableofcontents

\bigskip
\pdfbookmark[1]{Notation for the curve argument}{notations}
\begin{center}
\textsc{Notation for the curve argument}
\end{center}
\begingroup
\small
\renewcommand{\arraystretch}{1.2}
\noindent\begin{tabular*}{\linewidth}{@{}l@{\extracolsep{\fill}}p{0.616\linewidth}r@{}}
\toprule
$B^\circ,\ \Sigma$ & Interior of the lifted base $B$ and its set of cusps & \cref{sign}\\
$e,\ b$ & Local degree of the sign lift and number of interior branches & \eqref{graph}, \eqref{degrees}\\
$E=A\oplus U$ & Hodge bundle with moving and unitary summands & \eqref{degrees}\\
$r,\ u,\ \mu$ & Ranks of $A$ and $U$, and slope of $A$ & \eqref{degrees}\\
$\kappa,\ \delta_f,\ \delta_c$ & Relative canonical square and node counts in the interior and at the cusps & \cref{surfacebounds}\\
$P$ & Direction of the period disk in graph coordinates & \eqref{graph}\\
\midrule
$\varepsilon,\ T^0$ & Normalized Betti derivative of the Abel map and its trace-zero $(1,1)$-form & \eqref{bettiT}\\
$H_p$ & Gram matrix on one side of an interior node $p$ & \cref{sec:vertical}\\
\midrule
$h,\ n,\ S_m$ & Component genus, $h-1$, and binary forms of degree $m$ & \cref{sec:local}\\
$\eta,\ D_0,\ a$ & Odd first deformation, a least supporting divisor and its degree & \cref{sec:local}\\
$w_0$ & Number of distinct hyperelliptic branch values in $D_0$ & \cref{p:prim}\\
$Q$ & Diagonal block of $P$ on the component & \cref{metric}\\
\midrule
$p,\ k,\ N$ & Exterior degree, $2p+1$, and $\binom{2p}p$ & \cref{p:cycles}\\
$\beta,\ \theta$ & $p/(4p-2)$ and $1/2-\beta$ & \cref{sec:cycles}\\
$h,\ d$ & Central genus and number of elliptic tails of a star & \cref{sec:compare}\\
$D,\ D'$ & Dimension of the cycles and sum of filtered dimensions, both divided by $N$ & \cref{filtered}\\
$\rho,\ \tau,\ s$ & $b/\mu$, $u/g$, and mean number of tails per branch divided by $g$ & \cref{deginequalities}\\
\bottomrule
\end{tabular*}
\endgroup
\clearpage

\section{The period disk and the curve family}\label{sec:setup}
We begin the proof of \cref{main}. Fix a Shimura curve
generically contained in $\TT_g^\circ$, where $g\ge2$.
We pass to finite covers to obtain a family of curves.
For the estimates below it matters which covers can ramify
over the open Shimura curve.

\subsection{The variation on the disk}\label{variation}
We use the description of Shimura subvarieties
of Siegel space in \cite{Sat,Milne,MO}.
Take the normalization of the Shimura curve at neat level.
Its open part $B_0^\circ$ is an arithmetic quotient of the upper
half-plane. The map to Siegel space upstairs is a totally
geodesic holomorphic embedding. Write $G_1$ for the
noncompact simple factor of the derived group acting on the
disk, using its simply connected form $\SL_2(\RR)$.
The weight-one variation on the disk is an orthogonal
symplectic sum
\begin{equation}\label{disc}
 \HH=\HH_A\oplus\HH_U,\qquad
 \HH_A=L\otimes W,\qquad \dim_\RR W=r .
\end{equation}
Here $L$ is the standard symplectic two-plane, varying with
the upper half-plane coordinate $\tau$, $W$ is real orthogonal
of Hodge type $(0,0)$ and $\HH_U$ has constant complex structure
and metric in flat coordinates. We identify real homology
and cohomology by the polarization when discussing their
symplectic representations, using the weight-one convention
for cohomology.

To verify \eqref{disc}, restrict to the maximal compact circle
in $G_1$. Only the standard and trivial representations can occur. The adjoint action of the Hodge circle
on the tangent has weights $2,-2$, so on the standard
plane the weights are $1,-1$. An irreducible of highest weight $m$ has
$m+1$ distinct circle weights, and the commuting part of the
Hodge homomorphism acts on multiplicities. In particular on an individual
multiplicity weight the $m+1$ weights are shifted
together and one must have $m\le1$. On a standard
constituent both Hodge weights occur, leaving just type zero on
the multiplicity. Polarization gives its positive metric.

After a finite cover the standard system can be taken on the quotient.
To see this, take the inverse image of the uniformizing
lattice in $\SL_2(\RR)$. The ring generated by the
entries of a finite generating set is of finite type
over $\ZZ$ and admits a map to a finite field of odd
characteristic, by specialization after inverting two.
The kernel of the resulting group homomorphism has
finite index and contains no matrix of trace $-2$.
It maps isomorphically to its image in the projective
lattice and all its peripheral elements are unipotent.

Take also unipotent monodromy at the cusps on the
original integral variation, by level change. Since
the monodromy of $L$ there is unipotent, the
orthogonal or unitary systems $W$ and $\HH_U$
have unipotent, hence trivial, local monodromy.
They extend as flat bundles across the cusps.

At a point of the disk write the nearby holomorphic space
as a graph from $H^{1,0}$ to $H^{0,1}$ in a flat marking.
Identify the latter with the dual of $H^{1,0}$ by polarization.
In orthonormal coordinates the graph is $\zeta P$ for a disk
coordinate $\zeta$ centered at the point, where $P$ is
symmetric with $r$ singular values one and the rest zero.
Indeed use the Cayley coordinate in the standard two-plane in
\eqref{disc}. We call $r$ the rank. The kernel consists
exactly of the classes that remain holomorphic under flat
transport. In a real orthonormal basis of $W$ the corresponding
orthonormal holomorphic sections on the moving summand give
a Takagi basis of $P$ up to common phase.

\subsection{Level, sign and reduction}\label{sign}
For the sign of a Torelli lift and stable reduction see
\cite{Hain,DM,ACG}. Over the smooth Jacobians, pull back the
Torelli map at full symplectic level $N\ge3$ and take a component
of the normalization dominating $B_0^\circ$. We call the resulting
map the \emph{sign lift}. Its degree is at most two. The two
choices differ by negating the level marking on the curve
and agree at hyperelliptic curves, by strong Torelli. Over the
nonhyperelliptic locus these two choices give a local
covering by infinitesimal Torelli and properness over
indecomposable Jacobians. Properness follows by taking the
stable compactification with level and the extension of Torelli
to the Satake compactification. A
stable curve over a smooth Jacobian is of compact
type with just one positive-genus component, hence
is smooth by stability. In the generically
hyperelliptic case use the single choice.
Complete the resulting base to a curve $B$, and write
$\Sigma$ for the reduced inverse image of the cusps,
$B^\circ=B\setminus\Sigma$. We can arrange a family
$f:S\to B$ with stable model and with $S$ the relatively
minimal regular semistable model. The only possible
ramification in $B^\circ$ over $B_0^\circ$ is the
simple ramification of the sign lift.

\ltitle{The local model}
We give the argument in a form that applies to any disk of
principally polarized abelian varieties whose fibers on the
punctured disk are smooth Jacobians. This applies also to
analytic arcs. Indeed, pull back the proper extended Torelli
map to the disk. Over the punctured disk the dominating reduced
components are finite, so the closure on each dominating
irreducible component is a proper analytic curve over the disk.
After normalization and a finite change of parameter one
obtains the stable family, using a local finite quotient chart
at the limiting stable curve if necessary.
The limit is of compact type by good reduction of the Jacobian
and the monodromy formula.
The stabilizer of a compact-type stable curve acts faithfully
on homology. Indeed, trivial action fixes every positive-genus
component, hence every vertex and edge of the tree since
each leaf has positive genus. Automorphisms of a component of
genus at least two act faithfully on its homology. On each
elliptic component a mark removes translations, and the
rational components are stable. Thus a stable reduction
after a local cyclic cover descends once the homology
monodromy is trivial. Equivalently, the level stack on the
compact-type locus has trivial stabilizers, since a finite
order integral matrix trivial at that level is the identity.
On the lifted punctured disk homology monodromy is trivial,
as the Jacobian with its level marking extends.

At a branch point the involution of the sign lift identifies
the two marked curves by reversing the homological marking.
It extends to the stable model by separatedness and acts by
$-1$ on the central homology. Indeed, relative to the pulled-back
abelian scheme the two identifications of the Jacobian differ
by negation on the punctured disk, hence also at the center.

In particular, on our Shimura curve we can choose a parameter
$t$ in which the graph at any interior point is
\begin{equation}\label{graph}
                         t^e P,\qquad e=1\ \text{or}\ 2 ,
\end{equation}
where $e=2$ precisely at a branch. In that case we have
equivariance over $t\mapsto-t$. This description allows the
first derivative in curve moduli to vanish.

\ltitle{Covers at the cusps}
Before the sign lift we may take finite covers unramified
on the interior with arbitrarily divisible peripheral
degrees, to get stable reduction at the cusps and remove
any residual finite signs. Indeed, if there are $q\ge2$
cusps, map their loops to the standard generators of
$(\ZZ/N)^{q-1}$ and the negative of their sum, and map the
handle generators to zero. With just one cusp the base has
a handle. Send its first pair of generators to the elementary
upper unitriangular matrices $I+E_{12},I+E_{23}$ of size
three modulo $N$, and the remaining handle generators
to the identity. The peripheral image has order $N$
by the commutator relation. In both cases one uses
the cover associated to the kernel. As the log canonical
degree is positive, Riemann--Hurwitz also allows us to
assume that the genus of $B$ is at least two.

\subsection{The Hodge bundle and the slope estimate}
Write $b$ for the number of interior ramification points of
$B^\circ\to B_0^\circ$. Put
\begin{equation}\label{degrees}
  2\mu=\deg\Omega^1_B(\log\Sigma)-b,\qquad
  E=f_*\omega_f=A\oplus U,\qquad u=g-r .
\end{equation}
The two parts $A,U$ come from \eqref{disc}. They have ranks $r,u$
and are semistable of slopes $\mu>0$ and $0$, respectively,
also after finite pullback with slopes scaled by the degree. Indeed the positive line in the
standard variation on the original base squares to the
log canonical line by its Higgs isomorphism as in \cite{VZ}, and is
tensored with a unitary multiplicity. The assertion at
cusps follows also by using periods $1,\tau$ with
$\tau=(\log q)/(2\pi\ii)$ in a cusp coordinate after
rescaling the frame. The Deligne extension gives the Hodge
bundle of the semistable family by the semistable
comparison theorem \cite{PS} and commutes with the
pullbacks here, with unipotent cusp monodromy.
Riemann--Hurwitz in logarithmic form gives \eqref{degrees}. The
semistability follows from the flat unitary metrics on the
multiplicity bundle and on $U$.

Put $K=c_1(\omega_f)$, $\kappa=K^2$, and write $F$ for a
fiber. Let $\delta$ count the nodes on the regular model.
Thus a node with parameter of order $m$ on the stable model
counts $m$ times. Write $\delta_c$ for the contribution at
cusps and $\delta_f=\delta-\delta_c$ for the interior contribution.

\begin{proposition}\label[proposition]{surfacebounds}
The following identities and inequalities hold on the regular model.
\begin{equation}\label{rmin}
             12r\mu=\kappa+\delta,\qquad
             \kappa\ge(2g+2r-4)\mu,\qquad g\le5r+2 .
\end{equation}
If at least one fiber is singular, then $g<5r+2$.
\end{proposition}
\begin{proof}
The equality is the relative Noether formula \cite{Mum}.
For the inequality we use the moving divisor argument of
\cite[Proposition 3]{note}. First $K$ is nef. Its vertical degrees are nonnegative
by relative minimality and semistability of the fibers.
On the normalization of a horizontal curve, evaluation
from the pullback of $E$ has generically nonzero image
in the restriction of $K$, giving nonnegative degree
by \eqref{degrees}.
Remove the fixed divisor from the image of $f^*A$ in
$\omega_f$, writing $K=Z+M$. Then $M-\mu F$ is nef.
On a horizontal curve use semistability after finite pullback
to its normalization, and on vertical components use
generation at the generic point. On a general smooth
fiber $M$ is subcanonical with at least $r$ independent
sections. Hence $MF\ge2r-2$ by Clifford's inequality.
As $K-\mu F=Z+(M-\mu F)$, we have
$(M-\mu F)(K-\mu F)\ge0$. Thus
\[
  K^2\ge KM\ge\mu(KF+MF)\ge (2g+2r-4)\mu ,
\]
which proves \eqref{rmin}. If a fiber is singular, then $\delta>0$
and the last inequality in \eqref{rmin} is strict.
\end{proof}

\subsection{The logarithmic surface inequality}
The following variant will be important when comparing degrees
in \cref{sec:degree}.

\begin{proposition}\label[proposition]{surfacebmy}
Let $e_1$ count any collection of pairwise disjoint smooth elliptic
tails in unramified interior fibers, attached at nodes of thickness
one. Let $e_2$ count any collection of exceptional curves over nodes
of thickness two at interior branches. Then
\begin{equation}\label{bmy}
 12r\mu-4(g-1)\mu
 \ \le\ (2g-2)b+4\delta_f+\delta_c-e_1-\tfrac92 e_2 .
\end{equation}
\end{proposition}
\begin{proof}
First put the
reduced cusp fibers in the log boundary. The log square and
open Euler number are then
\[
  \kappa+2(2g-2)(2\mu+b),\qquad (2g-2)(2\mu+b)+\delta_f .
\]
Add the indicated elliptic tails to the boundary, increasing
the square by one each by adjunction and preserving the Euler
number. Contract the indicated $(-2)$-curves to ordinary
double points, which is crepant and replaces Euler number
two by orbifold Euler number $1/2$. Apply the log orbifold
Bogomolov--Miyaoka--Yau inequality (in the form for log
canonical surfaces of Langer \cite{Lag}). The pair is log canonical,
and the log canonical class is nef and big. Indeed before adding
the tails it is the sum of $K$ and the pullback of the log
canonical class on the base, and its intersection with each
added tail becomes zero by adjunction. We get
\[
  \kappa+2(2g-2)(2\mu+b)+e_1
   \le 3\big((2g-2)(2\mu+b)+\delta_f-\tfrac32 e_2\big).
\]
Substitution of \eqref{rmin} gives \eqref{bmy}.
\end{proof}

\section{Plumbing and mixed period blocks}\label{sec:necks}
We analyze \eqref{graph} in the stable model. We give the
coefficient conventions explicitly, since several higher
coefficients will be needed. All expansions can be taken
modulo an arbitrarily high fixed power of $t$. For
background on plumbing and variational formulas see
\cite{ACG,HN}. We use projection to a fixed complex
Lagrangian for normalization and give the coefficient
rules in that convention.

\subsection{The weighted tree}\label{weighted}
The dual graph of the stable fiber at an interior point is a
tree. Call a vertex \emph{positive} if its component has positive
genus, and call a rational component a sphere. The marks on a
component are the preimages of nodes on its normalization.
The \emph{thickness} of a node is the order $m$ of its smoothing
parameter. Give the corresponding edge length $m$.
The block between positive-genus components at distance $d$ is
$O(t^d)$. One way to see this is to use independent plumbing parameters.
The block vanishes identically on each of the separating divisors
on its path, so is divisible by the product of their parameters.
If the graph on the positive-genus vertices joining pairs at distance
at most $e$ were disconnected, then $P$ would be block diagonal
in a nontrivial partition of the central integral symplectic summands.
The graph chart would give a product of principally polarized abelian
varieties throughout the disk, impossible for a smooth Jacobian by
irreducibility of its theta divisor.
Thus for $e=1$ all vertices have positive genus and all edges length one.
For $e=2$ the involution preserves every vertex since it acts by $-1$
and rational vertices are stable. On every positive-genus component
it is a hyperelliptic involution (negation up to translation in genus
one) with all node marks fixed. It is the identity on rational components.
The smoothing parameter has character the product of the two tangent
characters. Thus positive-positive edges have length two, rational
vertices are nonadjacent, and their incident edges have length one,
by parity and connectivity. More explicitly, two adjacent
rational vertices would separate positive vertices at
distance at least three. A rational vertex itself has
valency at least three. In either case a step between consecutive positive
vertices in a simple path has total length $e$, even if it
goes through a sphere. At a smooth branch point the action
on homology requires the central curve to be hyperelliptic.

\subsection{Normalized differentials and crossings}\label{sec:cross}
Use a partial normalization at a node and plumb
pointed families on the two sides with $zw=q(t)$.
The pointed families may include other nodes being
smoothed. We refer to the family obtained on a side,
with a marked disk in place of its open neck, as
the capped side.

We specify the freedom in this description. For
the central stable curve $X$ with components $C_i$
and divisors of marks $D_i$, the tangent space $T$
to deformations has the standard exact sequence
\[
 0\longrightarrow\bigoplus_i H^1(C_i,T_{C_i}(-D_i))
 \longrightarrow T\longrightarrow
 \bigoplus_{p\ \mathrm{node}}T_{p^+}C_{i^+}
                       \otimes T_{p^-} C_{i^-}
 \longrightarrow 0 .
\]
This follows from the local-to-global sequence for
$\operatorname{Ext}^1(\Omega^1_X,\OO_X)$, since the
local deformation of a node has the single parameter
$zw=q$. There is no obstruction in degree two.
The pointed-component deformations supply the kernel,
and independent plumbings with any prescribed relative
coordinates supply the last term. Thus a family of
these plumbings is versal. One can first deform the
components with all marks, or first group subtrees
and then use relative coordinates on the resulting
pointed families. This last option permits a coordinate
made by integrating a normalized differential on a
whole capped side.

Equivalently one can work successively modulo powers
of $t$. Given a description through order $j-1$,
the difference between two lifts through order $j$
is a tangent vector in this sequence. Choose the node
parameters first, then correct the pointed-component
deformations. All corrections can be made in order
$j$ alone. The same holds with the involution since
one can project each correction to the required
eigenspace. The pointed-coordinate choices at the
sections may themselves be made equivariantly by
averaging with the central tangent character. We use
only finite jets in these constructions.

\ltitle{The coefficient rule}
For each side let $H_a$ be the row of coefficients of
$z^{a-1}dz$ in its holomorphic differentials normalized to have prescribed
projection to the central holomorphic summand. Let $B_{ab}$ be the
regular coefficient of index $a$ of a second-kind differential with
principal primitive $z^{-b}$ and zero holomorphic projection.
These coefficients are holomorphic in the other parameters. Indeed
one can solve for the prescribed differentials using the relative
dualizing sheaf with a pole at the marked section, the residue theorem,
and invertibility of the projection at the origin. On a compact-type
fiber there are no residues at the nodes in this construction.
More explicitly, on a connected capped curve of
arithmetic genus $h'$ the dualizing sheaf with
a pole of order at most $b+1$ at the distinguished
smooth point has vanishing $H^1$, by duality.
Its $h'+b$ sections give every principal differential
part with residue zero, since the kernel has dimension
$h'$. The $h'$ remaining choices are fixed by the
holomorphic projection. Periods of the forms with
poles can be computed on handle cycles away from
nodes and marks, with no ambiguity from small circles
because all residues vanish. This proves holomorphic
dependence across the other separating nodes too.
In using the bilinear relations an output of a
second-kind correction with this normalization pairs
the same way with a central holomorphic input and its
normalized deformation. Their difference and the
output have cohomology in the same fixed complementary
Lagrangian. Thus the residues can be computed with
the actual deformed $H_a$.

The transfer of an incoming regular differential coefficient of index
$a$ to a negative primitive on the other side is multiplication by
$q^a/a$. For example a term $H_a z^{a-1}dz$ has primitive
$H_a z^a/a$ and becomes $H_a q^a w^{-a}/a$ in
the opposite coordinate. If a correction with
principal primitive $\sum c_a w^{-a}$ is tested
against a holomorphic differential
$\sum H_a w^{a-1}dw$, the local residue of the
principal primitive times that differential is
$\sum c_a H_a$. Thus the cross pairing, up to
a common nonzero constant,
is the sum of the direct terms
\[
 \sum_{a\ge1}\frac{q^a}{a}H_a^{\rm left}\otimes H_a^{\rm right}
\]
and terms with three or more crossings, with regular corrections $B$
between successive crossings. This follows by matching primitives on
the annuli modulo constants and applying the bilinear relations to the
principal parts. Only finitely many crossings affect each Taylor order.
More explicitly, let $D=\diag(q^a/a)_{a\ge1}$, and write
$H^L,H^R$ for the matrices with rows $H_a$ on the two sides,
and $B^L,B^R$ for their regular correction matrices. The whole
mixed block, up to that same scalar, is
\begin{equation}\label{edgeformula}
 (H^L)^{\mathsf t} \big(D+D B^L D B^R D+
        D B^L D B^R D B^L D B^R D+\cdots\big)H^R .
\end{equation}
For instance an input from the right is transported by $D$,
reflected first on the left and then on the right, and transported
once more to the left in the second term.

We also use expansions with several edges. They amount to
summing over walks, with
one crossing factor $q^a/a$ for each passage in mode $a$
and the regular transfer $B$ between consecutive crossings.
Indeed for prescribed holomorphic input on each capped
component the regular row is its original row plus the
regular corrections from all incoming negative primitives.
Iterate these linear equations in increasing order in $t$.
The period change is obtained by pairing the incoming
negative primitives with the original holomorphic rows
on their component, by the bilinear relations. The
normalization is projection to the holomorphic summand
at the central fiber, so the regular corrections are
computed with this projection zero. The same prescription
can first be used inside any subtree to give the formulas
on its pointed family. These calculations give the actual graph. Indeed,
at each order the incoming principal parts are
already determined by lower orders. Prescribing them
and the central holomorphic projection then determines
the normalized differential uniquely. Its periods on
the fixed handles give exactly the graph with these
inputs. The positive powers give the next incoming
principal parts by the transfer just computed. Alternatively
one can expand that differential in the node charts.
The constant Laurent coefficient in the relative frame
$dz/z$ vanishes because every neck separates. The two
positive halves of this Laurent expansion determine the
negative primitives on the opposite sides by $zw=q$,
with exactly the factors above.

In a local coordinate $z$ on a smooth component the matrix
$B_{ab}$ at the same mark is the negative of the
coefficient of $z^{a-1}w^{b-1}$ in the regular part of the
normalized symmetric bidifferential with double-pole part
$dz\,dw/(z-w)^2$, omitting the two differential factors.
For different marks take its expansion in the two coordinates.
Indeed the coefficient in the second variable has principal
part $b z^{-b-1}dz=-d(z^{-b})$, and prescribing zero holomorphic
projection fixes the correction. Symmetry follows by the bilinear
relations since the chosen complementary space is Lagrangian.
In genus zero in an affine coordinate the regular part
at a single site is zero. In genus one in a coordinate
given by integration of a holomorphic differential, the
kernel is the Weierstrass $\wp$ function plus a constant,
up to normalization, by translation invariance and its
principal part. Its regular expansion has the form
\begin{equation}\label{ell}
 C_2+C_4(z-w)^2+C_6(z-w)^4+\cdots,\qquad
                   (C_4,C_6)\ne(0,0),
\end{equation}
by the nonzero discriminant of the elliptic curve.

Whenever $e=2$, choose equivariant marked coordinates,
odd for the involution at positive marks. A mode $a$
has parity $(-1)^{a+1}$ as a row on the holomorphic inputs,
since the involution is minus identity on those inputs.
The coefficient between modes $a,b$ of a regular transfer
has parity $(-1)^{a+b}$ for two such marks. On the spheres
we use differences in an affine coordinate, with the reciprocal
coordinate at infinity if needed. These are projective coordinates,
so the regular part of the central kernel at any one site is zero.
On an elliptic component we can take a mark for the origin.

\subsection{Rank one across each node}
\begin{lemma}\label[lemma]{crossrank}
For every edge of an interior stable tree, the block of $P$
between the two sides has rank one. On a positive component
incident to the edge, its factor is the evaluation line at the
mark. Between two positive components at distance greater than
$e$ the entire period block vanishes.
\end{lemma}
\begin{proof}
For the last assertion use divisibility along the path and
\eqref{graph}. For an edge joining two positive components, the
only pair across the cut at distance $e$ consists of its endpoints.
The leading term in \eqref{edgeformula} gives their nonzero
evaluation tensor. For an edge joining a positive component $C$ to
a sphere the pairs at distance $e=2$ consist of $C$ and each of
the other neighbors of the sphere. The two successive crossings
in mode one have a nonzero intervening coefficient, the derivative
of a simple pole at a distinct point on the sphere. Every one
of the resulting tensors has the same factor on $C$. This proves
the lemma because the order-$e$ coefficient determines the whole
graph.
\end{proof}

\begin{lemma}\label[lemma]{valence}
At two distinct marks of a positive component the transfer
coefficient $B_{11}$ vanishes on the central fiber. Consequently
a positive vertex of genus $h$ has valency at most $2h+1$, and at
most $h+1$ if $e=2$.
\end{lemma}
\begin{proof}
At a positive vertex choose two different marks and
positive neighbors through them, using another branch of
the intervening sphere where applicable. The cross pairing
of these neighbors is identically zero by their distance.
The coefficient of order $2e$ is, up to nonzero factors
including evaluations, the regular transfer $B_{11}$
between the chosen marks. Indeed through a sphere the
two first-mode crossings are joined by the nonzero
derivative of a simple pole at a distinct position.
Thus the normalized differential with one double pole
at a mark vanishes at every other mark. It has $2h$
zeros. For $e=2$ those at the other marks have order
at least two by parity, giving the second bound.
\end{proof}

\section{A vertical class on the unramified base}\label{sec:vertical}
Suppose $b=0$. The base $B^\circ$ is then uniformized by the
period disk. The family of curves may still have singular fibers
in the interior. We will prove the following restriction without
any lower bound on $g$ beyond $g\ge2$.
\begin{theorem}\label{th:unram}
If the Torelli lift is unramified over the interior
of the Shimura curve, then $r\le4$ and $g\le21$.
If in addition there is a cusp, then $r\le3$ and
$g\le16$.
\end{theorem}
We will compare the squares of two classes constructed
from the Abel map. The first class has a vertical
representative, which determines its square. The
second has unitary coefficients. Removing its trace
makes the fiber integral zero, so Hodge index controls
its square without any horizontal intersection term.

\subsection{The Betti forms}
In this section and the next put $S^\circ=f^{-1}(B^\circ)$
and $n=2g-2$. On the smooth fibers use the relative Abel map
\[
             C\longrightarrow J(C),\qquad z\longmapsto nz-K_C .
\]
It extends to a map from $S^\circ$ to the abelian scheme
over $B^\circ$. Indeed resolve
indeterminacies on the regular surface. Each exceptional
rational curve maps to a point since the target fibers
are abelian varieties, giving descent. On each component
of a compact-type fiber the induced map on homology
is $n$ times the corresponding inclusion by specialization
of handle cycles. The relative Jacobian here is the
product of the Jacobians of the components at such a fiber.

In a local flat real marking of the abelian scheme,
differentiate the real torus coordinates of the Abel
map and divide by $n$. The result $\varepsilon$ is a smooth
closed one-form on $S^\circ$ with coefficients in the
pulled-back homology system, identified by polarization
with $f^*\HH$. Its restriction to a smooth fiber represents
the identity after this normalization. In cohomology
coordinates this tensor is the inverse polarization
up to a common sign.
In a local flat orthonormal multiplicity frame write
the varying part of $\varepsilon$ as columns $(a_i,b_i)$ of
real one-forms, $1\le i\le r$. Normalize the symplectic
coordinates so that
\[
 \omega_i=(a_i+\tau b_i)/\sqrt{\Im\tau}
\]
are $(1,0)$ forms, orthonormal on the smooth fibers for
$\frac{\sqrt{-1}}2\int_C\omega_i\wedge\bar\omega_j$.
Here $\tau$ is the upper half-plane coordinate. Indeed
write $z_i$ for the local moving Abel coordinates \emph{after}
division by $n$. These are holomorphic, and
$z_i=\alpha_i+\tau\beta_i$ with $d\alpha_i=a_i$ and $d\beta_i=b_i$,
so the numerator is $dz_i-\beta_i d\tau$. Use the following real $(1,1)$
forms, suppressing wedge signs in products of one-forms.
\begin{equation}\label{bettiT}
 T_{ij}=\tfrac12(a_i b_j+a_j b_i),\qquad
 T=\sum_i T_{ii},\qquad
 T^0=(T_{ij})-\tfrac1r T\,\id_W .
\end{equation}
In fact $T_{ii}=\tfrac{\ii}{2}\omega_i\wedge\bar\omega_i$,
and polarization gives the off-diagonal entries.
Thus $T$ is semipositive. The $T_{ij}$ together have
unitary coefficients in $\Sym^2 W$, and $T^0$ takes
values in the trace-zero summand. We use the
Frobenius norm, summing over \emph{ordered} pairs.
All these forms are closed in flat frames.

As a form with coefficients in the weight-one system,
$\varepsilon$ has pointwise total type $(1,1)$, adding the two
types of form and coefficient. In fact its value on
a $(1,0)$ tangent vector is annihilated in homology
by all antiholomorphic differentials, since in the
moving summand $a_i+\bar\tau b_i$ vanishes there,
and similarly in the unitary summand. Under polarization
that annihilator is cohomology of type $(0,1)$.

For each interior node $p$ take one of the two
sides $Y_p$ of its fiber after cutting its edge.
Set
\[
  H_p=\left(\tfrac{\ii}{2}\int_{Y_p}
                      \omega_i\wedge\bar\omega_j\right)_{ij}.
\]
This is a positive semidefinite Hermitian contraction
in a real orthonormal frame of $W$. The two choices
sum to $\id_W$, by the normalized Abel map on
the compact-type fiber. Choose the side with
$\tr H_p\le r/2$, breaking ties arbitrarily.

The two projections used in the proof come from the decomposition
\[
 \bigwedge\nolimits^2(L\otimes W)=
  \left(\bigwedge\nolimits^2 L\otimes\Sym^2 W\right)
  \oplus\left(\Sym^2 L\otimes\bigwedge\nolimits^2 W\right).
\]
Taking exterior squares on the moving summand, the first
projection gives \eqref{bettiT} after contracting by the alternating form on $L$.
For the second use the normalization
\begin{equation}\label{bettiQ}
 Q_{ij}=\begin{pmatrix}
 a_i a_j & (a_i b_j+b_i a_j)/2\\
 (a_i b_j+b_i a_j)/2 & b_i b_j
 \end{pmatrix}.
\end{equation}
It is alternating in $i,j$ and symmetric on $L$.
Collect the entries as a two-form $Q$ with
coefficients in $f^*V$ for
$V=\Sym^2 L\otimes\bigwedge^2 W$.
\begin{lemma}\label[lemma]{lem:vertical}
The class of $Q$ in $H^2(S^\circ,f^*V)$ is a sum of classes of
fiber components with coefficients in the corresponding fibers
of $V$.
\end{lemma}
The possible obstruction is the term of the Leray filtration
in base degree one. We will detect it by cupping with $\varepsilon$ and
testing against one-forms on $B^\circ$. We first give the local
estimates needed for this test and later for squaring $Q$.
When the base is compact one can pass directly to
\cref{sec:tests}.

\subsection{A fixed model near a cusp}\label{sec:horocycle}
After a real symplectic change in the uniformizing
factor use a coordinate $q$ such that
$\tau=(\log q)/(2\pi\sqrt{-1})=X+\sqrt{-1}Y$
has monodromy one. Write
\[
 A_i=a_i+X b_i=d\re z_i-\beta_i\,dX,\qquad
 B_i=b_i=d\beta_i,\qquad \beta_i=\im z_i/Y .
\]
This triangular change of frame puts the Betti
columns into single-valued coordinates, with
$dA_i=dX\wedge B_i$. The first basis vector is
flat, and the connection on the column has upper
right entry $-dX$ with the other entries zero.
The triangular change preserves the alternating
pairing and thus the symmetric-square contraction.

At a smooth point of a cusp fiber we may write
$z_i=c_i\tau+H_i$ in a local lift, with $c_i$
real constant and $H_i$ holomorphic up to the fiber.
At a node $xy=q$ we have
\begin{equation}
 z_i=l_i(\log x)/(2\pi\sqrt{-1})+c_i\tau+H_i(x,y),
 \qquad l_i,c_i\in\RR .\label{eq:cusp}
\end{equation}
The unitary coordinates have holomorphic lifts there.
To verify the expansions one may use a horizontal divisor in
a high multiple of the canonical system in the Abel map and
divide the Abel integrals by the same multiple. A high
power of the relative dualizing bundle is generated
on the stable model and contracts just the exceptional
chains on the regular model. A general section gives
disjoint local sections away from the nodes on a
smaller disk. These sections and a reference section
suffice for all the Abel integrals. The normalized
relative forms $dz_i|_C$ extend as relative dualizing
forms. This follows from the canonical extension,
using $1,\tau$ periods on the moving summand.
The periods on a neck circle are real constants.
In fact the cycle is monodromy invariant, so its projection to
each moving plane is in the line on which the period is real
and constant.
A dualizing form $h(x,y)dx/x$ has residue coefficient
$\sum_j h_{jj}q^j$ for the power series $h=\sum h_{jk}x^jy^k$.
After removal of this constant coefficient it has a
holomorphic relative primitive by termwise division
by $j-k$. On smooth charts the primitives are
holomorphic in the parameters. Integrating between
the chosen sections through a fixed sequence of necks
therefore adds only real constant multiples of $\tau$
and holomorphic terms, proving \eqref{eq:cusp}. For unitary
coordinates the vanishing cycles have zero periods,
so no logarithms occur. Their local real Betti lifts
are smooth as well.

Here the vanishing cycles are the neck circles at the
cusp. Their span is the image of the logarithm of
monodromy by Picard--Lefschetz, since the monodromy is
a product of disjoint positive twists. This justifies
also the zero periods in the unitary part.

Let $M_Y$ denote the real three-manifold over a circle
of constant large $Y$.
Use the following fixed model for the circle bundle of
fibers. The vertex regions are the real oriented
blowups at the punctures of the normalization components,
times the base circle. Glue between them cylinders with
coordinates $(s,\theta,X)$ where $\theta=\arg(x)/(2\pi)$,
$0\le s\le1$, using $\arg(y)/(2\pi)=X-\theta$ at the
other end. On a cylinder set
\[
 L_x=-\log|x|/(2\pi)=Y^{1/3}+s(Y-2Y^{1/3}).
\]
On a vertex truncate at $L_x=Y^{1/3}$, using a fixed
collar coordinate $1/L_x$ near the puncture moved by
a translation $Y^{-1/3}$ near its zero endpoint and
cut off smoothly farther inside. Use smooth product
trivializations away from the necks, agreeing with the
plumbing coordinates near the circles. This construction
gives piecewise smooth identifications, smooth on the
pieces. On the fixed model the bundle and its
connection only use the coordinate $X$ and are fixed.

By \eqref{eq:cusp}, on each cylinder the limits of the columns are
\[
 A_i\longrightarrow l_i(d\theta-s\,dX),\qquad
 B_i\longrightarrow l_i\,ds .
\]
On the vertex regions $B_i$ tends to zero and $A_i$
tends to the real part of the limiting relative form
on the punctured component. Convergence holds in
bounded piecewise coordinates, in particular in $L^2$
also for their pairwise products. For example
$dL_x/Y$ in the vertex coordinate is $O(Y^{-1/3})$,
whereas on the cylinder the derivatives of the
holomorphic remainders in $s$ are exponentially small
in $Y^{1/3}$ up to a polynomial factor in $Y$.
In particular $Q_{ij}$ tends to zero on the cylinders,
since there the two real columns are proportional.
On each vertex its limit has only the first-first entry
$A_i^0\wedge A_j^0$.

The unitary coordinates likewise have bounded derivatives
on this model, tending on the vertices to forms pulled
back from the punctured components. Consequently
$Q\wedge \varepsilon$ tends to zero on $M_Y$, in $L^1$ for any
fixed piecewise smooth metric. Indeed on a vertex
all three limiting factors are vertical forms on a
real two-manifold. The triangular frame and connection
here and on all tensor products are independent of $Y$.

\subsection{Testing a class on the base}\label{sec:tests}
Let $D$ be a flat complex unitary system of rank $d$
on $B$, and let $A_m=\Sym^m L_\CC\otimes D$, $m\ge1$.
Write $\mathcal L$ for the extended holomorphic Hodge
line in $L_\CC$. The parabolic cohomology of $A_m$
means the kernel of restriction of $H^1(B^\circ,A_m)$
to the cusp circles, equivalently the image of compact
supports.
\begin{lemma}\label[lemma]{partests}
The parabolic cohomology of $A_m$ is spanned by the classes of
holomorphic one-forms
\begin{equation}\label{eq:end}
     H^0(B,K_B\otimes\mathcal L^m\otimes D)
\end{equation}
and the conjugate one-forms obtained using $\bar D$
in place of $D$. Here $D$ in a tensor of bundles has
its flat holomorphic structure.
\end{lemma}
\begin{proof}
The space \eqref{eq:end} gives closed forms by
holomorphicity in flat frames. They and their conjugates
are exponentially decreasing at cusps in the $\tau$
coordinate, up to fixed polynomial factors from the
powers of $1,\tau$, since $dq=2\pi\ii q\,d\tau$.
They have primitives of the same decay by integration
from infinity in a vertical strip, equivariantly under
translation. Their parabolic pairings can therefore be
computed by direct integration. In more detail, one
may subtract the covariant derivative of a cutoff
times such a primitive to give compact support in
one factor, with zero boundary term by decay.
Pairing a nonzero holomorphic form with its conjugate
using the alternating pairing of $L$ to the $m$-th
power and the metric of $D$ gives a nonzero fixed
factor times a positive norm integral. Holomorphic
forms pair to zero with holomorphic forms for the
dual system. This proves independence of the two
spaces in cohomology, including injectivity on each.

For completeness let $p_B$ be the genus of $B$ and
$q_B=|\Sigma|$. Neither $A_m$ nor its dual has invariant
sections. An invariant would give an intertwining map
from the symmetric power of the lattice representation into a
unitary one. The former is irreducible by Zariski density of the
uniformizing lattice in $\SL_2(\RR)$, and a hyperbolic element
acts with eigenvalues off the unit circle.
Thus Euler characteristic and duality give
\[
   \dim H^1_{\rm par}(B^\circ,A_m)
        = (2p_B-2+q_B)(m+1)d-q_B d .
\]
Here restriction to the boundary circles is onto
since $H^2_c(B^\circ,A_m)=0$, and each contributes
$d$ by unipotent monodromy in a single Jordan block
on the symmetric power. By Riemann--Roch the space
\eqref{eq:end} has dimension $(p_B-1+m\mu)d$,
since $\deg\mathcal L=\mu=p_B-1+q_B/2$ and the
dual twist has negative slope. This accounts for
the displayed dimension. The parabolic pairing with
the dual system is perfect, also directly by duality
between ordinary and compactly supported cohomology.
\end{proof}

\begin{proof}[Proof of \cref{lem:vertical}]
Consider
\[
                \Xi=f_*(Q\smile \varepsilon)
                   \in H^1(B^\circ,V\otimes\HH),
\]
where $f_*$ is integration along a proper map, defined
also by duality against compactly supported forms.
This class is parabolic. Over a cusp circle its pairing
with a flat invariant dual vector is given by the
integral of $Q\wedge \varepsilon$ against that vector on $M_Y$.
Such a vector is bounded in the fixed frames in
\cref{sec:horocycle}, and the integral tends to zero,
hence is zero since it is constant on homologous
circles.

In fact $\Xi=0$. On complexifying, $V\otimes\HH$
splits as the following systems, with types shown
for the unitary factors.
\[
\begin{array}{c|c}
 \text{standard-system factor}&\text{unitary type}\\
 \hline
 \Sym^3 L &(0,0)\\
 L &(1,1)\\
 \Sym^2 L &(1,0)\text{ or }(0,1)
\end{array}
\]
The first two use the decomposition of $\Sym^2 L\otimes L$,
with $\det L$ of type $(1,1)$. The last uses the flat
splitting of $\HH_U$. These are flat decompositions
compatible with the pointwise Hodge types. Over cusps
the unitary factors extend with trivial local monodromy.
For the dual of each summand the forms of \eqref{eq:end}
and their conjugates have no total type $(-1,-1)$
in the dual convention. Indeed the highest line
in the dual symmetric power has type $(0,-m)$
by the alternating identification of the representation
with its dual. Thus a holomorphic test has total
type $(1,-m)$ before the dual unitary shift, and
the antiholomorphic test has $(-m,1)$ before that
shift. None of the three rows gives $(-1,-1)$.
But $Q\wedge \varepsilon$ has total type $(3,3)$, so its
pairing with the pullback of each test is zero
pointwise by the dimension of $S$. To use compact
supports in this assertion, make the cutoff correction
just described for the tests. Stokes produces no
boundary term by exponential decay of the primitives
and the boundedness on $M_Y$ above. Thus all parabolic
pairings vanish, proving $\Xi=0$.

\ltitle{The Leray filtration}
The integral of $Q$ on a smooth fiber is zero. Indeed
the fiberwise identity tensor pairs with itself to give
the polarization, whose moving block is alternating in
$L$ and symmetric in $W$.
On each singular fiber the integrals on the components
sum to zero by specialization and can be canceled by a linear combination
of the components with coefficients in the local fiber
of $V$, by the intersection matrix of a connected fiber.
These classes are defined by extension of the coefficients
in a disk and the component Gysin maps. Call the resulting
class $Q'$. Then $f_*(Q'\smile \varepsilon)=\Xi$, since the
pushforward of a component cupped with $\varepsilon$ gives zero
in base degree one.

Now $Q'$ restricts to zero on every fiber. Its first
possible Leray term lies in
$H^1(B^\circ,V\otimes R^1 f_*\RR)$, where
$R^1 f_*\RR=\HH$ also at the compact-type fibers.
Over the smooth locus, cupping with $\varepsilon$ and pushing forward acts
on this term by an isomorphism. Indeed the Leray cup product
contracts the fiber factor $H^1(C,\RR)$ with the fiberwise
identity tensor using the intersection form. The result is the
polarization identification up to sign.
Restriction in degree one of the indicated local
system is injective on removing the finitely many
singular values, by the local cohomology sequence.
There are no differentials into or out of this
term on a base curve. Thus $Q'$
is pulled back from $H^2(B^\circ,V)$, zero by duality
and absence of invariants or by noncompactness.
\end{proof}

\subsection{The square of the vertical class}
By the restriction of $\varepsilon$ and the $(1,0)$ condition,
the integral of $Q_{ij}$ over $Y_p$ is
$(\im H_p)_{ij}$ times the identity matrix in a
symplectic frame with $\tau=\sqrt{-1}$ there. Indeed
$\omega_i\wedge\omega_j$ restricts to zero on each curve.
The integral of $T_{ij}$ is $(\re H_p)_{ij}$.
The divisors $Y_p$ have self-intersection $-1$ and
are pairwise orthogonal. In fact intersecting two
sums of components in a reduced fiber with tree
graph gives the negative of the sum, over edges, of
the products of the jumps of their coefficients.
Each $Y_p$ has a single jump of size one. They span vertical
combinations modulo whole fibers. In the coefficient
system $V$ whole-fiber classes are zero since
$H^2(B^\circ,V)=0$.

On symmetric matrices use the invariant pairing with
quadratic form twice the determinant, with exterior
products in its evaluation on two-forms. Directly
\[
 \langle Q_{ij},Q_{ij}\rangle=-3 T_{ii}T_{jj},
 \qquad \sum_{ij} T_{ij}^2=-T^2/2 .
\]
We use the orthogonal contraction on multiplicities and sum
over ordered pairs.

\begin{proposition}\label[proposition]{verticalsquare}
The integral of $T^2$ is finite and satisfies
\begin{equation}\label{eq:square}
                    3\int_{S^\circ}T^2
                         =2\sum_p\|\im H_p\|^2 .
\end{equation}
The sum runs over the interior nodes.
\end{proposition}
\begin{proof}
For $\Sigma=\varnothing$ this follows by squaring
the class of \cref{lem:vertical} using the orthogonal
divisors $Y_p$. Indeed, pairing that class with $Y_p$
determines the negative of its coefficient there,
and twice the determinant of the identity is two.

In general subtract a compactly supported closed
representative of the vertical classes in the
interior before taking a primitive. All terms with
one such representative give the usual compactly
supported intersection pairing. By Stokes the
remaining boundary expression at a cusp is
\begin{equation}
 \int_{M_Y}\langle P_Y,Q\rangle,\qquad d_\nabla P_Y=Q|_{M_Y} .\label{eq:stokes}
\end{equation}
This integral does not depend on the choice of primitive,
by integration by parts. In particular it is continuous
in $Q$ in the $L^2$ topology on a fixed compact
three-manifold with fixed flat bundle. Indeed use any
fixed bundle metric and the bounded primitive operator
on exact forms from the elliptic de Rham complex,
taking values in the Sobolev space of order one.
Here the fixed model is given its smooth structure
using the reciprocal length coordinates on the
vertices and product collars at the identifications.
The pullbacks are piecewise smooth with matching
tangential traces, hence closed or exact also in
the weak sense. More precisely, if $G$ is the Green operator
for the flat de Rham Laplacian with this bundle metric, then
$d_\nabla^*G$ is a bounded right inverse to $d_\nabla$ on exact
$L^2$ forms, by Hodge decomposition and elliptic regularity.
The difference between any two
$L^2$ weak primitives is weakly closed, and pairs
to zero against the derivative of a Sobolev
primitive of order one by smooth approximation.
Thus the estimate applies also on this model.

By \cref{sec:horocycle}, on the cylinders the
limiting $Q$ is zero and on each vertex its sole
possible nonzero entry for $i,j$ is the first-first
entry $A_i^0\wedge A_j^0$, where $A_i^0$ are the
limiting real parts.
This entry has integral zero on each component
separately. The imaginary parts of the limiting
relative forms are exact real differentials there.
Indeed any cycle in the punctured component is
monodromy invariant, so its periods in the moving
coordinates are real. The primitives have only
logarithmic growth with constant leading coefficient
at the punctures. Since the relative forms are of
type $(1,0)$, the product of their real parts equals
the product of their imaginary parts. The latter
has integral zero by Stokes since tangential
derivatives of the regular parts go to zero
exponentially in $L_x$. Thus the limit entry has a
primitive with vanishing tangential restriction to
the boundary of the vertex, by relative de Rham
cohomology. Extend it by zero on the cylinders,
with value in the flat square of the first basis
vector. This gives a weak primitive for the limit
in \eqref{eq:stokes}. Its pairing is zero, since two first-first
entries have zero invariant pairing. Continuity
shows that \eqref{eq:stokes} tends to zero. This proves
\eqref{eq:square}, including finiteness by positivity
of $T^2$.
\end{proof}

\section{The trace-zero class and the rank bound}\label{sec:currents}
In the notation of \cref{sec:vertical}, write $\mathcal C$
for the set of nodes of the regular model over the cusps.
Use $l_a=(l_i)_i$ for the vector in \eqref{eq:cusp} at
$a\in\mathcal C$. Interchanging the branches replaces $l_a$ by its negative and
leaves $l_a l_a^{\mathsf t}$ unchanged. At each cusp some $l_a$ is nonzero.
Indeed the span of the neck cycles is the image of
the monodromy logarithm, of rank $r$ on the moving
system. The $l_i$ give their periods on the holomorphic
forms with standard period coordinates $1,\tau$.

\begin{lemma}\label[lemma]{extension}
The form $T^0$ has a current extension to $S$ with class
$[T^0]$ of type $(1,1)$ with coefficients in the flat
orthogonal bundle $f^*\Sym^2_0 W$. It satisfies
\begin{equation}\label{eq:ext}
   [T^0]^2=-\left(\tfrac12+\tfrac1r\right)
                        \int_{S^\circ} T^2
     +\frac{1-1/r}{12}\sum_{a\in\mathcal C}\|l_a\|^4 .
\end{equation}
Here the square contracts the coefficients using
the orthogonal metric. The bundle extends flatly
across the cusp fibers.
\end{lemma}

\subsection{Local potentials}
\begin{proof}[Proof of \cref{extension}]
Use $d^c=\tfrac\ii2(\bar\partial-\partial)$, so $dd^c=\sqrt{-1}\partial\bar\partial$. Locally
\[
 T_{ij}=dd^c\big((\im z_i)(\im z_j)/Y\big).
\]
For a real diagonal combination $T_{vv}$ this potential
is plurisubharmonic off the cusp. At a smooth point
subtract the pluriharmonic terms in its expansion,
leaving a bounded continuous potential of the form
$H^2/Y$ with $H$ smooth and real pluriharmonic.
At a node put $L_y=-\log|y|/(2\pi)$.
After analogous subtractions using \eqref{eq:cusp} the potential
is
\begin{equation}
   l_i l_j p_0 + R_{ij},\qquad
   p_0=-\frac{L_x L_y}{L_x+L_y},\qquad
   R_{ij}=\frac{L_x}{L_x+L_y}(l_i h_j+l_j h_i)
                    +\frac{h_i h_j}{L_x+L_y},\label{eq:pot}
\end{equation}
with $h_i=\im H_i$. Indeed we have subtracted the
linear logarithms and real pluriharmonic terms.
This extends diagonally as a plurisubharmonic
potential by local upper boundedness. The currents
so obtained give the extensions without mass on
the cusp divisors. This follows from the continuous
potentials at smooth points and absence of point
mass for a closed positive $(1,1)$ current on a
surface. Polarize to get the mixed extensions.

In these calculations $W$ has trivial local monodromy
at the cusps. Thus we can take real constant linear
combinations in a local orthonormal frame, in particular
the orthogonal projection onto trace-zero matrices.
The correction is local. We compute it on one scalar entry first,
calling its current extension $T_{ij}$ as well. In comparisons
of global integrals we contract the bundle coefficients.
The node cutoffs below lie in flat trivializations.

\ltitle{Comparison with a smooth representative}
Write $p=l_i l_j p_0+R_{ij}$
near each node and $T'=T_{ij}-dd^c(\chi p)$, using
a smooth cutoff one near the node and supported in
the chart. Do this at all nodes over cusps.
The new representative is zero near the nodes and
has continuous potentials elsewhere across the
cusp fibers. Its integral square off those fibers
computes its cohomological square. We give some detail
regarding this assertion and Stokes. Along a smooth
cusp divisor the potentials, after subtraction of
smooth terms, are smooth functions divided by $Y$.
This description holds also after the cutoff in a
node chart away from the node, since there one of
the logarithms stays smooth. One can write $T'$ as
a smooth representative plus $dd^c$ of a continuous
potential of this same form locally. In fact one can
apply a partition of unity to the local potentials
and subtract $dd^c$ of their weighted sum. The local
differences are smooth pluriharmonic in common flat
frames, also across the divisor, since they have zero
$dd^c$ as currents. This construction applies to
bundle-valued forms, using the flat connection.
On tubes about smooth divisor points
the boundary terms for this subtraction tend to
zero. Indeed there must be a differential in the
angular variable of a normal coordinate, and in
angular and tangential coordinates the forms and
first derivatives are bounded, with angular components
of derivatives of smooth functions exponentially
small and those from differentiating $1/Y$ of
order $O(Y^{-2})$. More explicitly the same bounds
hold for angular components of $dd^c$ by differentiating
once tangentially. Here the tubes stay away from the nodes, where $T'$ is zero.
Stokes now gives the assertion.

\ltitle{The flux at a node}
On the complement of small bidisks about the nodes
apply Stokes to
\[
           (T')^2-T_{ij}^2=
                -d\big(d^c(\chi p)\wedge(T'+T_{ij})\big).
\]
The smooth parts of the cusp divisors give zero
boundary contribution as just explained, with the
bidisks kept fixed during that limit. The class square
minus the integral off the cusps is therefore the
sum of the limiting outward fluxes
\[
 \lim_{L\to\infty}
 \int_{\partial\{L_x,L_y>L\}}d^c p\wedge dd^c p .
\]
Only $(l_i l_j)^2$ times the flux of $p_0$
remains. Here are bounds on the face $L_x=L$,
$L_y=v\ge L$, with the other face identical after
interchange. In angular and $v$ coordinates
$d^c p_0$ is bounded, $dd^c p_0$ has coefficients
$O(L/(L+v)^2)$, and $d^c R_{ij}$ is
$O((L+v)^{-1}+e^{-2\pi L})$. The coefficients
of $dd^c R_{ij}$ containing $dv$ are bounded by
\[
 O\left((L+v)^{-2}
     +e^{-2\pi L}L/(L+v)^2+e^{-2\pi v}\right).
\]
These follow by differentiating \eqref{eq:pot}, using that
the $h_i$ are smooth in the two complex coordinates.
The coefficients containing just the two angular
differentials have size $O(e^{-2\pi L}/(L+v)
+e^{-2\pi v})$, and can only pair with a $dv$
coefficient of $d^c R_{ij}$ of size $O(e^{-2\pi v})$.
Thus every term involving a remainder has vanishing
flux.

It remains to evaluate the flux of $p_0$.
Write $\theta=\arg x/(2\pi)$ and $\phi=\arg y/(2\pi)$,
so $d^c L_x=-d\theta/2$, $d^c L_y=-d\phi/2$.
On the indicated face
\[
       d^c p_0=\frac{v^2\,d\theta+L^2\,d\phi}{2(L+v)^2}.
\]
The face has orientation $-d\theta\wedge dv\wedge d\phi$.
Its outward flux of $d^c p_0\wedge dd^c p_0$ is
$\int_L^\infty L^2 v\,dv/(2(L+v)^4)=1/24$.
The other face gives the same answer. Thus the
correction to the square is $(l_i l_j)^2/12$
per node. For a linear combination, the same proof
squares the corresponding linear combination of the
$l_i l_j$.

Thus the total correction for $T^0$ is $1/12$ times
the sum of squared norms of the trace-zero parts
of $l_a l_a^{\mathsf t}$. These norms squared are
$(1-1/r)\|l_a\|^4$. On $S^\circ$ the contracted
square is
\[
      \sum_{ij}T_{ij}^2-\tfrac1r T^2
                 =-\left(\tfrac12+\tfrac1r\right)T^2.
\]
All Stokes calculations may first use a common
truncation, then sum over the entries before taking
the limit. The integral on the right is finite by
\eqref{eq:square}. This gives \eqref{eq:ext}.
\end{proof}

\subsection{A sum over the nodes}

We combine the preceding square calculation with Hodge index.
For an interior node write $H_p=R_p+\ii J_p$ with
real symmetric $R_p$ and real skew-symmetric $J_p$.
Set $t_p=\tr H_p$ and
$R_p^0=R_p-(t_p/r)\id_W$.
Since $T^0$ has zero integral on a smooth fiber
and integral $R_p^0$ on $Y_p$, Hodge index gives
\begin{equation}\label{eq:trindex}
                 [T^0]^2\le-\sum_p\|R_p^0\|^2 .
\end{equation}
Indeed add $\sum_p R_p^0[Y_p]$ to the class, using
the local coefficients on each fiber. This preserves
the zero integral on a smooth fiber. Since the
$Y_p$ are orthogonal of square $-1$, it increases
the square by $\sum_p\|R_p^0\|^2$. The resulting
square is nonpositive. On the invariant coefficients
this follows from ordinary Hodge index, since the
orthogonal complement of the nonzero isotropic fiber
class is negative semidefinite on real classes of
type $(1,1)$. On the orthogonal complement of the
invariants, the class is primitive for any ample
polarization. Indeed fourth cohomology with these
coefficients is zero by duality. The invariants on $S$
are exactly those on $B$ since $\pi_1(S)\to\pi_1(B)$
is surjective, by lifting loops over the smooth part
and using connectedness of the fibers. The K\"ahler
identities hold in flat orthonormal frames, so the
primitive harmonic representative of type $(1,1)$
on the surface is anti-self-dual. Its contracted
square is minus its squared norm. All classes used here
are of type $(1,1)$, by their current representatives
and harmonic projection.

Combining \eqref{eq:trindex}, \eqref{eq:ext} and
\eqref{eq:square} gives
\begin{equation}\label{eq:nodesum}
  \sum_p\left(\|R_p\|^2-\frac{t_p^2}{r}
                 -\frac{r+2}{3r}\|J_p\|^2\right)
      +\frac{1-1/r}{12}\sum_{a\in\mathcal C}\|l_a\|^4\le0 .
\end{equation}
The first sum ranges only over the interior nodes.

\subsection{The contribution of one separating node}
\begin{lemma}\label[lemma]{positivenode}
Each term in parentheses in \eqref{eq:nodesum} is nonnegative
if $r\ge4$ and strictly positive if $r>4$.
\end{lemma}
\begin{proof}
Fix $p$ and omit it from the notation. We have chosen $t=\tr H\le r/2$.

In an orthonormal Hodge basis adapted to the two
sides write the columns of the moving
differentials in Takagi coordinates as a matrix
$Z$ with $Z^*Z=\id_r$. Partition its rows as $Z_1,Z_2$
according to the two sides, with $Z_1$ on the chosen
side. Then
\[
      H=Z_1^{\mathsf t}\bar Z_1,\qquad
      \id_r-H=Z_2^{\mathsf t}\bar Z_2.
\]
Up to conjugation and common phase the period direction
is $ZZ^{\mathsf t}$. Its cross block across this edge has
rank one by \cref{crossrank}. Here the cut on the regular model
is the same as on the stable model, since every edge has thickness
one in the unramified case.

Consequently $Z_1 Z_2^{\mathsf t}$ has rank one
and operator norm at most one. In particular $t>0$,
and the squared Frobenius norm gives
\[
      d=\|Z_1 Z_2^{\mathsf t}\|^2
           =t-\tr(H\bar H)\le1 .
\]
Also
\begin{equation}\label{eq:rankone}
   \rk H+\rk(\id_r-H)=\rk Z_1+\rk Z_2\le r+1 ,
\end{equation}
by the rank inequality for a product. Thus at most
one eigenvalue of $H$, counted with multiplicity, is
strictly between zero and one.

Write $E_p$ for the term in parentheses in
\eqref{eq:nodesum}. Since
$\tr(H\bar H)=\|R\|^2-\|J\|^2$ and
$\|H\|^2=\|R\|^2+\|J\|^2$,
\[
       3r E_p=(r-1)\|H\|^2+(2r+1)\tr(H\bar H)-3t^2 .
\]
If $0<t\le1$, then $H$ has rank one by
\eqref{eq:rankone}, and $\|H\|^2=t^2$.
The trace of $H\bar H$ is nonnegative by positivity
of both factors. Hence $3r E_p\ge(r-4)t^2$.
If $1<t\le r/2$, the same rank inequality gives
an eigenvalue one. Thus $\|H\|^2\ge1$ and
$\tr(H\bar H)=t-d\ge t-1$, giving
\[
       3r E_p\ge (r-4)+(t-1)(2r-2-3t).
\]
For $r\ge4$ the last factor is at least $r/2-2\ge0$.
\end{proof}

\begin{proof}[Conclusion of the proof of \cref{th:unram}]
If $r\ge2$ there must be an interior node.
Otherwise \eqref{eq:square} gives $\int_{S^\circ}T^2=0$.
Here is a local way to see the contradiction. On a
smooth chart with base parameter $\tau$ and fiber
coordinate $z$, write the column of the moving forms
as $h\,dz+b_*\,d\tau$. Since
$\omega_i=(dz_i-\beta_i d\tau)/\sqrt{\Im\tau}$,
\[
             \partial_{\bar z} h=0,\qquad
             \partial_{\bar z} b_*=
                       \frac{\bar h}{2\ii\Im\tau}.
\]
The form $T$ is the sum of the semipositive forms
$\tfrac{\ii}{2}\omega_i\wedge\bar\omega_i$.
The vanishing square forces the two columns $h,b_*$
to be dependent everywhere. Where $h\ne0$ write
$b_*=c h$ locally with $c$ smooth. Differentiating in
$\bar z$ forces $\bar h$ to lie in the line of $h$.
Thus ratios of the differentials are real where
defined, hence constant on the fiber. This contradicts
their independence.

Now $r>4$ is impossible by \eqref{eq:nodesum} and
the strictly positive contribution of an interior
node. Also $r=4$ is impossible if there is a cusp,
by the strictly positive second sum.
For $r\ge2$ we have $g<5r+2$ by \eqref{rmin}
and the presence of a singular fiber. For $r=1$
we have $g\le7$ directly. These give $g\le21$, with $g\le16$
when $\Sigma\ne\varnothing$.
\end{proof}

\subsection{An example with both kinds of nodes}\label{example}
We illustrate \eqref{eq:square} and \eqref{eq:nodesum} on the
genus-two family over the $s$-line
\[
           y^2=(x^3-1)(x^3-s^6),\qquad s\ne0,\infty,\quad s^6\ne1 .
\]
All counts below are on $\PP^1_s$. The fibers over $0,\infty$
are elliptic pairs with one separating node of thickness one.
Indeed at zero use $u=x/s^2$ for the inner cluster. The limiting
double covers have equations
\[
   (y/x)^2=x(x^3-1),\qquad (y/s^3)^2=-(u^3-1).
\]
In the neck $x/u=s^2$ the equation is
$y^2=x^3(x^3-1)(1-u^{-3})$. Removing the unit and normalizing
gives $a^2=x$, $b^2=1/u$, $ab=s$. At infinity replace $s,x$
by their reciprocals and $y$ by $y/(s^3x^3)$. Each of the six
fibers with $s^6=1$ consists on the stable model of two rational
curves joined at three nodes of thickness two. In fact for
$U=x^3-1$, $V=s^6-1$ the equation is
$(U-V/2+y)(U-V/2-y)=V^2/4$.
There are therefore six nodes on each regular cusp fiber.

The symmetry $x\mapsto\zeta_3 x$, for a primitive cube root
$\zeta_3$, acts by the two primitive characters on
$dx/y,x\,dx/y$. Its fixed locus in Siegel space is a disk.
In the graph chart for an orthonormal eigenbasis its matrices
are $\left(\begin{smallmatrix}0&z\\ z&0\end{smallmatrix}\right)$
with $|z|<1$, so $r=2$. The period map has no ramification at
smooth fibers. In the ordered branch configuration three points
are stationary and the others have nonzero velocity. Thus the
deformation is nontrivial modulo projectivities, and infinitesimal
Torelli applies. The order-one mixed period at each elliptic pair
gives the same conclusion there.

For completeness the disk uniformizes the base with the six
cusps removed. The pulled-back hyperbolic metric is nonsingular
in the interior by the preceding calculation. Each peripheral
monodromy is nontrivial unipotent by Picard--Lefschetz and acts
by a parabolic translation on the disk. Indeed in coordinates
where the disk is repeated twice, a symplectic automorphism
preserving it is the product of a standard $\SL_2(\RR)$ action
and an orthogonal action on the multiplicity space. After removing
the action on the disk it commutes with all the complex structures
on the standard plane, which generate the matrix algebra.
Unipotence gives trivial orthogonal part upon taking the unipotent
lift. Since the peripheral loops generate the fundamental group,
the standard system is defined on this base. Normalize the
translation to have absolute size one. Then $\exp(2\pi\ii\tau)$
is bounded at the puncture and has winding number $\pm1$, hence
a simple zero. This proves completeness. The local isometry
from the universal cover to the disk is therefore an isomorphism.

At an elliptic pair the characters occur one on each component.
Thus the mixed block has norm one and the matrix $H$ of either
side is a rank-one projection with $\tr(H\bar H)=0$.
It follows that $\|\im H\|^2=\|\re H\|^2=1/2$, and
\eqref{eq:square} gives $\int_{S^\circ}T^2=2/3$.
At each cusp Picard--Lefschetz gives
$\sum_a l_a l_a^{\mathsf t}=\id_2$, summing over the six nodes,
since the sum of the transvections' nilpotent parts is the
translation block of monodromy. The three paths in the regular
dual graph are permuted transitively by the symmetry, and the two
neck cycles on each path agree up to sign. Thus $\|l_a\|^2=1/3$
for every cusp node. The left side of \eqref{eq:nodesum} is
\[
              2(-1/3)+\frac{1-1/2}{12}\frac{36}{9}=-1/2 .
\]
The two interior contributions are negative in this rank.

\section{Restrictions on the stable tree}\label{sec:path}
We now allow ramification and return to the stable model.
The purpose of this section is to find a component whose genus
is comparable to $g$ at every branch. We also obtain a restriction
at unramified fibers for later use in \cref{sec:compare}.

\subsection{Tests at a single edge}
Delete all the original elliptic leaves, in one step. Call the
remaining vertices and edges \emph{retained}. Fix an edge of the
original tree. On either capped side consider inputs for
\eqref{edgeformula} over $\CC((t))$ for which all the regular
differential coefficients at the cut belong to $\CC[[t]]$.
A mode $a$ is \emph{available} if such an input has at $t=0$
a nonzero coefficient in mode $a$ and zero coefficients in all
lower modes. This use of Laurent series lets us divide a
transmitted differential by its first power of $t$. All rank
tests are valid over $\CC((t))$ by \cref{crossrank}.

Mode one is available on either side. At a positive vertex this
follows by basepoint freeness. At a sphere use an input from any
other neighbor with nonzero evaluation and divide by $t$. Its
initial differential on the sphere is the derivative of a simple
pole at the other mark, up to scale. Whenever the first mode of an
input vanishes at $t=0$, we may kill it identically by subtracting
a multiple in $t\CC[[t]]$ of an input supplying mode one.

There is a useful general test. Take an input with mode one
identically zero at either end of the edge, and complete each to
a pair with an input supplying mode one. Write $M$ for the
$2\times2$ cross pairing in that order, with the two mode-one
inputs used first. If the edge has thickness $m$, then
\begin{equation}\label{minor}
    \ord M_{11}=m,\qquad
    M_{11}M_{22}=M_{12}M_{21}.
\end{equation}
For an input with regular coefficients $H_a$, the first crossing
costs at least $\min_a(am+\ord H_a)$ powers of $t$.
In a pairing involving at least three crossings we may add the
costs at both ends and at least $m$ for the intervening crossing.
This follows directly from \eqref{edgeformula} because both regular
correction matrices are holomorphic.

At a positive vertex a second mark $q$ supplies further inputs at
the chosen mark $p$. In particular the normalized differential
of the second kind on the component with principal primitive
$z_q^{-1}$ can be used as initial differential at $p$.
Start at the nearest positive neighbor through $q$ with nonzero
evaluation and divide by $t^e$. The shortest passage gives the
specified initial differential up to a nonzero factor. Any further
crossing increases the order. The regular coefficients at $p$
remain integral in $t$. More generally, if the first nonzero
transmission across a second edge has order $b$, division by
$t^b$ supplies its leading second-kind differential on this
vertex. This procedure only requires integrality of the regular
coefficients at the cut. The original input on the far side may
already have been divided by a power of $t$.

\subsection{The unramified case}
\begin{lemma}\label[lemma]{ordinarytree}
If $e=1$, the retained tree, when nonempty, is a star. On each
retained edge exactly one end lacks mode two. This end is a leaf
of the retained tree and all marks on its component are branch
points of a single double cover of $\PP^1$. If a component has
gonality greater than three, all its neighbors are elliptic leaves.
\end{lemma}
\begin{proof}
Neither two nor three can be available at both ends of a given
edge. Indeed, for a common available index $i=2$ or $3$, kill
mode one identically at both ends. In \eqref{minor} the entry
$M_{22}$ now has order $i$ and both mixed entries have order
at least $i$. For $i=3$, the second modes are $O(t)$ and so their
product contributes only in order four. The extra crossings have
higher order in both cases. This contradicts \eqref{minor}.

At each end of a retained edge at least one of two and three
is available. For genus at least two use the gap sequence at
the mark $p$. If two is missing, the component is hyperelliptic
and $p$ is a Weierstrass point, so three is available. In genus
one use the differential from another mark $q$ described above.
It vanishes at $p$ by \cref{valence}, with order one or two by
degree. Thus a retained edge has only two at one end and only
three at the other among these indices. A component of gonality
greater than three supplies both.

Suppose two is missing at $p$ on a retained edge. For each
other mark $q$ the double-pole differential from $q$ has its
first two modes zero at $p$. By symmetry of the bidifferential,
the differential with principal primitive $z_p^{-2}$ vanishes
at $q$. Take $z_p^2=x-x(p)$ for the double cover of the component,
also in genus one using the involution with origin $p$. Changing
the primitive by a simple pole does not affect this test by
\cref{valence}. Now the differential is $d(1/(x-x(p)))$, so $q$
too is a branch point.

Consequently three is available at $q$ by the gap sequence in
genus at least two. In genus one use the double-pole differential
from $p$. Its first mode vanishes at $q$ and its second mode
vanishes by the same double-cover calculation with $p,q$
interchanged. Its third mode is nonzero by degree. If the edge
at $q$ is retained, two must then be available opposite $q$.
Kill the first mode there, transmit this input and divide by
$t^2$. The initial differential on our component is now a
nonzero multiple of $d(1/(x-x(q)))$, using a square-root
coordinate at $q$. It has first mode zero and second mode nonzero
at $p$, a contradiction.

Thus every retained edge has an endpoint of valency one in the
retained tree. This proves the lemma.
\end{proof}

\subsection{The ramified case}
Assume $e=2$. At any mark of a retained positive vertex we can
choose an input on its side of the cut with first mode identically
zero and third mode nonzero at zero. Write its first three modes as
\begin{equation}\label{threemodes}
              \big(0,\; b t+O(t^2),\; c+O(t)\big),\qquad c\ne0 .
\end{equation}
For genus at least two, use a holomorphic differential with a
double zero at the Weierstrass mark, and eliminate its first
mode as above. For an internal elliptic vertex use the normalized
differential from another mark. Its zero here is double by
\cref{valence}, parity and degree.

\begin{lemma}\label[lemma]{diam}
At a branch there are at most two retained positive vertices.
A sphere incident to one of them is trivalent and its other
neighbors are elliptic leaves. On a direct edge joining two
retained positive vertices the coefficients in \eqref{threemodes}
at the two ends satisfy
\begin{equation}\label{eq:adjacent}
       \frac{\gamma^2}{2} b_1 b_2+
       \frac{\gamma^3}{3} c_1 c_2=0 ,
       \qquad q=\gamma t^2+O(t^3).
\end{equation}
\end{lemma}
\begin{proof}
\ltitle{A sphere}
Suppose an edge joins a retained positive vertex to a sphere.
Write its parameter as $q=\gamma t+O(t^2)$, with $\gamma\ne0$.
On the sphere side the first three modes cannot span $\CC^3$
at $t=0$. Otherwise we could kill the first two modes identically
and keep the third nonzero at zero, by solving with a unit minor
over $\CC[[t]]$. Test this against \eqref{threemodes}. The direct
third-mode term has order three, both mixed entries have order
at least three, and the pivot has order one. This violates
\eqref{minor}. Three other neighbors of the sphere would supply
the prohibited three modes. In a coordinate with the cut at
zero their double-pole differentials give, up to scalars, the
three vectors
\[
           (1,2\lambda,3\lambda^2),\qquad
           \lambda=1/z_j
\]
for distinct other positions $z_j$, including $\lambda=0$ at
infinity. They are independent by the Vandermonde determinant.

Thus the sphere is trivalent. For its remaining two positions put
$\lambda=1/z_1$, $\nu=1/z_2$. Take the difference of the two inputs
just used, scaled to have initial mode one equal to one, and kill
the first mode identically. The resulting second and third modes
start with $2(\lambda-\nu),3(\lambda^2-\nu^2)$. Against
\eqref{threemodes} the mixed entries in \eqref{minor} have orders
at least two and three. The coefficient of order three in $M_{22}$
therefore vanishes, giving
\begin{equation}\label{sphereeq}
                     b+\gamma(\lambda+\nu)c=0 .
\end{equation}

If a second neighbor were retained, place its mark at infinity
and the third mark at one. Use the resulting projective coordinates
for the plumbing, so $b=-\gamma c$. Transmit \eqref{threemodes}
to the sphere and divide by $t^3$. Its initial differential is a
nonzero multiple of
\[
                      (z^{-3}-z^{-4})\,dz ,
\]
by differentiating the principal primitive
$\gamma^2 b/(2z^2)+\gamma^3 c/(3z^3)$. Along with $dz/z^2$
and $dz/(z-1)^2$ from the ordinary inputs, this gives three
independent triples at infinity. Up to signs they are
$(0,-1,1)$, $(1,0,0)$ and $(1,2,3)$. This contradicts the same
test across the edge at infinity.

\ltitle{A direct edge}
Take inputs \eqref{threemodes} at both ends. The mixed entries of
\eqref{minor} have orders at least five and the pivot has order
two. Accordingly the coefficient of order six in $M_{22}$ must
vanish. The second and third direct terms give precisely
\eqref{eq:adjacent}. In particular both $b_i$ are nonzero.

Two such edges cannot meet at a positive vertex. Suppose they meet
at distinct marks $p,p'$ there. Use the double-cover coordinate
$x$ and the local parameters with squares $x-x(p)$, $x-x(p')$.
From the far side of the edge at $p'$ transmit \eqref{threemodes}
and divide by $t^5$. Since its $b$ is nonzero, the initial
differential at the middle vertex is a nonzero multiple of
\[
                         d\big(1/(x-x(p'))\big).
\]
Its first mode at $p$ vanishes and its second mode is nonzero,
also when the middle vertex is elliptic. Kill the first mode
identically and test across the edge at $p$ against
\eqref{threemodes} on the far side. Now $M_{22}$ has order five
from mode two, whereas the mixed entries have orders at least
four and five. This is impossible by \eqref{minor}. Since no sphere
joins two retained positive vertices, this proves all assertions.
\end{proof}

\subsection{A sphere with elliptic leaves}
It remains to bound the genus when there is no retained positive
vertex. Apart from two elliptic curves joined directly, the whole
tree must then consist of one sphere and its elliptic leaves.

\begin{lemma}\label[lemma]{manytails}
If a ramified fiber consists of a sphere with $k$ elliptic leaves,
then $k\le14$.
\end{lemma}
\begin{proof}
Suppose $k\ge15$. Take finite distinct positions $p_i(t)$ on the
sphere, fixing three of them, and write $q_i=t\alpha_i(t)$ for
the node parameters. Use on each capped elliptic curve the
coordinate given by integrating its normalized holomorphic
differential. Its only nonzero mode is the first. We may choose
the $p_i(t),\alpha_i(t)$ even by equivariance. Use $p_i$ without
argument for the central value.

A differential on the sphere incident to the $i$-th mark in
mode $b$ returns to the sphere as a negative primitive in mode
$a$ with multiplier
\[
               R^i_{ab}=\frac{q_i^{a+b}}{ab}\,B^i_{ab}.
\]
In the integral coordinate the elliptic kernel has the expansion
\eqref{ell} with coefficients $C_s^i(t)$ even in $t$, and
$B^i_{ab}$ is the negative of its coefficient in bidegree
$(a-1,b-1)$. Thus $R^i_{ab}$ vanishes if $a+b$ is odd.
Let $s$ be the first positive order in $t$ at which a position,
a scale $\alpha_i$, or a return matrix changes. Then $s=2,4$ or
$6$, since $C_4^i(0),C_6^i(0)$ cannot both vanish.

Divide the cross pairing at $i\ne j$ by $t^2$ and by its nonzero
leading coefficient. The result is constant by \eqref{graph}.
At order $s$ there is the linear change of the leading term
$\alpha_i\alpha_j/(p_i-p_j)^2$, and there can only be one return
at a third site $h$. Consequently
\begin{equation}\label{sphereidentity}
 0=u_i+u_j+\frac{v_i-v_j}{p_i-p_j}
     +\sum_{h\ne i,j}\ \sum_{\substack{2\le d\le s\\ d\ {\rm even}}}
       c_{h,d}\frac{(p_i-p_j)^d}{(p_i-p_h)^d(p_j-p_h)^d}.
\end{equation}
Here $u_i=[t^s]\alpha_i(t)/\alpha_i(0)$,
$v_i=-2[t^s]p_i(t)$ and, up to a common nonzero factor for each $d$,
$c_{h,d}=[t^s](q_h^d C_d^h(t))$. Indeed the sphere transfers from
mode one at $i$ to $b$ at $h$ and from $a$ at $h$ to one at $j$
give the factors $-b/(p_i-p_h)^{b+1}$ and $-a/(p_j-p_h)^{a+1}$.
The factors $a,b$ cancel the denominator of $R^h_{ab}$, and the
binomial expansion of $(z-w)^{d-2}$ gives the stated sum for
$a+b=d$. At its own mark the sphere has no regular correction.

We show that every $c_{h,d}$ is zero. Otherwise let $D$ be the
largest $d$ with some nonzero coefficient. Multiply
\eqref{sphereidentity} by $(p_i-p_j)^D$. Complete the resulting
off-diagonal matrix to a matrix $M$ in which each term is a
polynomial of degree at most $D$ in $p_i$ with coefficients depending
on $j$, or the transpose of such a term. The diagonal can be
chosen to be
\begin{equation}\label{diagmatrix}
                   M_{ii}=-\binom{2D}{D} c_{i,D}.
\end{equation}
Here is the completion explicitly. The position and scale terms
already have the required form with zero diagonal. For the summand
at $h,d$, put $X=p_i-p_h$, $Y=p_j-p_h$ and expand
\[
                       (X-Y)^{D+d}X^{-d}Y^{-d}.
\]
Each pair of exponents sums to $D-d\ge0$, and each exponent is at
most $D$. Extend each negative power by zero at the origin and use
$0^0=1$. Sum the expanded expression over all $h$. At $h=i$
only the term with exponent zero in $X$ survives, giving
$\binom{D+d}{d}Y^{D-d}$, and similarly at $h=j$. Subtract both
endpoint terms with their coefficients. This gives the desired
off-diagonal entries and preserves the asserted polynomial form.
At $i=j$ the sum contributes only for $h=i$ and $d=D$, and the
two subtractions then give \eqref{diagmatrix}.

Now $M$ is diagonal by \eqref{sphereidentity}. Its bilinear
pairing vanishes on the annihilator of evaluations of polynomials
of degree at most $D$. This annihilator contains
\[
  \big(w_i f(p_i)\big)_i,\qquad
  w_i=\prod_{j\ne i}(p_i-p_j)^{-1},\qquad \deg f\le k-D-2 ,
\]
by Lagrange interpolation. Hence
$\sum_i M_{ii}w_i^2 f(p_i)g(p_i)=0$ for all such $f,g$.
Their products span polynomials through degree
$2(k-D-2)\ge k-1$ since $k\ge2D+3$. This forces $M=0$,
contrary to the choice of $D$.

Finally \eqref{sphereidentity} on the three fixed positions forces
their three scale changes to vanish. Pairing every other position
with these three gives $u_i=v_i=0$ for all $i$. All returns of
order $s$ vanish as well, contradicting the definition of $s$.
\end{proof}

\section{Deformations of a component and the Hodge metric}\label{sec:local}

We now study a single positive component. At a branch its first
deformation is invisible to the first derivative of the period
map. The second derivative detects the square of this deformation.
After deriving the formula in local coordinates we will use the
Hodge metric to relate the size of its support to the rank of the
component block.

\subsection{The odd deformation and its support}
At a branch, let $C$ be a positive component of genus
$h\ge3$ or the whole smooth curve. Choose the affine
coordinate of the hyperelliptic line with infinity unbranched
and away from the node marks. Write
\[
  y^2=D(x),\qquad \deg D=2h+2,\qquad n=h-1 .
\]
Write $S_m=H^0(\PP^1,\OO(m))$, represented by polynomials
of degree at most $m$, with $S_m=0$ for $m<0$.
The canonical forms are $f(x)dx/y$
for $f\in S_n$. The even and odd quadratic differentials
are $S_{2n}(dx/y)^2$ and $S_{n-2}(dx)^2/y$ respectively.
Equivariance over $t\mapsto-t$ places
the first unpointed deformation of $C$ in the negative eigenspace
of $H^1(C,T_C)$. By Serre duality it is given by a functional
$\eta\in S_{n-2}^*$.
Use the terminology of support on a divisor, including
nonreduced divisors, for a functional factoring through
restriction to that divisor. Let $a$ be the least degree
of a supporting divisor $D_0$ of $\eta$, taking $a=0$
when $\eta=0$. Fix one such $D_0$ and put
\[
  D_0=\sum_p l_p[p],\qquad a=\sum_p l_p,\qquad
  w_0=\#\{p\in\operatorname{supp}D_0:D(p)=0\}.
\]
Thus $w_0$ counts distinct branch values in the support,
regardless of multiplicity. We call the points in
$\operatorname{supp}D_0$ \emph{active sites}. Move the
unbranched infinity if necessary to avoid $D_0$ too. These support conditions are intrinsic
for sections of the indicated line bundles.
At a spherical attachment we always take the
deformation of the pointed positive component
before gluing. A choice of the affine coordinate on
the sphere is understood, with its marked disks
given by differences in that coordinate. All uses
of the odd first deformation below can be made in
one such plumbing presentation. In particular we need no
invariance of this class under a change in the choice of caps.

For a functional $\ell$ on $S_N$ the least support
degree is the first $b$ with a nonzero apolar polynomial,
that is, $A\in S_b$ with $\ell(A S_{N-b})=0$.
This follows by taking the zero divisor of $A$.
Dimension gives $b\le\lfloor N/2\rfloor+1$, so $2a\le n$
here. We will also use the following rank version. If
$N=2n$ and the Hankel pairing $\ell(fg)$ on $S_n$
has rank $r_0<n+1$, its least support degree is $r_0$.
In fact the quotient by the apolar ideal has symmetric
Hilbert function by the perfect pairings in complementary
degrees. From degree $b-1$ on this function is nonincreasing,
since the products of any nonempty polynomial space with
$S_1$ have dimension at least one more, by leading degrees.
Since $b\le n$ by the rank hypothesis, symmetry forces its
middle value to be $b$. The zero functional gives the
same assertion directly.

\subsection{Disk changes and principal parts}\label{sec:glue}
We describe the unpointed deformation by changes on
disks at finitely many sites. At an unbranched site
use both points of the orbit. At a finite site $p$
write $x-p=z^d$, where $d=1$ off branching and $d=2$
at a branch point of the hyperelliptic map.
A deformation at an orbit of points is described by gluing an inner disk
with coordinate
\[
 w=F(z)=z+\sum_{j\ge1}t^j v_j(z)
\]
to the exterior, using principal parts $v_j$ in the exterior coordinate
$z$, taken to have only strictly negative powers of $z$.
Use opposite signs on paired charts at odd orders and equal signs at even
orders. At a fixed point require $v_j(-z)=(-1)^{j+1}v_j(z)$.
At each successive order the freedom, fixing lower orders, is a torsor
under $H^1(C,T_C)$ of the indicated parity. This follows by subtracting
the transition maps modulo the next power of $t$, and averaging coordinate
changes for equivariance. The effect of a new $v_j$ is Serre duality by
residues against the displayed quadratic differentials. Thus arbitrary
jets dual to $S_{n-2}$ at odd orders and to $S_{2n}$ at even orders can
be used, allowing enough principal parts. Enlarging the set of charts
is harmless.
For example in a disk over an unbranched site
the pairing of $v_j$ with a quadratic differential
$R(z)(dz)^2$ is the residue of $v_jR\,dz$.
At a Weierstrass site the even quadratic
differentials have coefficient a unit in $z^2$
times a polynomial in $p+z^2$, and the odd ones
have one additional factor $z$. In particular
represent the first deformation on
$D_0=\sum l_p[p]$ by poles of orders $d l_p$.
The residue pairing is triangular, with nonzero top
coefficients by minimality. At even orders a functional
on $S_{2n}$ supported with length $m$ at one site can be
represented there by a pole of order at most $d(m-1)+1$.
We may change a representative for the same unpointed
class at order $j$ and choose the order-$j$ pointed
and all higher data anew. Indeed the difference of the
two order-$j$ transition data is a coboundary and can
be removed by coordinate changes equal to the identity
through order $j-1$. The remaining pointed discrepancy
comes from motions of the marks, by the exact sequence
of $T_C(-D_{\rm marks})\hookrightarrow T_C$.
The order-$j$ change on a marked disk does not change
the smoothing datum at this order, since its parameter
has zero constant term. Now continue by successive
lifting as in \cref{sec:cross}. In particular when
we deduce a constraint on an odd class from a
later period coefficient, we can return to the
order of that class, keep its earlier data, and
repeat all subsequent normalizations. This operation
does not assert that the higher representatives
are unchanged.

At a mark on $C$ use its disk coordinate $w$ with
center of plumbing $d_0(t)$, an odd series vanishing
at zero, and coordinate $\zeta=w-d_0(t)$. A mark
with no deformation poles still has such a chart,
with $F(z)=z$. Call a mark ordinary if the neighbor
is positive and spherical if it is rational. The
plumbing parameter $q$ then has order two or one,
respectively.

\ltitle{The change of a primitive}
Use the following two matrices at a disk, writing $F$
for its coordinate change and setting $d_0=0$ if
there is no mark.
\begin{align*}
 G_{ab}&=[Z^{-a}z^{-b}]\log\frac{F(Z)-F(z)}{Z-z},\\
 T_{ab}&=[Z^{-a}](F(Z)-d_0)^{-b},\qquad a,b\ge1 .
\end{align*}
Indeed the regular primitive for the input mode $a$
is the polynomial
$-[Z^{-a}]\log((F(Z)-w)/Z)$ in $w$. At $w=F(z)$
it equals $z^a/a-\sum_b G_{ab} z^{-b}$ by expansion.
Its regular differential coefficient of index $b$
in $\zeta$ is $T_{ab}$ by differentiation. Conversely
a principal primitive $\zeta^{-b}$ gives only negative
powers outside, with coefficients $T_{ab}$.
For an input supported on $C$, the regular differential
coefficients on the inside of a marked disk produce
negative primitives there through the branch, by the
return matrix
\[
               R_{ab}=\frac{q^{a+b}}{ab} B^{\rm branch}_{ab}.
\]
Here the entire subtree on the other side is taken as
one capped branch. At an ordinary mark the return has
order at least $2(a+b)$. At a spherical mark it has
order at least $a+b+2$ since on an affine sphere the
regular kernel at the same mark vanishes, and a return
from a further neck costs at least two powers.
In both cases the order-four term has only indices
$(1,1)$. Put $R=0$ off the marks.

\ltitle{The period pairing}
Here and in the local computations below $G,T,R$ and $L$ denote
matrices of power series. Take the block sum over all disks of
$L=G-TRT^{\mathsf t}$ and use $B$ for the matrix of regular
corrections on
the fixed component $C$ at all the sites. For input
column $h_0$ of differential coefficients the negative
exterior primitives $c$ satisfy
\[
 c=-L(h_0+Bc).
\]
Indeed $h=h_0+Bc$ is the regular differential column
on the exterior. In the absence of the neck the
polynomial primitive above gives negative parts
$-Gh$ there and regular inner differential
coefficients $T^{\mathsf t}h$. The return at
the neck gives inner negative parts
$RT^{\mathsf t}h$, hence exterior negative parts
$TRT^{\mathsf t}h$. Since a negative primitive in
$\zeta$ gives only negative powers on the exterior,
there is no further regular column to add at this
stage. Thus,
up to a common nonzero factor, the diagonal period block
is the pairing of the holomorphic inputs with
\begin{equation}\label{schiffer}
                        L-LBL+LBLBL-\cdots .
\end{equation}
This follows also directly by subtracting the original
holomorphic differential on the exterior, solving for
each principal part with zero holomorphic projection,
and using the bilinear relations to find its cohomology.
Every coefficient uses only finitely many modes. In
particular $B$ here is fixed, even when the component
varies by the disk changes. Between Weierstrass sites
$B$ preserves mode parity, and
\begin{equation}\label{B22}
 B_{22}(p,q)=-2/(q-p)^2\quad(p\ne q)
\end{equation}
in the chosen coordinates, by the exact primitive
$1/(x-p)$.

\subsection{Second differences and the ordinary derivative}
Write $Q=P_C$ for the diagonal block in \eqref{graph}.
For a symmetric pairing on $S_n$ write $\Delta^2 Q$
for precomposition by $(x_1-x_2)^2$ on polynomials
of bidegree $(n-2,n-2)$ or less. Its kernel is precisely
the space of Hankel pairings, since a symmetric relation
among the products is divisible by $(x_1-x_2)^2$.
Here $\Delta^2 Q$ is symmetric. We say that a pairing is
supported on a divisor if it factors
through restriction to the divisor in both variables.

\begin{lemma}\label[lemma]{secondderivative}
At a branch the diagonal period block satisfies
\begin{equation}\label{difference}
        \Delta^2 Q=c\,\eta\otimes\eta,\qquad c\ne0,
 \qquad Q=\text{a Hankel pairing}+
                 \text{a pairing supported on }2D_0 .
\end{equation}
\end{lemma}
\begin{proof}
For the second assertion use \eqref{schiffer} in order
two. The terms of this order are the linear part at $v_2$
which is Hankel by the residue formula, the quadratic logarithm in $v_1$
and the product $-G_1 B G_1$ with $G_1=[t]G$.
A first-order
pole of order $dl$ uses inverse indices at most $dl$,
and its square in the logarithm has both indices at
least two and sum at most $2dl+2$. Thus the latter
uses at most the first $2l$ Taylor coefficients in
$x-p$ of a holomorphic input. The product $G_1 B G_1$ uses
at most the first $l$ coefficients at each end with local length
$l$. No return enters this order.

For the first assertion represent $\eta$ by opposite
simple poles at unbranched pairs, by interpolation.
For $v_1=-c_p/z$ at one sheet the linear logarithm
has entry $c_p$ in mode $(1,1)$ and the square term
has entry $-c_p^2/2$ in mode $(2,2)$. After applying
$\Delta^2$ the pair contributes $2c_p^2/y(p)^2$
times evaluation squared. Between distinct pairs the
two first-order terms in $-G B G$ give
$2c_p c_q/(y(p)y(q))$ after differencing. Indeed the
first pole applied to a holomorphic input gives the
same primitive on both sheets up to a common scalar,
hence the transfer is by $1/(x-p)$.
The residue formula expresses $\eta$ as a fixed nonzero
multiple of $\sum_p c_p\ev_p/y(p)$, so these are precisely the
coefficients of the asserted tensor up to a common nonzero
factor. A different representative of the first class gives
the same answer, since a change at second order contributes
only a Hankel pairing.
\end{proof}
The same computation by polarization
applies to the part quadratic in any two odd disk
changes when the other factors are absent.

At an unramified point the block $Q$ is the usual
infinitesimal period pairing on its component. Indeed
there is no return of order one. In particular
$Q(v,w)$ depends linearly on the product $vw$ of
canonical forms. The same is true of any linear
combination of squares of evaluations at points.

\subsection{When a large component forces a star}
We allow a smooth curve as a star with zero tails.
\begin{lemma}\label[lemma]{star}
In an unramified fiber a component of gonality greater
than three is the center of a star with elliptic leaves.
At a branch, a component of genus at least three with
$\eta\ne0$ has the same property. In the first case
the first two modes are independent as rows on its
canonical system at each mark. In the second case the
rows $H_1(0),H'_2(0),H_3(0)$ of the capped side
are independent there.
\end{lemma}
\begin{proof}
For $e=1$ this is \cref{ordinarytree} and the
gap sequence.
For $e=2$ let the mark on $C$ be at $x=z^2=0$.
On $x^2 f(x)dx/y$ the variation $H'_2(0)$ is a nonzero
constant times $\eta(f)$. To see this take simple
opposite poles at unbranched pairs away from the mark.
The correction from a pole at $p$ has primitive
proportional to $p^2 f(p)/(y(p)(x-p))$ by the
two-sheet calculation for \eqref{difference}.
Differentiation at $x=0$ cancels $p^2$. The motion
of the mark or its coordinate has no effect on this
coefficient for a form vanishing to order four, and
other plumbings do not return in order one.
The rows $H_1(0),H_3(0)$ are independent by the gap sequence
and vanish on this subspace. This proves the asserted independence.

For an input supported on $C$ in the kernel of $H_1(0)$, kill
the first mode identically. Its correction has order at least
two by parity. Thus the pair $(b,c)$ in \eqref{threemodes} is
given by $H'_2(0),H_3(0)$ on that kernel. We can make $c=1$
and choose $b$ arbitrarily. This contradicts
\eqref{eq:adjacent} for a direct retained edge and
\eqref{sphereeq} for a sphere. Hence all neighbors of $C$ are
elliptic leaves attached directly.
\end{proof}

\subsection{Rank estimates from the Hodge metric}\label{sec:rank}
For the smooth nonhyperelliptic case compare
\cite[Proposition 4]{note}, which also uses the
Hodge metric and multiplication by a pencil.
The diagonal block $Q$ need not be a partial isometry.
We first modify it by squares of evaluations, which preserve
the product relations just derived.

Consider a symmetric contraction $P$ with a central block $Q$ of size $h$,
branches with diagonal blocks $D_i$, zero blocks between
different branches and cross blocks $w_i z_i^{\mathsf t}$
from the center. Normalize $\|z_i\|=1$ and omit branches
with zero cross block. Write $W_0=(w_i)$. Let $t_0$ be
the rank of the compression of $I-P\bar P$ to the center
and the lines $\CC z_i$ on the branches.
\begin{lemma}\label[lemma]{completion}
There are at most $h+t_0$ branches with nonzero cross
block. One can add a linear combination of the
$w_i w_i^{\mathsf t}$ to $Q$ to obtain a symmetric
matrix $Q'$ with at least $h-t_0$ singular values
equal to one.
\end{lemma}
\begin{proof}
Write $C_0=\operatorname{diag}(c_i)$ and
$S=\operatorname{diag}(s_i)$, where
\[
 c_i=z_i^{\mathsf t}\bar D_i z_i,\qquad
 s_i=1-\|D_i\bar z_i\|^2\ge \|w_i\|^2>0 .
\]
The compression $E$ of $I-P\bar P$ to the center
and the lines $\CC z_i$ is
\[
 E=\begin{pmatrix}
   I-Q\bar Q-W_0W_0^*&-Q\bar W_0-W_0 C_0\\
   (-Q\bar W_0-W_0 C_0)^*&S-W_0^{\mathsf t}\bar W_0
 \end{pmatrix}.
\]
Thus $\rk S\le h+t_0$ by the lower right block.
Choose $p_i$ with $|p_i|^2=|c_i|^2+s_i$ and put
$B=\operatorname{diag}((c_i+p_i)/s_i)$. Then for
$Q'=Q+W_0 B W_0^{\mathsf t}$ we have
\[
        I-Q'\bar Q'=(I\ \ W_0 B)\, E\,(I\ \ W_0 B)^* .
\]
Indeed the scalar cancellation in this product is
$s_i|B_i|^2-2\operatorname{Re}(c_i\bar B_i)=1$,
where $B_i$ is the $i$-th diagonal entry.
This gives a positive semidefinite error of rank at
most $t_0$. By Takagi factorization there is a subspace
of codimension at most $t_0$ on which the pairing of
$Q'$ against arbitrary vectors is given by an antiunitary
involution on that subspace.
\end{proof}
In the situation of the tree each $w_i$ is a scalar
multiple of evaluation at a mark on the center. Through
a sphere the row on the opposite side combines the
evaluations on the other incident positive vertices
with nonzero factors, by the first transmission.
The block conditions continue to hold for a restriction
to a subset of positive vertices including the center.
Use $t_0=0$ for an already unitary $Q$, and at most
$u$ for the original $P$ by \eqref{graph}.

\begin{lemma}\label[lemma]{metric}
For the above compression in an unramified fiber, if
the component has a pencil of degree $d$ then
$h\le4d+3t_0$. For a ramified vertex of genus
$h\ge3$ one has
\[
                        h\le4a+4+3t_0.
\]
At a ramified star with center $C$ write $A_0\subset S_n$
for the projection of $A$ to $C$, $I$ for the polynomials
vanishing on $D_0$, and $c_1=\operatorname{codim}(A_0+I)$
in $S_n$. Then
\begin{equation}\label{eq:metric2}
                  h\le4a+4+3u-4c_1.
\end{equation}
On a general smooth fiber the first estimate gives
gonality at least $(r-2u)/4$.
\end{lemma}
\begin{proof}
By \cref{completion} take a subspace $A_1$ of
codimension $v\le t_0$ and an antiunitary involution
$J$ on it with
$Q'(f,h_0)=\langle h_0,Jf\rangle$ for $f\in A_1$
and arbitrary $h_0$, the metric being linear in its
first entry. In the unramified case use a meromorphic
function $x$ of degree $d$. For both $f$ and $Jf$,
denoted successively by $s$, require
\[
 xs\ \text{holomorphic},\qquad xs\in A_1,\qquad
 xJ(xs)\ \text{holomorphic}.
\]
Inside $A_1$ this costs at most $4d+2v$ complex
conditions. By the ordinary period formula and the
evaluation-square description one has
$Q'(xs,h_0)=Q'(s,xh_0)$ for $h_0=J(xs)$.
Thus for a nonzero such choice
\[
  \|xs\|^2=Q'(xs,h_0)=\langle x h_0,Js\rangle,\qquad
            |\langle x h_0,Js\rangle|<\|xs\|\,\|xJs\|.
\]
The bound is strict by Cauchy--Schwarz on the curve,
since $h_0$ cannot be proportional to $\bar x Js$
by holomorphicity and nonconstancy. The two choices of
$s$ give opposite strict inequalities. This proves
$h-v\le4d+2v$, including the last assertion of the
lemma using $A_1=(\ker P)^\perp$ on a smooth fiber.

In the ramified case take $x$ the hyperelliptic
coordinate. In addition require $s$ to vanish on $2D_0$
in the polynomial convention, for both choices.
By \eqref{difference} and the Hankel property of the
added evaluations, the same symmetry now holds.
Requiring $xs$ and $xJ(xs)$ to be holomorphic here
costs just one condition each time, since the
polynomials must have degree at most $n-1$ before
multiplication. Thus $h-v\le4a+4+2v$ as claimed.

For \eqref{eq:metric2} take $A_1$ to be the entire
unit singular subspace for $Q'$, so $v\le u$.
It is contained in $A_0$. Indeed the orthogonal
complement of $A_0$ consists of the vectors on $C$
that extended by zero belong to $\ker P$. They
are therefore killed by $Q$ and by each evaluation
at the marks, hence also by $Q'$.
The subspace of $A_1$ vanishing on $2D_0$ has
codimension at most $2a-c_1$ in $A_1$, since the
space of all polynomials vanishing on $2D_0$ is
contained in $I$. Once $xs$ is holomorphic it too
belongs to $I$, where the condition of belonging
to $A_1$ costs at most $v-c_1$. Indeed
$\operatorname{codim}(A_1+I)\ge c_1$. Using these
savings for both $s=f$ and $s=Jf$ gives
$h-v\le4a+4+2v-4c_1$ and proves \eqref{eq:metric2}.
\end{proof}

\begin{lemma}\label[lemma]{tails}
At a ramified star of central genus $h\ge3$ with
$d=g-h$ elliptic tails,
\[
                         2d\le h+3u+3 .
\]
\end{lemma}
\begin{proof}
Take $M=\bar W_0$ in the notation of \cref{completion},
with $z_i=1$ in each elliptic factor. Thus $M^*$ takes
scaled evaluations on the center. By the lower right
block of the compression in that proof,
\[
  G=M^*M=S-E_1,\qquad S>0\ \text{diagonal},\qquad
                              \rk E_1\le u .
\]
Use the hyperelliptic coordinate $x$ and set
$R=\diag(x(p_i))$ for the marks $p_i$. For any
holomorphic differential $v$ with $xv$ holomorphic,
$M^*(xv)=R M^* v$.

Take $z\in\CC^d$ satisfying
$E_1 z=E_1Rz=E_1\bar R z=0$ and put $f=Mz$,
$k=M\bar R z$. Require $xf,xk$ to be holomorphic
and $xf$ to be in $\operatorname{im} M$. These last requirements
cost at most $2+h-\rk M$ conditions, with
$\rk M\ge d-1$ by $d\le h+1$ and interpolation.
Now $M^*(xf)=R G z=G R z$, so $xf=MR z$.
Consequently $\|xf\|=\|k\|$, by the three conditions
on $E_1$ and diagonality of $S$. If $z\ne0$, then
$\|f\|^2=z^* S z>0$ and
\[
   \|k\|^2=|\langle xk,f\rangle|<\|k\|\,\|xf\| .
\]
The equality is by the evaluation identity, and strictness
follows since $k$ cannot be proportional to $\bar x f$.
Thus $z=0$, so $d\le3u+2+h-d+1$.
\end{proof}

\section{Relations among differentials with constant periods}\label{sec:prim}
We first consider large support for the odd deformation.
Because the classes in $\ker P$ have constant periods, each
positive-order coefficient of an Abelian integral along such a
class is a meromorphic function. We use relations between these
functions to bound the number of independent classes in $\ker P$.
The small-support case will be excluded in \cref{sec:sparse}.
\begin{proposition}\label[proposition]{p:prim}
Suppose $g\ge1000$ and a vertex at a branch has
genus $h\ge500$ with $10a-3w_0>h-40$, where $w_0$
counts distinct branch values in the support of $D_0$.
Then $u/g<0.061$. The table gives additional upper
bounds on $u$ where indicated.
\[
 \begin{array}{c|ccc}
           & h\ge0.96g & h\ge0.91g & \text{all }h\\\hline
 a\le0.29h & 29 & 30 & 37\\
 a\le0.313h & 46 & 47 & 56
 \end{array}
\]
If $h\ge0.96g$, $a\le0.29h$ and $u=27,28,29$, respectively,
then $a<h/4$ and $c_1$ in \eqref{eq:metric2} is at
most $9,5,2$, respectively.
\end{proposition}

The proof occupies the rest of the section. We first construct
a decreasing sequence of spaces of polynomial relations. In
passing to the next space, the apparent new equations come
from many derivatives of the deformation. A cancellation in the
Taylor substitution leaves only its first derivative
(\cref{highderivative}). The resulting pole bounds give the
dimension estimate \eqref{eq:bootstrap} in the first range and
a second estimate \eqref{eq:largesupport} when $3a-w_0$ is
large.

By \cref{star} the fiber is a star with this center,
possibly smooth. Use the coordinates of \cref{sec:glue}
and write $\iota$ for the central involution. There are
at most $h+1$ marks by \cref{valence}. The projection
of $\ker P$ onto the center has kernel of dimension
at most one. Indeed the cross columns are nonzero
multiples of evaluations at distinct marks and have
rank at least the number of tails minus one.

\subsection{Primitive expansions}
Use the representative of the first deformation on
$D_0$ described in \cref{sec:glue}. In all expansions use the
inverse gluing, expressing the
exterior $x$ in the coordinate on the inner disk, with
central value $x$ and first coefficient $\xi$.
On a punctured disk this is the ordinary Taylor substitution
$x\mapsto x+t\xi+O(t^2)$, valid on both sheets. In
particular $\xi$ has pole order
\[
 s_p=l_p\quad\text{at either point off branching},\qquad
 s_p=2l_p-1\quad\text{at a branch point}.
\]
At other sites $\xi=0$. In the second case the factor
$2z$ comes from differentiating $x=p+z^2$.

For an input in $\ker P$ with central polynomial $f$, take a local primitive of its
varying differential on the exterior, written
\[
 W_0+tW_1+t^2W_2+\cdots,\qquad W'_0=f/y,
\]
where primes denote $d/dx$ on the unbranched set and
then meromorphic continuation. For $i\ge1$ each $W_i$
is a single-valued meromorphic function on $C$. Indeed
its differential has all periods zero on the exterior,
including the circles of the excised disks. The coefficient
functions have only finite poles at the excised sites
by the gluing substitution applied successively to the
inner Laurent expansion, whose negative powers at each order
are finite by plumbing. Constants in
the primitive on the overlap do not affect this assertion.
Equivariance and the action by minus identity on cohomology
at $t=0$ imply that constants may be chosen so that
$\iota^* W_i=(-1)^{i+1} W_i$. To see this, the equivariance
identification of the cohomology local systems is constant
in the marking and the transported holomorphic representative
is unique. Take the indicated parity projection on
primitives. All choices can be made linearly in the input.

Take a subspace of dimension $v$ in $\ker P$ projecting
injectively to the center. Let $f$ now denote a column
of the central polynomials of a basis, and $W_i$ the
corresponding columns of primitives. In this section $K<h$ denotes a positive integer
to be chosen later. We seek polynomial rows $\mathbf p$ of degree at
most $K$ with $\mathbf p f=0$, then impose successively more relations
involving $\mathbf p,\mathbf p',\ldots$ until the only such row is zero. Counting
the equations bounds the initial number $(K+1)v$ of parameters.

For later use, a row times $W_i$, $i\ge1$, has
pole order at most $K$ at both infinities. If
it is even under $\iota$ and has no finite poles
it is a polynomial of degree at most $K$. If it
is odd it can be written $yL(x)$ where $L$ is rational,
with a zero of order at least $h+1-K$ at infinity.
At a branch point above $p_*$ the order of $yL$
is $1+2\ord_{p_*} L$. Thus if the degree of the finite
pole divisor of $L$ is at most $h-K$, the odd
function vanishes.

\ltitle{The primitive on a marked disk}
Write $V_l(w)$ for the inner primitive coefficients
obtained by substitution. They are regular at disks
without a mark. At a mark over $p_i$ use $x=p_i+w^2$
in the inner chart at time zero and $\zeta=w-d(t)$
for the pointed coordinate, writing $d=d_0$ for the
motion of the mark. Fix the constant of $V_0$ to be
zero there. Use the integral of the normalized
elliptic input as the elliptic coordinate and let
$\gamma_i$ be the column of its input coefficients.
The negative primitive in $\zeta$ is
\begin{equation}\label{eq:return}
 q\gamma_i/\zeta+
 \sum_{a',b\ge1} q^{a'+b} C_{a'b}(t) H_b(t)\zeta^{-a'} .
\end{equation}
Here $H_b$ is the regular differential coefficient
of index $b$ in $\zeta$, and $C_{a'b}$ are holomorphic
scalars. Indeed the incoming regular coefficients
on the central side give negative primitives on the
elliptic side, whose regular corrections give the
terms in the sum by the reverse crossing. This
equation uses the actual regular coefficients, so
also includes all iterated returns. The singular
terms in \eqref{eq:return} expand only in negative powers of $w$.
In particular $V_1$ is regular, $V_2$ has at most
a simple pole, and $H_b$ is obtained by translating
the regular parts of the $V_l$ and differentiating.

The following identity also holds for arbitrary normalized
inputs, with $f$ and $\gamma_i$ now denoting their central and
tail coordinates as above.
\begin{equation}\label{eq:eval}
                   H_1(t)\in\operatorname{span}\{f(p_i),\gamma_i\}
                    \quad\text{coefficientwise}.
\end{equation}
In fact the first mode is the only one pairing against
the elliptic holomorphic input in its integral coordinate.
Thus the period change on that tail is a nonzero constant
times $q H_1(t)$ plus the intrinsic change on the elliptic
component, a scalar times $\gamma_i$. By \eqref{graph}
the former contribution on pure central inputs has to be
proportional to evaluation at $p_i$, and on inputs on any
other tail it is zero. In particular, if a pure central input
vanishes at this mark, then its first mode here vanishes
identically. The same holds for any input in $\ker P$ whose
coefficient on this tail is zero, since the total period
change is then zero and so is the intrinsic term.

\subsection{Identities at the marks}
For $J\ge1$ let $S(J)$ be the space of polynomial rows
of degree at most $K$ satisfying
\begin{equation}\label{eq:constraints}
 \begin{aligned}
  \mathbf p^{(j)} f&=0 && (j<J),\\
  \mathbf p^{(j)} W_i&=0 && (i\ge2\text{ even},\ j+i\le J),\\
  \mathbf p^{(j)} W_i'&=0 && (i\ge1\text{ odd},\ j+i<J).
 \end{aligned}
\end{equation}
Here $j\ge0$ and superscripts in parentheses denote
ordinary derivatives in $x$. The distinction between
$W_i$ and $W_i'$ is useful. For odd $i$ only a
derivative of the primitive occurs when we make a
nonconstant substitution at a higher order.

For $\mathbf p\in S(J)$ Taylor substitution gives
\begin{equation}\label{eq:innerouter}
 \begin{aligned}
     \mathbf p^{(j)}V_l&=\mathbf p^{(j)}W_l && (l\ge1,\ j+l\le J),\\
     \mathbf p^{(j)}V_l'&=\mathbf p^{(j)}W_l' && (l\ge1,\ j+l<J).
 \end{aligned}
\end{equation}
Indeed every lower term in the first identity involves
$\mathbf p^{(j)} W_i^{(m)}$ with $i<l$, $1\le m\le l-i$.
It vanishes by the product rule and \eqref{eq:constraints},
using $W_0'=f/y$ for $i=0$. Differentiate and subtract
the identity with $j+1$ to get the second.

\begin{lemma}\label[lemma]{markregularity}
For $J\ge2$ and $\mathbf p\in S(J)$ the following assertions hold.
\begin{enumerate}
\item $\mathbf p^{(j)}(p_i)\gamma_i=0$ at every mark, for $0\le j<J$.
\item $\mathbf p^{(j)}W_l$ has no finite pole if $l\ge1$ and $j+l\le J$.
\item $\mathbf p^{(J+1-l)}V_l$ is regular on each inner disk for
$1\le l\le J+1$.
\end{enumerate}
\end{lemma}
\begin{proof}
For $0\le j\le J-2$ we have
$\mathbf p^{(j)}(x)V_2=0$, so comparison of simple poles in
\eqref{eq:return} gives $\mathbf p^{(j)}(p_i)\gamma_i=0$.
We can gain one further derivative. We explain
the calculation for $\mathbf p$ itself and then apply it to
each $\mathbf p^{(j)}$ with $j\le J-2$. We have
\begin{equation}
                    \mathbf p'(p_i)\gamma_i=0 .\label{eq:gam}
\end{equation}
In fact $\mathbf p(p_i)[t^2]H_1=0$ by \eqref{eq:eval}.
The coefficient of $t^2$ in $H_1$ is
$[w^1]V_2$ plus terms from translating the
regular $V_1,V_0$. These translation terms
vanish after multiplication by $\mathbf p(p_i)$.
For $V_1$ use $\mathbf p(x)V_1'=0$, multiplying by $2w^2$
and taking the coefficient of $w^2$. For $V_0$ its derivative
in $w$ is a unit times $f(p_i+w^2)$, so the
needed coefficients through $w^2$ vanish after
multiplication by $\mathbf p(p_i)$ since $\mathbf p f=\mathbf p' f=0$.
Thus $\mathbf p(p_i)[w^1]V_2=0$. Now compare the
coefficient of $w$ in $\mathbf p(p_i+w^2)V_2=0$.
The only remaining term is $\mathbf p'(p_i)$ times the
nonzero scalar multiple of $\gamma_i$ in the
simple pole, proving \eqref{eq:gam}.

Thus we have
\begin{equation}
 \mathbf p^{(j)}(p_i)\gamma_i=0\qquad (0\le j\le J-1).\label{eq:gamh}
\end{equation}
\ltitle{A bound on the Taylor coefficients}
We use a weight estimate for $0\le l\le J$ at
each marked disk. For $m\ne0$, and also for $m=0$
when $l$ is even, we claim
\begin{equation}
 \mathbf p^{(j)}(p_i)[w^m]V_l=0
 \quad\text{if}\quad j+l+\lfloor m/2\rfloor\le J-1,
 \qquad j\ge0.\label{eq:weight}
\end{equation}
Proceed by induction on $l$. For $l=0$ use the
description of the derivative of $V_0$ and the vanishing of its
constant, expanding $\mathbf p^{(j)}(p_i)$ as the Taylor
series from $x=p_i+w^2$ back to $p_i$.
For $l\ge1$ consider first the negative coefficients
in \eqref{eq:weight}. They satisfy the stronger assertion with
$j+l+\lfloor m/2\rfloor\le J$ in place of the
displayed bound. For the input term in \eqref{eq:return} with
$m=-1-c$ we have $l\ge2+c$ since $d(t)=O(t)$.
Thus $l+\lfloor m/2\rfloor\ge1$ and \eqref{eq:gamh} suffices.
For a return in \eqref{eq:return} write $m=-a'-c$. A contributing
regular coefficient $[w^{b+e}]V_{l'}$ must satisfy
\[
 l\ge 2(a'+b)+c+e+l',\qquad c,e\ge0 ,
\]
where $c,e$ come from the two translations.
In particular
$l+\lfloor m/2\rfloor\ge
1+l'+\lfloor(b+e)/2\rfloor$,
so the induction hypothesis \eqref{eq:weight} applies.

These negative coefficient vanishings show that
$\mathbf p^{(j)}(x)V_l$ has no poles for $j+l\le J$,
by expanding the row in powers of $w^2$.
Together with \eqref{eq:innerouter} this shows that
$\mathbf p^{(j)} W_l$ has no finite poles for $j+l\le J$.

For $m\ge0$ in \eqref{eq:weight} and even $l>0$ use
$\mathbf p^{(j)}(x)V_l=0$ and take the coefficient of $w^m$.
For odd $l$ we only need $m>0$, so $j+l<J$. Use
$2w^2 \mathbf p^{(j)}(x)V_l'=0$, which multiplies the
coefficient of $V_l$ at exponent $m$ by $m$ and
removes the constant coefficient. In either case
terms involving smaller exponents of $V_l$ have the
same weight $j+l+\lfloor m/2\rfloor$ and vanish
successively. This proves \eqref{eq:weight}.

\ltitle{One further order}
Set $R=J+1$. We show that $\mathbf p^{(R-l)}(x)V_l$ is regular
for $1\le l\le R$. For $l=1$ there is no
plumbing contribution. For $l=2$ use \eqref{eq:gamh} with
$j=R-2$. For $l\ge3$ the input term of \eqref{eq:return}
has $m=-1-c$ with $c\le l-2$. To get a negative
exponent after expansion of the row in $w^2$
requires at most $\lfloor c/2\rfloor$ further
derivatives of the row. Hence the total derivative
order is at most $R-l+\lfloor(l-2)/2\rfloor
\le R-2$, as needed in \eqref{eq:gamh}.
For a return term, its coefficient
$[w^{b+e}]V_{l'}$ can be paired with at most
$\lfloor(a'+c-1)/2\rfloor$ further derivatives.
The estimate
\[
 R-l+\lfloor(a'+c-1)/2\rfloor+
       l'+\lfloor(b+e)/2\rfloor\le R-2
\]
follows from the preceding bound on $l$, so \eqref{eq:weight}
kills it. This proves the third assertion.
\end{proof}

We also use $R=2$ with $\mathbf p\in S(1)$ and the extra
hypotheses $\mathbf p(p_i)\gamma_i=0$ at all the marks.
In this case $\mathbf p'V_1$ and $\mathbf p V_2$ are regular directly
by \eqref{eq:return}, and $\mathbf p W_1=\mathbf p V_1$ has no finite
poles.

\subsection{The highest derivative}
Let $R\ge2$ be even and let $\mathbf p\in S(R-1)$, with the additional
conditions $\mathbf p(p_i)\gamma_i=0$ if $R=2$. Put $H=\mathbf p^{(R-1)}f$ and
\[
 B_0=-H/y,\qquad
 B_i=\begin{cases}
        \mathbf p^{(R-i)} W_i & i\ge2\text{ even},\\
        -\mathbf p^{(R-i-1)} W_i' & i\ge1\text{ odd}
      \end{cases}
                 \qquad (1\le i\le R).
\]
\begin{lemma}\label[lemma]{highderivative}
At every gluing site and for $1\le j\le R$, the following germ
is regular.
\begin{equation}
 \sum_{i=0}^j \frac{(-\xi)^{j-i}}{(j-i)!} B_i .\label{eq:top}
\end{equation}
\end{lemma}
\begin{proof}
Apply the row $\mathbf p^{(R-j)}$ to the order-$j$
primitive gluing, whose inner side after multiplication
is regular by \cref{markregularity} and the observation
for $R=2$. In each term involving $W_i$ with
$i<j$, derivatives of positive order less than $j-i$ vanish
after this multiplication, by the identities just proved and the given
relations. The top derivative has coefficient
$\xi^{j-i}/(j-i)!$ before multiplication. For
$i\ge1$, $i<j$, repeated product differentiation gives
$\mathbf p^{(R-j)} W_i^{(j-i)}=(-1)^{j-i} B_i$. For odd $i$
one starts with $W_i'$ and uses only $j-i-1$ product
differentiations, accounting for the minus sign in
$B_i$. For $i=0$ there are $j-1$ differentiations
of $f/y$, giving the same formula with $B_0$.

At $i=j$ odd we have
\[
             \mathbf p^{(R-i)} W_i-B_i=(\mathbf p^{(R-i-1)} W_i)'.
\]
The product inside the derivative has no finite
poles by the preceding regularity argument. It is
even, hence is a polynomial in $x$. Its $x$-derivative
is regular also at the Weierstrass points. This proves
\eqref{eq:top} in all cases. No higher coefficients
of the gluing enter it.
\end{proof}

\subsection{Counting the new equations}
We now take our $v$-dimensional space to be a complement
in $\ker P$ to the kernel of projection to the center.
Thus $v\ge u-1$, and $v=u$ if $d=g-h\le h$. Write $k=K+1$ and assume
\[
                       K\le a+1,\qquad K+a\le h .
\]
We begin with $kv$ parameters. Impose $\mathbf p f=0$ and
$\mathbf p(p_i)\gamma_i=0$ at the $d$ marks at cost at most
$h+K+d=g+K$. For each $s\ge2$, given $\mathbf p\in S(s-1)$,
we count the additional conditions to put $\mathbf p$ in $S(s)$.
Once $s>K$, $S(s)$ is zero since a row of degree
$j\le K$ would satisfy $\mathbf p^{(j)} f=0$.

Take $R$ the largest even integer at most $s$. Apply
\eqref{eq:top} to the row $\mathbf p^{(s-R)}\in S(R-1)$.
For $s=2$ use the imposed conditions at the marks, and
for $s=3$ use \eqref{eq:gam}. The new equations are exactly
\[
                       H=B_1=\cdots=B_R=0
\]
with $H=\mathbf p^{(s-1)}f$, since there is no test with
$W_s$ when $s$ is odd. We have
\begin{equation}\label{eq:atInfinity}
  \deg H\le n+K-2(s-1),\qquad
  B_i=O(x^{K-2(s-i)})\quad (0\le i\le R).
\end{equation}
Indeed if a column $G$ is $O(x^N)$ at infinity and
$\mathbf p^{(j)}G=0$ for all $j<b$, then $\mathbf p^{(b)}G$ is
$O(x^{K+N-2b})$. To see this write $z=1/x$ and
$\mathbf p=x^K \mathbf p_0(z)$. In the change of derivatives all
the lower terms vanish against $G$ by triangularity,
leaving just $x^K(-x^{-2})^b (d^b \mathbf p_0/dz^b)G$.
Apply this to $f,W_i,W_i'$ in the corresponding
products, with $N=n,0,-2$ respectively.

\ltitle{Two consecutive coefficients}
At each site of $D_0$ work with germs on $C$. Write
$O(1)$ for a regular germ and $O(\xi^b)$ for
$\xi^b O(1)$. For $i\ge1$, the function $B_i$ has no finite poles
away from these sites. At any other gluing site use
\eqref{eq:top} with $\xi=0$. Elsewhere observe that $W_i'$
for odd $i$ is the derivative of a rational function of $x$,
regular even at a branch value where $W_i$ is regular. We induct
on even $m=0,2,\ldots,R-2$, assuming $B_1,\ldots,B_m$
vanish and $\xi^m B_0$ is regular at the indicated sites.
When $m=0$ we allow a simple pole at a branch point.

Put $Y=\xi^{m+1} B_0$. The next two regularity conditions
give
\begin{align*}
 B_{m+1}&=Y/(m+1)!+O(1),\\
 B_{m+2}&=\xi\big(B_{m+1}-Y/(m+2)!\big)+O(1).
\end{align*}
Thus $B_{m+2}$ has poles of order at most $2s_p$,
with at most one additional order at a branch point
if $m=0$. As the index is even this function is
$yL(x)$ with finite pole divisor of $L$ bounded
by $2D_0$. For $m>0$ we can subtract one from the
pole bound downstairs at each active branch value.
Indeed the regular germ $\xi^m B_0$ is odd and
vanishes there, so $B_{m+2}$ has pole order at most
$2s_p-1$ there. The finite pole degree downstairs
for $L$ is thus at most $2a-w_0$ if $m>0$.

Suppose $B_{m+2}=0$.
If $Y$ had a pole, its nonzero leading term in the
second formula after the first substitution would
give a pole of $B_{m+2}$. Thus $Y$ is regular and
$B_{m+1}$ is a polynomial of degree at most $K-2$,
with
\begin{equation}\label{eq:Y}
            Y=(m+2)!\,B_{m+1}+O(1/\xi).
\end{equation}
In particular if $H=0$ all $B_i$ vanish. To check
this by the same induction, when $H=0$ the second
formula for $B_{m+2}$ gives the better pole bound
$D_0$ for $L$ since $B_{m+1}$ has no finite poles.
Hence $B_{m+2}=0$ by $a+K\le h$. By \eqref{eq:Y}
the polynomial $B_{m+1}$ is $O(1/\xi)$ at all active
sites. This means it vanishes on $D_0$, since
$\lceil(2l_p-1)/2\rceil=l_p$ at branch points. It
is therefore zero by $K-2<a$.

\begin{lemma}\label[lemma]{bootlemma}
If $3a-w_0+K\le h$ and $K\le a+1$, then, writing
$b_*=2a-w_0$ and $t_i=h+K-2-a-i(b_*+4)$, one has
\begin{equation}\label{eq:bootstrap}
   (K+1)v\le g+K+2\sum_{i\ge0}(t_i)_+ ,\qquad (x)_+=\max(x,0).
\end{equation}
\end{lemma}
\begin{proof}
Suppose $3a-w_0+K\le h$. For arbitrary $H$ we still
obtain $B_{m+2}=0$ since $2a+K\le h$. Thus \eqref{eq:Y}
holds. For $m\le R-4$, read two more coefficients.
Using $B_{m+2}=0$ we get
\begin{align*}
 B_{m+3}&=-\xi^2 B_{m+1}/2+\xi^2Y/(m+3)!+O(1),\\
 B_{m+4}&=\xi B_{m+3}+\xi^3 B_{m+1}/6-\xi^3Y/(m+4)!+O(1)\\
        &=-\frac{m+1}{3(m+4)}\xi^3 B_{m+1}+O(\xi^2),
\end{align*}
the last step by \eqref{eq:Y}. The odd function
$B_{m+4}=yL(x)$ has poles of order at most $3s_p$.
Thus the finite pole orders of $L$ are at most $3l_p$
at the unbranched sites and $3l_p-1$ at branch points.
Since $3a-w_0+K\le h$, we obtain $B_{m+4}=0$.
Consequently $B_{m+1}=O(1/\xi)$ at all these sites.
Hence $B_{m+1}=0$ again. Now \eqref{eq:Y} implies
regularity of $\xi^{m+2} B_0$, continuing the induction.

At $m=R-2$ we have regularity of $\xi^{R-1} B_0$.
Thus $H$ vanishes to orders at least $(R-1)l_p$
off branching and $(R-1)l_p-(R-2)/2$ at branch
points downstairs. With $R=2i+2$ this gives a
divisor of degree $a+i b_*$, where $b_*=2a-w_0$.
Consequently by \eqref{eq:atInfinity}, setting $H=0$
costs at most $(t_i)_+$ conditions. This suffices for all the
new equations as shown above. The same $i$ occurs for $s=2i+2$
and $s=2i+3$. Summing gives \eqref{eq:bootstrap}.
\end{proof}

\subsection{Numerical estimates}
\begin{proof}[Conclusion of the proof of \cref{p:prim}]
We treat three ranges. All terminating decimals in the estimates
are exact rational numbers.

\ltitle{The case $3a-w_0\le0.939h$ and $k=a+2$}
Use $k=\min(a+2,h-3a+w_0+1)$. First suppose $k=a+2$.
Set
\[
  t_*=\frac{h}{k},\qquad z=\frac{w_0}a,\qquad
  B_*=\frac{b_*+2}k=1+(1-2/k)(1-z).
\]
Then $t_i\le h-i(b_*+2)$. Completing the square in the
number of positive terms gives
\[
  \frac2k\sum_{i\ge1}\max(t_i,0)
          \le (t_*-B_*/2)^2/B_* .
\]
Since $u\le v+1$ and $d\le h+1$,
\[
 u\le 2+(4+1/500)t_*+(t_*-B_*/2)^2/B_* .
\]
By $10a-3w_0>h-40$, $h\ge500$, we have $k\ge40$,
$t_*<(10-3z)/0.92$ and $B_*\ge1+0.95(1-z)$.
Substitute these bounds, using $t_*\ge B_*/2$
by $2a\le n$. The resulting function of $z\in[0,1]$
is convex since $(x,y)\mapsto x^2/y$ is convex for $y>0$. The endpoint values are less than $95.71$ and $82.99$,
respectively. In particular $u\le97$.

Now $d\le h$ by \cref{tails}, giving $v=u$. For
$38\le u\le97$, \cref{tails,metric} give
\[
 h\ge H=\frac{1997-3u}3,\qquad
 \frac dh\le D=\frac12+\frac{3u+3}{2H},\qquad
 t_*\le X=\frac4{1-(3u-4)/H}.
\]
By \eqref{eq:bootstrap} with $B_*\ge1$,
\[
               u\le 1+(3+D)X+(X-1/2)^2 .
\]
The right side is convex in $u$, since $D,X$ are
positive, increasing and convex here. At $38,97$ it is less
than $37.35,88.75$, respectively. Thus $u\le37$.
For $h\ge0.91g$ use $H=910$ and $D=9/91$ instead.
The endpoint values at $31,37$ are less than $30.22,31.32$,
respectively, giving $u\le30$.
For $h\ge0.96g$ use $H=960$, $D=1/24$ to
exclude $30$ as well, since the right side is then less
than $29.53$.

In the last range, $u\ge27$ requires $t_*>4$ by
the same bound with $X=t_*$. Thus $a<h/4$.
Here $t_*<5$ by $u\le29$ and \cref{metric}, so there
are at most four positive terms with $i\ge1$. Since $t_*>4$,
the four upper bounds $t_*-i$ are positive. Using $B_*\ge1$
gives
\[
  u\le(11+1/24)t_*-19,\qquad
  t_*\le\frac4{1-(3u-4-4c_1)/960}
\]
by \eqref{eq:metric2}, where $3u-4-4c_1>0$
since $t_*>4$. In particular
\[
  4c_1\le 3u-4-960\left(1-\frac{4(11+1/24)}{u+19}\right).
\]
Taking integer parts gives the bounds in the proposition.

\ltitle{The other choice of $k$}
If $k<a+2$ then $k+b_*=h-a+1$, $b_*\ge a\ge k-1$,
$a\ge(h-k)/3$, and
$t_i\le2k-2i-3-(i-1)b_*$ for $i\ge1$. Hence
$t_1<2k$, $t_2<k$, and $t_3<0$. If $b_*<2k$ we have
$k>(h-a+1)/3>h/6$. If $b_*\ge2k$ then $t_2<0$.
Since $t_0=h+K-2-a>0$, \eqref{eq:bootstrap} gives
respectively
\[
  v<9+\frac23+6(7/3+d/h),\qquad
  v<7+\frac23+(7/3+d/h)\frac hk .
\]
Here $k>0.061h$ and $d/h\le1+1/500$. Hence
$u\le v+1\le64$, giving $d\le h$ and $v=u$ again.
By \cref{tails} this gives $d/g\le0.4$ and $d/h\le2/3$.
Using $d/h\le2/3$ improves the bound to $u\le56$.

\ltitle{Large support}
Suppose $3a-w_0>0.939h$, so $a>0.313h$ and
$4a-w_0>1.252h$. Put $\delta_0=h-2a\ge1$ and take
\[
 K=\begin{cases}
 \lfloor\sqrt{3.496g}\rfloor & \delta_0\ge\lfloor\sqrt{3.496g}\rfloor,\\
 \lfloor\sqrt{4g/3}\rfloor &\text{otherwise}.
 \end{cases}
\]
The respective bounds are $K\le0.12h$ and $K\le0.074h$
by $g\le2h+1$ and $h\ge500$. In particular $K\le a+1$
and $K+a\le h$.

For every $s\ge2$ impose $B_2=0$ and then $B_1=0$.
By the pole count for $B_2/y$ and then \eqref{eq:Y},
the respective costs are at most
\[
    (K-2(s-2)-\delta_0)_+,\qquad (K-2(s-1)+1)_+ ,
\]
using \eqref{eq:atInfinity}. Indeed the first rational
function has pole degree at most $2a$ away from infinity
and grows at most as $x^{K-2(s-2)-h-1}$ there. Now
$\xi^2 B_0$ is regular at the active sites, so $H$
vanishes on $2D_0$. At a branch point this follows from
$2\ord_p H-1\ge 2(2l_p-1)$. For $s=2,3$ now impose
$H=0$, at cost at most $\delta_0+K-2(s-1)$ each.

For $s\ge4$ take $m=2$ in the two-coefficient argument.
Impose $B_4=0$ at cost at most
$(K-2(s-4)-\delta_0-w_0)_+$. This gives regularity
of $\xi^3 B_0$, so $H$ vanishes on a divisor of degree
$3a-w_0$. If $3a-w_0>n+K$ we already have $H=0$.
Otherwise impose $B_3=0$ at cost at most
$(K-2(s-3)+1)_+$. Then $\xi^4 B_0$ is regular at
the active sites, so $H$ vanishes on a divisor of
degree $4a-w_0>n+K$, again giving $H=0$.
In all cases the vanishing of $H$ suffices for membership
in $S(s)$ by the two-coefficient argument.

For each $B_i$ counted the cost summed over $s$
is at most
\[
           \sum_{j\ge0}(K-1-2j)_+=\lfloor K^2/4\rfloor ,
\]
since the sums start at $s=i$ for even $i$ and
$s=i+1$ for odd $i$. Let $I$ count the indices of
positive possible cost. For the first choice of $K$
we have $I\le2$, since $\delta_0\ge K$. For the second
we have $I\le3$. In fact if $\delta_0<K$ and
$3a-w_0\le n+K$, then $w_0\ge a-\delta_0-K>K$
so $B_4$ has zero cost.
Adding the initial cost $g+K$ and the costs of killing
$H$ for $s=2,3$ gives
\begin{equation}\label{eq:largesupport}
  k v\le g+3K-6+2\delta_0+I K^2/4 .
\end{equation}
For the first choice $2\delta_0<0.748g$.
Completing the square using
$0<k-\sqrt{3.496g}\le1$ gives
\[
 v\le 2+\sqrt{3.496g}-8/k<0.061g .
\]
Indeed $k\le1.92\sqrt g$ and after this substitution
the bound divided by $g$ is decreasing for $g\ge1000$.
At $g=1000$ the bound before dividing is less than $60.996$. For the second choice,
using $0<k-\sqrt{4g/3}\le1$ and $\delta_0<\sqrt{3.496g}$,
we similarly have
\[
 v\le 1.5+\sqrt{3g}+2\sqrt{3.496\cdot3/4}<0.061g .
\]
Since $u\le v+1$, \cref{tails} again gives $d\le h$
and $u=v$.

\ltitle{The table}
Throughout the range of the table we have
$3a-w_0\le0.939h$. The estimates for $k=a+2$
have been proved above. For $k<a+2$ use the two
displayed estimates for $v$ in that case, with
$k/h>0.13,0.061$ respectively in the two rows,
and $d/h\le1/24,9/91,2/3$ in the three columns.
In the first entry this gives $u\le25$ in this case.
Together with the $k=a+2$ case this gives the stated table.
\end{proof}

\section{Excluding small support at a branch}\label{sec:sparse}
We now prove a complementary statement, allowing
arbitrary subtrees at the marks.
\begin{proposition}\label[proposition]{p:sparse}
At every vertex of genus $h\ge100$ in a ramified
fiber, including the case of a smooth fiber, we have
\[
                        10a-3w_0>h-40,
\]
where $w_0$ is the number of distinct branch values
in $\operatorname{supp}D_0$.
\end{proposition}
Throughout the proof suppose, on the contrary, that
$10a-3w_0\le h-40$. Recall that the active sites are the
points in $\operatorname{supp}D_0$. We first construct at
least six independent forms on $C$ in the kernel of
$Q=P_C$, vanishing to order at least $2l_p+1$ at every active site
in the polynomial coordinate. The extra order of vanishing gives
enough room for interpolation in the fourth-order period equation.

That equation leaves only simple support at Weierstrass points.
If $\eta\ne0$, the fourth and sixth coefficients then give
incompatible equations. If $\eta=0$, a single second-order pole
may remain, and we must go to order ten. The case where no such
pole remains is excluded by the sign of the lift.

\subsection{Projection to the component}
Our first step is to construct inputs for which the
periods are constant and remain so after multiplication by $x$
and $x^2$ on the designated component. The cost of this construction
is controlled by an alternating form on the jets of $D_0$.

Write $U_0=\ker P$ on the whole central fiber and $u_C$
for the dimension of its projection to $C$. In
\cref{completion} the compressed rank $t_0$ is at most
$u_C+1$. Indeed the residual matrix is orthogonal
projection onto $\overline{U_0}$. For the vectors
$v\in U_0$ projecting to zero on $C$, the scalars
$z_i^{\mathsf t}v_i$ lie in the kernel of $W_0$ by
the central equation. This kernel has dimension at
most one, since there are at most $h+1$ marks and
the columns are nonzero scaled evaluations at distinct
points of the hyperelliptic line. This proves the
compression bound by conjugation. By \cref{metric},
\[
                    h\le4a+7+3u_C .
\]

\ltitle{Shifting the inputs}
Take $x$ with infinity general, avoiding all marks and
the minimal supporting divisor $D_0$ of the first
deformation. On the full Hodge space use the operator
$X$ given by multiplication by $x$ on $C$ and by the attaching coordinate
$p_i$ on the whole branch at its $i$-th mark,
including every component beyond an intermediate
sphere. The domain requires the central polynomial
to have degree at most $n-1$.
Take a complement to the kernel of projection on
$C$ in $U_0$. Write $F$ for the central polynomial
of an input $v$ in this complement. Require that
$\deg F\le n-2$. We next bound the cost of making $F$
vanish on $2D_0$.

\ltitle{An alternating form on the jets}
For polynomials of degree at most $n-1$ set
\[
       \Omega(f,g)=Q(xf,g)-Q(f,xg).
\]
It factors through restriction to $2D_0$ by \eqref{difference}.
This jet space of dimension $2a$ is already filled by
polynomials of degree at most $n-2$ since $2a\le n-1$
under our small support assumption. Again by
\eqref{difference}, on the jets themselves
\[
             \Omega(xf,g)-\Omega(f,xg)=c\,\eta(f)\eta(g).
\]
The induced alternating form is nondegenerate. To
check this, write $e_{p,i}$ for the jet $(x-p)^i$
at $p$ alone, $0\le i<2l_p$, taking higher indices to
give zero. Here $l_p$ is the multiplicity in $D_0$.
In the pairing of $e_{p,i}$ with $e_{q,j}$ for $p\ne q$,
the recurrence has diagonal coefficient $p-q$. Thus
$\Omega(e_{p,i},e_{q,j})=0$ if $i\ge l_p$ or $j\ge l_q$,
by descending induction on $i+j$. At a single $p$,
write $l=l_p$ and suppress $p$ in the indices. We have
\[
             \Omega(e_{i+1},e_j)-\Omega(e_i,e_{j+1})
                                  =c\,\eta(e_i)\eta(e_j).
\]
The entries on $i+j\ge2l$ vanish by shifting towards
the zero boundary. On $i+j=2l-1$ they equal
$\pm c\,\eta(e_{l-1})^2/2$, by skew symmetry and the
recurrence starting at $i=j=l-1$. These are nonzero by
minimality of $D_0$. Hence the higher halves of the
jets pair trivially with one another and perfectly
with the lower halves, as asserted.

The polynomials $F$ from our inputs have isotropic image.
Indeed for any two such inputs $v,v'$ with projections
$F,F'$ one has
\[
       \Omega(F,F')=P(Xv,v')-P(v,Xv')=0 .
\]
The off-diagonal terms cancel by the choice of $X$, and
both inputs are in the kernel. Thus the image has dimension
at most $a$. Requiring $F$ to vanish on $2D_0$ costs
at most $a$ conditions.

We can now impose $Xv,X^2v\in U_0$ with just two
more linear conditions. Indeed in the pairing
\[
                 P(Xv,w)-P(v,Xw)
\]
with $w$ in the domain, off-diagonal terms cancel.
The remaining difference is zero by \eqref{difference},
since the Hankel part gives zero and the other
part uses only $2D_0$. Thus $Xv$ pairs to zero
on the domain, and we need to test just one more
vector. Repeat with $Xv$ in place of $v$. The cost
so far is at most $a+4$.

\subsection{An extra order of vanishing}
\begin{lemma}\label[lemma]{extrajets}
There is a subspace $J_0\subset S_n$ of dimension at least six
contained in $\ker Q$ whose members vanish at each active $p$
to order at least $2l_p+1$.
\end{lemma}
\begin{proof}
Use inputs $s(X)v$ for polynomials $s$ of degree
at most two. Their periods are constant. Write
$W_j(s)$ and $V_j(s)$ for the primitive coefficients
as in \cref{sec:prim}, using the first changes over
$D_0$. Use $W_j,V_j$ without argument for the
unshifted input $v$. Normalize constants equivariantly.
Write $x+t\xi+t^2\xi_2+\cdots$ for the inverse
disk substitution. Use $x=p_i+w^2$ on the inner
chart of a mark at order zero. Here $\xi$ is zero
away from $D_0$, and over a site of multiplicity
$l$ it has pole order $l$ off branching, $2l-1$
at branching. Primes denote $x$-derivatives.
For now choose all additional gluing charts away
from the two infinities.

Put $f=F/y$. First we have
\[
                 W_1(s)=0,\qquad W_2(s)=s W_2
\]
after normalization.
No input from another component enters before order two and $\xi F/y$
has no poles at the gluing sites. Thus $W_1(s)$
is constant on $C$, and we take it to be zero.

For $s=x$ or $x^2$ subtract $s$ times the
unshifted identity at order two. Apart from
$W_2(s)-sW_2$ only $\xi^2 s' F/(2y)$ occurs.
This is regular. The inner difference is regular
as well. The only pole at a mark comes from a
simple pole multiplied by $s(p_i)-s(x)$, since
the branch input was multiplied by $s(p_i)$.
Thus the exterior difference has no finite poles
and at the two infinities has pole order at most
two. Being odd it is zero by the observation on
$yL(x)$ in \cref{sec:prim}.

We record a condition when a mark over $p_i$ is active.
In this case the neighbor is an elliptic leaf by
\cref{star}. Take its integral coordinate, use
$Y=X-p_i$ and denote by $V_j(Y)$ the use of input
$Yv$. This input is zero on the chosen leaf and has
zero period there for all $t$. Hence on the central
side $H_1(t)$ vanishes for this input by the mode-one
test of \eqref{eq:eval}. By the preceding calculation
\[
              V_2(Y)=w^2 V_2+\xi^2 f/2 .
\]
In $H_1(t)$ at order two there are no contributions
from translating $V_1(Y)$ or $V_0(Y)$. Indeed
$V_1(Y)=\xi w^2 f$ has order at least $2l+2$ in $w$
and the $w$-derivative of $V_0(Y)$ has order at least
$4l+2$. Consequently
\begin{equation}\label{eq:markinput}
               [w^{-1}]V_2=-[w](\xi^2 f/2)
\end{equation}
at such a mark.

\ltitle{Two differences}
For functions depending on the input write
\[
 \partial_1 W=W(x)-x W,\qquad
 \partial_2 W=W(x^2)-2x W(x)+x^2 W .
\]
Thus $W(x)$ here denotes the use of the input $Xv$.
Put
\[
   T_3=\partial_1 W_3,\qquad D_3=\partial_2 W_3,\qquad
   P_3=\partial_2(W_3')=D_3'+2T_3,\qquad D_4=\partial_2 W_4 .
\]
The first three functions are even on $C$ and the
last odd. We have the following identities with
regular left hand sides at all the gluing sites.
\begin{align}
 \partial_1 V_3&=T_3+\xi V_2-\xi^3 f'/6,\notag\\
 \partial_2 V_3&=D_3+\xi^3 f/3,\notag\\
 \partial_2 V_4&=D_4+\xi P_3+\xi^2 V_2-\xi^4 f'/4 .
                \label{eq:shift}
\end{align}
For the equalities, put $\epsilon=t\xi+t^2\xi_2+\cdots$.
The change of argument of $W_0$ contributes, for
difference $j=1,2$, the expansion of
\[
                 \int_0^\epsilon u^j f(x+u)\,du .
\]
For $t^2 W_2$ the term after differencing is
$t^2\epsilon^j$ times the unshifted $W_2$ evaluated
at $x+\epsilon$, using $W_2(s)=s W_2$. Now use
$V_2=W_2+\xi_2 f+\xi^2 f'/2$. At order four for the
second difference, the terms besides $D_4+\xi P_3$
are exactly $\xi^2 W_2+\xi^2\xi_2 f+\xi^4 f'/4$,
as required.

To see regularity, an incoming branch of the chosen
mark contributes poles of order at most two in
$V_3$ and three in $V_4$. Its input is scaled by
$s(p_i)$, so the differences multiply these contributions
by $p_i-x$ or $(p_i-x)^2$. The first return at order
four contributes only a simple pole times the central
evaluation, also killed in the principal part.
To see the pole bounds, at an ordinary mark successive
modes of the input from the other side have
factors $q^b$ with $q=O(t^2)$, followed by
translation in $w$ of size $O(t)$. For a
spherical mark the capped sphere branch input
has coefficients $O(t)$ and $q=O(t)$, giving
the same pole bounds. In both cases the first
return has order at least four and at order
four uses just mode one. The bounds therefore apply
also when $\eta=0$ and the branches may be arbitrary.

We write $\equiv$ for equality modulo regular germs.
The second identity of \eqref{eq:shift} can be
differentiated modulo such germs, since a regular
even germ has regular $x$-derivative at a branch point.
Thus the first two give
\[
                  P_3\equiv-2\xi V_2-\xi^2\xi'f .
\]
Its poles are confined to the active sites with
orders at most $l+1$ off branching, $2l$ at a branch
point. Indeed $f$ has order at least $2l$ or $4l-1$,
respectively, and $V_2$ is regular except for possible
simple poles at marks. By the third identity of
\eqref{eq:shift}, the corresponding pole orders of
$D_4$ are at most $2l+1$ or $4l-1$. Hence $D_4/y$
has finite pole degree at most $3a-w_0$ downstairs.
As $D_4=O(x^2)$ at infinity and $3a-w_0+2\le h$,
we obtain $D_4=0$.

\ltitle{Leading coefficients}
At each active site divide the last expression in
\eqref{eq:shift} by $\xi$ and substitute the congruence
for $P_3$. This gives
\[
               \xi V_2+\xi^2\xi'f+\xi^3 f'/4\equiv0.
\]
Suppose $F$ has order exactly $2l$ downstairs. Off
branching, in the coordinate $x-p$, the last two terms
together have order $-l-1$ with leading coefficient
$-l/2$ times the leading coefficient of $\xi^3 f$,
whereas the first term has order at least $-l$.
At a branch point the last two terms together have
order $-2l$ in $w$, with leading multiplier
\[
                -(2l-1)/2+(4l-1)/8=(3-4l)/8
\]
since $d/dx=(2w)^{-1}d/dw$. Here $V_2$ is odd by
equivariance in the substitution formula for it.
At an unmarked site the first term therefore has order
at least $-2l+2$. At a mark its multiplier in order
$-2l$ is $-1/2$ by \eqref{eq:markinput}. Cancellation is
impossible in all cases.

Thus $F$ vanishes to order at least $2l+1$ at
each active site. At every active mark the incoming
simple pole in $V_2$ is zero by \eqref{eq:markinput}.
The pole bounds for $P_3$ now improve to $l$ off
branching and $2l-2$ at a branch point. This even
function is bounded at infinity since $W_3'=O(x^{-2})$.
Consequently imposing $P_3=0$ costs at most $a-w_0+1$
conditions, by counting rational functions on the
line. At any mark outside $D_0$ we now have
\begin{equation}\label{eq:srelations}
 V_1(s)=0,\quad V_2(s)=s V_2,\quad
 \partial_2(V_3')=\partial_2 V_4=0 .
\end{equation}
Indeed $\xi=0$ there, so both differences of $V_3$
in \eqref{eq:shift} coincide with those of $W_3$.
For the derivative in \eqref{eq:srelations} use also
$\partial_2(V_3')=(\partial_2 V_3)'+2\partial_1 V_3$.
\ltitle{The equation at a mark}
Fix a mark outside $D_0$ and use $Y=X-p_i$.
Let $c$ be the value of the central input
differential in coordinate $w$ at that mark.
Write $b_0,b_1,b_2$ for the coefficients of
$w^{-1},w^{-2},w^{-3}$ respectively in
$V_2,V_3,V_4$ there. For an ordinary mark, with
translation $d(t)$ and $\delta=d'(0)$, we have
\[
 b_j=b_0\delta^j\quad (j=0,1,2).
\]
Indeed only the mode-one incoming primitive
$q\gamma(t)/(w-d(t))$ can give these top
coefficients. In particular $b_0$ is the
contribution of this branch to the order-two
period on $C$, in local primitive units.

At a spherical mark there are just two other neighbors of the
sphere by \cref{diam}. There are two distinct numbers
$\delta_1,\delta_2$ and constants $c_1,c_2$ such
that
\[
 b_j=c_1\delta_1^j+c_2\delta_2^j\quad (j=0,1,2).
\]
Specifically, with sphere coordinate $z$, attachment
at $z_0$ and other positions $z_i$ ($i=1,2$ locally),
take $\delta_i=d'(0)+q'(0)/(z_i-z_0)$.
Substitute $z=z_0+q/(w-d)$ in each of the simple
incoming primitives $q_i\gamma_i(t)/(z-z_i)$.
Modulo a constant this gives a simple pole of
strength $-q_i q\gamma_i(t)/(z_i-z_0)^2$ at
$w=d+q/(z_i-z_0)$. Here $c_i$ is its leading
coefficient after division by $t^2$. Higher
incoming modes and all reflections cannot affect
these top coefficients. The regular coefficients
of the capped sphere branch that matter are
only their terms of order one, coming from
the two simple incoming primitives. This also
identifies $b_0$ with the combined order-two
contribution to $C$.

For both $Yv$ and $Y^2v$ the chosen branch
input is zero. Use the regular part of the inner
primitive in $w$, differentiated in $w$. At
$w=t z'$ for a scalar $z'$, the leading terms
for the two inputs, respectively, are
\begin{equation}
 t^2 \big(c(z')^2+b_0\big),\qquad
 t^4 \big(c(z')^4+3b_0(z')^2+2b_1 z'-b_2\big).\label{eq:seval}
\end{equation}
All smaller orders vanish. Indeed for the first,
$V_2(Y)=w^2 V_2$ where the notation means the
input $Yv$. For the second,
$V_2(Y^2)=w^4 V_2$ and, by \eqref{eq:srelations},
\[
 V_3(Y^2)'=2w^2 V_3(Y)'-w^4 V_3',\qquad
 V_4(Y^2)=2w^2 V_4(Y)-w^4 V_4 .
\]
Since $V_3(Y)$ is regular and even, its $x$-derivative
is regular. Thus $[w^2]V_3(Y^2)=b_1$ and the
$w$-derivative has no constant term. The term
$2w^2 V_4(Y)$ cannot contribute to $[w]V_4(Y^2)$,
as $V_4(Y)$ is regular. Indeed the chosen branch input
is zero and the first return is proportional to the
zero central evaluation of $Yv$. This proves
\eqref{eq:seval}.

Both polynomials in \eqref{eq:seval} vanish at $\delta$ in the
ordinary case and at each $\delta_i$ in the
spherical case. To see it, the input has zero
period on the entire chosen branch at every
order since it belongs to $\ker P$ and has
zero initial component there. For an ordinary
edge, after division by $q$, mode one tests
the differential at $d(t)$. A regular differential
whose expansion after $w=t z'$ starts in order $t^j$ has
mode $b$ at $d(t)$ of order at least
$\max(0,j-b+1)$. Thus higher modes cost strictly
more after multiplication by $q^{b-1}$, since
$q=O(t^2)$. Pair with a nonzero central evaluation
across the edge. For a spherical edge, the
transmission on the sphere from the regular
primitive $L(w)$ is exactly
$L(d+q/(z-z_0))-L(d)$, using its expansion
in the marked coordinate. Its first differential
coefficient at either $z_i$ is thus
$-q L'(d+q/(z_i-z_0))/(z_i-z_0)^2$.
All the higher differential coefficients have
order at least $j+1$, so give higher order at
the receiving neck than the first one.
Reflections cost at least two more orders.
This gives the stated tests also in this case.

For an ordinary mark the first equation gives
$b_0=-c\delta^2$, and the second gives
$c\delta^4+4b_0\delta^2=0$. Hence $b_0=0$.
For a spherical mark, if $b_0\ne0$ then
$\delta_1=-\delta_2\ne0$ by the first
equations. Thus $b_2=b_0\delta_1^2$. Adding
the two remaining equations gives
$c\delta_1^4+2b_0\delta_1^2=0$, a contradiction.
So $b_0=0$ in every case.

At an active mark this same vanishing was obtained from
\eqref{eq:markinput}. All off-diagonal contributions to the central
period on the chosen input therefore vanish.
Thus $F\in\ker Q$. We obtain a space $J_0$ of
independent central projections of dimension
\[
 \dim J_0\ge u_C-2a+w_0-5
        \ge(h-10a+3w_0-22)/3\ge6 .
\]
Here the first loss was $a+4$ for the shifts and the vanishing
on $2D_0$, and the second was $a-w_0+1$ for $P_3=0$.
\end{proof}

\subsection{Choice of poles and fourth-order equations}
Fix the first changes over $D_0$ as above. The pairing
they produce in order two with $v_2=0$ is supported
on $2D_0$ by \cref{secondderivative}, so it kills $J_0$
from \cref{extrajets}.
Thus $J_0$ is in the kernel of the remaining Hankel
pairing as well. This pairing has rank below $h$.
Its kernel consists exactly of the multiples of a
least apolar polynomial. Indeed the degree of the latter
equals the rank by \cref{sec:local}, so inclusion
gives equality by dimension. Take the polynomial
to be one in rank zero.

Choose $v_2$ on the zero divisor of that polynomial,
writing $m_p$ for its length at $p$, and use the poles
of \cref{sec:glue}. The largest pole order of $v_2$
there is $d(m_p-1)+1$ when $m_p>0$. At an active site
$l_p>0$ put $T_p=\max(m_p,2l_p+1)$, and otherwise
$T_p=m_p$. Every member of $J_0$ vanishes to order
at least $T_p$ at each site. Hence
\begin{equation}\label{space}
                \sum_p T_p\le h-\dim J_0\le h-6 .
\end{equation}
By \eqref{space} we can prescribe up to four further
Taylor coefficients in interpolation on $S_{n-2}$.
If the supporting divisor for $v_2$ contains infinity, use
homogeneous forms and a local affine parameter
there. The factor defining $\Delta^2$ is the square
of the homogeneous two-by-two determinant, giving
the same top Taylor tests up to a nonzero factor.

We now test the vanishing of the higher period coefficients
by applying $\Delta^2$ to \eqref{schiffer}. Recall that
$\Delta^2$ multiplies the test input by $(x_1-x_2)^2$. When
both ends of a term lie over $p$, this increases the sum of
the two polynomial orders of vanishing by two. At distinct
sites $p,q$, its leading factor is $(p-q)^2$. In particular
one must keep the terms coupling distinct sites.

Write $G_j=[t^j]G$ as in \cref{sec:glue}. At a test site
put $l=l_p$, $m=m_p$, using zero for an absent multiplicity.
At an active site locally rescale
the parameter for coefficient calculations to make
the top term of $v_1$ equal to $-z^{-dl}$. Let $-a_0$ be the coefficient at
$z^{-2dl-1}$ of $v_2$ in these units. All tests below
ignore a common nonzero factor from $dx/y$ and the
number of sheets. At an unbranched pair the two
contributions agree at even order.

\begin{lemma}\label[lemma]{fourth}
Every active site is a branch value with $l_p=1$, $m_p=3$ and
$a_0^2-3a_0+1=0$. Every other pole of $v_2$ is a simple pole
at a Weierstrass point.
\end{lemma}
\begin{proof}
Temporarily put $v_3=v_4=0$. Apply $\Delta^2$ to
the fourth coefficient of \eqref{schiffer}, calling
the result $R_4$. It must vanish on pairs of inputs
annihilated by $\eta$. Indeed the $v_4$ contribution
is Hankel, and the change due to $v_3$ after
differencing is a symmetrized product with $\eta$
by \eqref{difference}. The only returns at order
four are diagonal evaluations, killed by $\Delta^2$.

At one site $p$ choose the inputs to vanish to orders $i,j$
there and to order $T_q$ at every other site in
\eqref{space}. In the tests immediately below both
orders are at least $l$, at most $T_p+1$, and satisfy
$i+j+2>2(T_p-1)$. Such choices are possible on
$S_{n-2}$ by \eqref{space}. In the products
through $B$ in \eqref{schiffer}, call the matrices acting
directly on the two inputs the outside factors. If either is
$G_1$ the term is zero since both inputs vanish on $D_0$.
The local fourth logarithm contributes only at the
test site. Indeed at another site $q$ of local index
$d'$ with prescribed order $T=T_q$ the inputs after
differencing need total inverse degree at least
$d'(2T+2)+2$. The order-two divided difference
uses total inverse degree at most $d'(T-1)+2$.
If there is a first-order pole, its divided difference
has inverse degree at most $d'(T-1)/2+1$.
Thus products in order four give at most $2d'(T-1)+4$,
which is strictly smaller than the required degree.

Each outside $G_2$ on a holomorphic input uses Taylor
indices only through $T-1$. Indeed for a linear term
one uses the pole bound for $v_2$, and in the quadratic
term each inverse index is at most $2d'l_q$.
Thus only the test site itself could contribute to
$G_2 B G_2$. Here $i+j+2>2(T_p-1)$ rules out the
term after differencing.
\ltitle{Local logarithms}
Thus only the local logarithm at $p$ remains.
In recording a top term let $X$ count the first
inverse index. A pole
$-z^{-M}$ contributes $X+\cdots+X^M$ in total
inverse degree $M+1$ to the divided difference.
The first nonzero mode of a differential vanishing
to order $i$ in the polynomial variable has index
$di+1$. The tests use the top total degree, so
higher Taylor coefficients of the inputs or of
the local nonvanishing factor of $dx/y$ cannot enter.

If $m>2l+1$, or if $l=0$ and $m>0$, the leading term comes
from the square of the second-order divided difference.
Write $M=d(m-1)+1$.
The coefficients before second differencing, up to scale, are those
of $(X+\cdots+X^M)^2$ at exponents $di+1$, using $X$ to record the
first inverse exponent. For $d=1$ the centered second difference at
$i=j=m-1$ is nonzero. For $d=2,m\ge2$ the test $i=m-2,j=m-1$
also gives a nonzero second difference. In both tests the
second difference of the coefficients of $(X+\cdots+X^M)^2$
is $-2$. Thus the
only possible inactive poles are simple poles at
Weierstrass points.

For $l>0,m\le2l+1$, set $V=X+\cdots+X^{dl}$ and
$W=a_0(X+\cdots+X^{2dl+1})$. At the highest total inverse exponent
$4dl+4$, the fourth logarithm is
\[
 H_4=-W^2/2+V^2 W-V^4/4.
\]
For $i+j=4l+2/d-2$ take
$[X^{di+1}]H_4-2[X^{d(i+1)+1}]H_4+[X^{d(i+2)+1}]H_4$.
The resulting necessary vanishing conditions are
\[
\begin{array}{c|c|c}
 d&i&\text{coefficient}\\\hline
 1&2l-1&-a_0+(2l-3)/4\\
 1&2l&a_0^2+l/2\\
 2&2l-2\ (l\ge2)&-4a_0+4l-9\\
 2&2l-1&a_0^2-3a_0+4l-3 .
\end{array}
\]
For a direct check put $r_0=dl$. Take the coefficient
at $d(i+2)+1$ after multiplication of $H_4$ by
$(1-X^d)^2$. Equivalently take it in
$(1+\cdots+X^{d-1})^2$ times
\[
 -\frac{a_0^2}2 X^2(1-X^{2r_0+1})^2
 +a_0 X^3\frac{(1-X^{r_0})^2(1-X^{2r_0+1})}{1-X}
 -\frac{X^4}4\frac{(1-X^{r_0})^4}{(1-X)^2}.
\]
Thus only coefficients of $(1-X)^{-1}$ and
$(1-X)^{-2}$, namely $1$ and $k+1$ at $k\ge0$,
are needed. For instance in the last row the
coefficient is the sum with weights $1,2,1$ at
$2r_0+3,2r_0+2,2r_0+1$ of this display, giving
$a_0^2-3a_0+(8r_0-12)/4$.
Both linear tests have only real roots, whereas
the respective quadratic tests have no real roots for the indicated
ranges where both tests apply.
Only $d=2,l=1$ remains, with $a_0^2-3a_0+1=0$. In particular
$a_0\ne0$, so $m=3$.
\end{proof}

\subsection{Excluding a nonzero first deformation}
\begin{lemma}\label[lemma]{noeta}
Under the small support assumption one has $\eta=0$.
\end{lemma}
\begin{proof}
Suppose $\eta\ne0$. All marks are ordinary and lead
to elliptic leaves by \cref{star}.
By \cref{fourth} there are $k\ge1$ active branch points and
$h_0$ inactive second-order poles. All these points are branch
values, so we may continue to use our original unbranched
infinity.
At each active site the leading antidiagonal of the second-order
logarithm on odd modes is $(a_0,a_0-1,a_0)$ in the local
normalization. This follows from its linear and square terms.
At each inactive pole it is a single nonzero scalar.
By \eqref{space}, $3k+h_0\le h-6$.

\ltitle{Two active points}
Suppose two active points $p,q$ occur. Take as first input
\[
        F=(x-q)\prod_{s\ {\rm active}}(x-s)^3
                \prod_{s\ {\rm inactive\ pole}}(x-s).
\]
Its degree is $3k+h_0+1\le h-5$ by \eqref{space}. Take as second
input a polynomial $F_*$ whose values on the active sites are nonzero
just at $p,q$ and which is annihilated by $\eta$.
Write $v_{1,p}=-c_p z^{-2}$ and
$e_p=(dx/y)/dz|_p$, and similarly at $q$. The functional $\eta$
is proportional to the sum of $c_p e_p$ times evaluation.
In the row of order three at $p$, the column of order zero at $p$
after $\Delta^2$ is
$c_p^4e_p^2(2a_0-1)$ by the same fourth logarithm.
In that same row the entry for the value at $q$
is $-2a_0 c_p^3 c_q e_p e_q$. Here $a_0$ denotes the normalized second coefficient at
the site of the row.
Indeed only $-G_3 B G_1$ contributes across sites in this row.
The coefficient of inverse exponents $(7,2)$ in $G_3$ is
$-a_0 c_p^3$, the transfer \eqref{B22} is $-2/(q-p)^2$, and the other
entry of $G_1$ is $c_q$. Multiplication by $\Delta^2$ cancels the
denominator. All higher jets are absent from this row, since
$G_3$ between a holomorphic and an invariant mode has first exponent
at most seven and $G_2$ between holomorphic modes at most five.
For each active row outside $p,q$ the sum of the two entries
paired against $F_*$ is a multiple of
$c_p e_p F_*(p)+c_q e_q F_*(q)=0$. The row at $q$ vanishes by
the extra factor of $F$. Thus only the row at $p$ remains. Up
to its nonzero leading factor it yields
\[
        (2a_0-1)c_p e_p F_*(p)-2a_0 c_q e_q F_*(q)=0 .
\]
This requires $4a_0-1=0$, incompatible with $a_0^2-3a_0+1=0$.

\ltitle{One active point}
Thus there is one active site. Normalize $c_p=1$.
With $v_3=v_4=0$, the fourth coefficient after $\Delta^2$ uses jets
through order three at that site and just values at the other sites.
Since it equals a symmetrized product with $\eta$ up to sign, its
correction at order three may be chosen supported on these same jets
(contract one argument against an input with $\eta$ equal to one).
Consequently $v_3$ has pole order at most eight at $p$ and two
elsewhere. Write its top term at $p$ as $-b z^{-8}$. The $(0,3)$
coefficient now gives $2a_0+2b-1=0$. Indeed the additional
local product in the fourth logarithm is
$-b(X+X^2)(X+\cdots+X^8)$, whose second difference at
$1,3,5$ is $2b$. One may take the inputs to vanish at the
inactive poles.

We can now choose $v_4,v_5$ on disjoint sets of new unbranched
orbits, away from all marks and earlier sites, by the residue
description in \cref{sec:glue}. Use simple poles on sufficiently
many orbits. This choice dispenses with the need to determine
the fourth-order Hankel functional. It leaves all data through
order three unchanged.

Apply $\Delta^2$ to the sixth coefficient on two polynomials
vanishing to order three at $p$ and to order at least one at
every inactive second-order pole. They exist by \eqref{space}.
We list all the terms of \eqref{schiffer} that drop out.
\begin{enumerate}
\item In a product through $B$, an outside $G_1$ or $G_2$ is
killed at once by the vanishing orders. The only other possibility
is $G_3 B G_3$. At inactive sites $G_3$ uses only values on
holomorphic inputs, and at $p$ it uses jets through order three.
Since $\Delta^2$ adds two to the total vanishing order at $p$
when both ends are there, this product too vanishes.
\item A direct return at an ordinary mark has inner mode sum
$m$ at a cost of at least $2m$ orders in $t$, with $m\ge2$.
In $TRT^{\mathsf t}$ the remaining $6-2m$ orders increase
the mode sum by at most $3(6-2m)$ at $p$, since $v_1,v_2$
have pole orders two and five. The resulting sum is at most
eight. At any other mark the gain is at most $6-2m$, since
$v_1=0$ there and $v_2$ has at most a simple pole. The sum is
then at most four, which $\Delta^2$ kills at a Weierstrass
point. A return in a product through $B$ has already been
excluded by the first test.
\item The linear $v_6$ term is Hankel. No local product involving
$v_4$ or $v_5$ is possible at order six by the disjoint choice
of sites. At an inactive pole, $v_2^3$ and $v_3^2$ in the
divided differences give total inverse degree at most six,
too small for the test.
\end{enumerate}
The local logarithm at $p$ must have total inverse degree
eighteen, since the two orders add to eight after differencing.
Set $X_j=X+\cdots+X^{3j-1}$, $V=X_1$, $W=a_0 X_2$ and $J=b X_3$.
The terms of this degree in the sixth logarithmic coefficient are
\[
  H_6=-J^2/2+2VWJ+W^3/3-V^3J-3V^2W^2/2+V^4W-V^6/6 .
\]
For the seven products in order, ignoring the scalars and
setting $a_0=b=1$ within the products, extracting coefficients at
$7,9,11$ with weights $1,-2,1$ gives, respectively,
\[
                 -4,\ -2,\ -8,\ 0,\ -12,\ -10,\ -28 .
\]
For example $X_2^3$ gives $15-2\cdot19+15=-8$.
Restoring the scalars and coefficients gives
\[
               -8a_0^3/3+18a_0^2-4a_0 b-10a_0+2b^2+14/3.
\]
With $b=1/2-a_0$ and $a_0^2=3a_0-1$ this becomes
$110a_0/3-65/6$. Both roots of $a_0^2-3a_0+1$ are irrational,
so this coefficient cannot vanish.
\end{proof}

\subsection{Vanishing first deformation}\label{sec:eta0}
By \cref{noeta} we can now set $v_1=0$. Write $L_j=[t^j]L$ for the
coefficients of the matrix in \eqref{schiffer}.
By the inactive-site tests $v_2$ consists of simple
poles at a set $Z$ of Weierstrass points. By apolarity
$|Z|=\rk Q$.
\begin{lemma}\label[lemma]{onepole}
If $\eta=0$ then $|Z|\le1$. If $Z$ is nonempty, the third-order
odd class is a nonzero multiple of evaluation at its unique point.
\end{lemma}
\begin{proof}
In order four, before the linear $v_4$ correction,
the local square term has only mode pair $(2,2)$ at
these sites, which gives zero on holomorphic inputs.
The returns have only mode pair $(1,1)$. Applying
$\Delta^2$ therefore leaves just the off-site terms
of $-L_2 B L_2$. Thus $B_{11}(p,q)=0$ for different
$p,q\in Z$, since their evaluations are independent
on $S_{n-2}$ by \eqref{space}. Choose $v_4$ with
simple poles at $Z$ and the marks, canceling the
diagonal evaluations individually. In particular
$L_4$ is zero outside $Z$ and on its odd modes
at $Z$ only mode pair $(1,1)$ is possible.

In order six write $\eta_3$ for the odd deformation
represented by $v_3$. Applying $\Delta^2$ gives
\begin{equation}\label{eq:six}
       c_0\,\eta_3\otimes\eta_3+
          \sum_{p\in Z} c_p\,\ev_p^{\otimes2}=0,
                 \qquad c_0\ne0,\quad c_p\ne0 .
\end{equation}
Indeed use the second variation calculation
\eqref{difference} for $v_3$ with itself. No product
with $v_5$ occurs. The linear $v_6$ drops out, the
local $v_2,v_4$ product uses only $(2,2)$, and
$L_2 B L_4$ and its transpose and $L_2 B L_2 B L_2$
give only diagonal evaluations on the holomorphic
inputs. The direct returns at order six have mode
sum at most four, even for spherical marks. In fact
their initial cost is at least the sum plus two,
and raising the sum by the translations or the
simple second-order pole costs at least the increase.
Thus their odd-mode entries have total Taylor index
at most one and are killed by $\Delta^2$. The
local cubic of the second-order pole has indices
$(3,3)$, giving the nonzero term at each site of
$Z$ after differencing. This proves \eqref{eq:six}.
The evaluations are independent, so the sum over $Z$ has
rank $|Z|$. The first summand has rank at most one, proving
the lemma.
\end{proof}
We take $v_3=0$ if $Z$ is empty. Otherwise we may take $v_3$
supported at its unique point with pole order two, renewing the
choice of $v_4$ as above. The fourth coefficient was independent
of $v_3$ since $v_1=0$.

\subsection{The remaining local calculation}
Let $\mathcal M$ denote the marks away from $Z$. We control
the required Taylor coefficients at $Z$ by the following
simple rule. If the pole order of each $v_i$ there is at most
$i-1$ up to order $j$, the coefficient $L_j$ at this site
uses only index pairs whose sum is at most $j$.
Indeed a pole of order $m$ in $v_i$ contributes inverse
degree $m+1$ to the divided difference, and in
$(F-d_0)^{-b}$ it raises the inverse degree by at most
$m+1$. A translation raises the degree by one at cost
at least one. An inner return of index sum $a'+b$
costs at least $a'+b+2$ by \cref{sec:glue}. These
bounds add under multiplication, so the rule holds
with a loss of at least two in index sum for terms
involving returns. It already applies through order four.
For a product in \eqref{schiffer} of two or more
such factors one likewise loses at least two in
the sum of the outside indices, since the two
indices next to any $B$ are positive.
At a Weierstrass site an index $2j'+1$ on a
holomorphic input uses Taylor coefficients through
order $j'$ in the polynomial variable.

\begin{lemma}\label[lemma]{markvelocity}
At every mark of $\mathcal M$ one has $d_0'(0)=0$ in the disk
coordinate $w$, and the neighbor is an elliptic leaf.
\end{lemma}
\begin{proof}
Put $\delta=d_0'(0)$. Take a pure central input vanishing
at this mark with third mode $c\ne0$, and also vanishing at $Z$.
There is no correction to its exterior differential in the first
two orders, since $v_2$ acts only on the evaluation at $Z$.
Thus its first three coefficients in $w-d_0(t)$ on this capped
side start with
\[
                 c\delta^2 t^2,\qquad 2c\delta t,\qquad c
\]
respectively. The full cross block is zero on this input by
\cref{crossrank}. For an ordinary mark, pairing with a nonzero
evaluation opposite the mark in order four gives $\delta^2=0$.
For a spherical mark take the other positions as in the proof
of \cref{diam} and use the inputs on the sphere side divided by
$t$. Their first three coefficients at zero are proportional to
$(1,2\lambda,3\lambda^2)$ for distinct $\lambda$. At order three
the direct terms of \eqref{edgeformula} give
$\gamma c(\delta+\gamma\lambda)^2=0$ for both values of $\lambda$,
which is impossible. In both tests the additional crossings have
higher order. Thus the mark is ordinary and $d_0(t)=O(t^3)$
by parity. Its coefficient $b$ in \eqref{threemodes} is zero
even after killing the first mode identically. By
\eqref{eq:adjacent} the neighbor cannot be retained.
\end{proof}

Choose integral coordinates on the elliptic leaves
at $\mathcal M$. At those marks $L_2,L_3,L_4,L_5$
all vanish when the as yet unspecified $v_5$ is
omitted. Indeed the order-four return was canceled
at order four. It has even coefficient in mode
$(1,1)$, and the first velocity is zero. In order
six there can only be a return of mode pair
$(1,1)$ before the linear correction $v_6$.
The elliptic coefficients of mode sum three are
zero in integral coordinates, and the motion and
the pole in $v_4$ cost at least three and four
orders respectively.

\begin{lemma}\label[lemma]{nopoles}
If $\eta=0$ then $Z$ is empty.
\end{lemma}
\begin{proof}
Suppose $Z$ consists of one point, also denoted by
$Z$. Take its coordinate $z$ with $x-x(Z)=z^2$.
We claim we can use the index bound above through
order six, choosing $v_5$ supported at $Z$, and $v_6$
so $L_6$ vanishes outside $Z$.

First cancel the $(1,1)$ returns at $\mathcal M$
by simple poles of $v_6$. The remaining order-six
pairing before the unknown part of $v_6$ is Hankel
since it must be canceled by that linear change.
It involves only jets through order two at $Z$,
since $v_5$ has no term of order one to pair with,
and a sum of indices at most six on two odd modes
gives total Taylor order at most two. Thus use a pole
of order at most five for $v_6$ at $Z$, by the
residue pairing. Here we again use the observation
that a Hankel pairing killing multiples of a power
of the linear factor at a site in the first slot
comes from a functional killing those multiples in
$S_{2n}$, by multiplication with $S_n$.

To choose $v_5$, apply $\Delta^2$ at order eight,
first omitting $v_5$. The linear $v_8$ drops out
and $v_7$ has no first-order term to pair with.
At $\mathcal M$ only mode sums at most four can
occur. Indeed a direct return costs twice the sum
of its inner indices. Each translation costs at
least three, and the simple poles in $v_4,v_6$
raise the sum by at most two at cost at least four.
The local square of the fourth-order pole uses only
$(2,2)$. Terms at these marks are therefore killed
by differencing. Products through $B$ at this order
involve only $Z$, since the factors at $\mathcal M$
vanish through order six with $v_5$ omitted.
At $Z$ the bound on index sum gives total Taylor
order at most three before differencing, at most
one afterwards. The missing terms involving $v_5$
are exactly the polarized second variation with
$v_3$, giving a symmetrized product of $\eta_5$
with $\eta_3$ by \eqref{difference}, where $\eta_i$
is the odd class of $v_i$. Since $\eta_3$ is a nonzero
multiple of evaluation at $Z$, contraction against a
vector where it is one shows that $\eta_5$ is
supported on jets through order one at $Z$.
We can thus take $v_5$ there with pole order at most
four. Repeat the choice at order six if needed after this
change of representative, as in \cref{sec:glue}.
This proves the claim.

For this calculation alone rescale $t$ to give
$v_2=-z^{-1}$. Write $-b_j$ for the coefficient
of $z^{1-j}$ in $v_j$ at $Z$ for $j=2,\ldots,6$.
Thus $b_2=1,\ b_4=0$. Record top terms of index sum
equal to the order in $t$ by the polynomials
\[
        X_j=X+\cdots+X^{j-1},\qquad
        H_j=[t^j]\log\left(1+\sum_{a'=2}^6
                                b_{a'}t^{a'} X_{a'}\right),
\]
where $X$ records the first inverse index. Only
the local logarithm can attain this sum. In order
six every odd pair of indices of sum six has zero
coefficient. Indeed test the period on two
polynomials with vanishing orders $i,j'$ at $Z$
with $i+j'=2$, so the first contributing indices
are $2i+1,2j'+1$. There is no term away from $Z$
and all lower weights drop out. In particular
\[
       0=[X]H_6=b_6,\qquad
       0=[X^3]H_6=b_6-b_3^2+1/3 .
\]
Thus $b_3^2=1/3$.

Take $v_7,v_8,v_9$ at fresh sites away from the
marks and $Z$, using interpolation. In order eight
use $\Delta^2$ on inputs of vanishing orders zero
and one at $Z$. The new top index sum is eight,
since differencing adds two to the total vanishing
order. As above only the local logarithm at $Z$
enters, the linear term from $v_8$ being killed.
Thus
\[
   0=[X]H_8-2[X^3]H_8+[X^5]H_8=-b_3^2+2b_3 b_5 ,
                         \qquad b_5=b_3/2 .
\]
Here symmetry identifies the coefficients at
three and five. In each top test the factors from
$dx/y$ are the same nonzero constants throughout.

Finally apply $\Delta^2$ at order ten on inputs
both vanishing to order one at $Z$. The linear
$v_{10}$ is killed. Terms involving $v_7$ against
$v_3$ are killed by the vanishing of $\eta_3$ on
these inputs. There is no $v_1$, and $v_8$ at fresh
sites has no local product with $v_2$. A product
through $B$ using order eight has an outside $L_2$
and vanishes since both inputs vanish at $Z$.
The same applies to order seven against $L_3$, whose
only odd input mode is one. All other products through
$B$ involve just $Z$ and have index sum at most eight,
too small for this test. At $\mathcal M$ the local
$v_4,v_6$ product has indices $(2,2)$. Direct returns
still have index sum at most five. In fact an inner
sum $m$ costs $2m$, each gain of one index from a
translation costs at least three and a gain of two
from a simple pole costs at least four. Hence the
two odd indices there have sum at most four and
differencing kills those terms.

We are left with the terms of sum ten at $Z$.
Their second difference is twice
\[
   [X^3]H_{10}-[X^5]H_{10}
     =3b_3^2-2b_3 b_5+b_5^2-1/5=11/20 ,
\]
which must vanish, a contradiction. For clarity,
with $V=X_2,\ W=b_3X_3,\ J=b_5X_5$ the two logarithm
coefficients used last are
\[
    H_8=VW^2-WJ-V^4/4,\qquad
    H_{10}= V^5/5-3V^2W^2/2+2VWJ-J^2/2 .
\]
Only the indicated initial coefficients of the two inputs
at the single point were required.
\end{proof}

\subsection{The sign of the lift}
\begin{proof}[Conclusion of the proof of \cref{p:sparse}]
By \cref{nopoles}, $Z$ is empty and $Q=0$. Every mark leads to an
elliptic leaf. With no marks this would give $P=0$,
so consider a star with at least one leaf.
In orthonormal coordinates for the original disk
parameter write
\[
            P=\begin{pmatrix}0&W\\ W^{\mathsf t}&D\end{pmatrix}
\]
where $D$ is diagonal by the distances and the
columns $w_i$ of $W$ are nonzero multiples of
evaluation on $C$ at the marks. The upper left block
of $P\bar P P=P$ gives $W\bar D W^{\mathsf t}=0$.
The squares $w_i w_i^{\mathsf t}$ are linearly
independent. Indeed products of canonical forms on
$C$ give all polynomials of degree at most $2h-2$,
and the at most $h+1$ marks have distinct images
on the line. Hence $D=0$.

Let $R$ be the integral symplectic involution acting
as identity on the center and as minus identity on
all the tails. It sends the period graph $t^2P$ to
$-t^2P$, the graph at $\ii t$. We show this contradicts
branching. Work on a small punctured parameter disk
of smooth nonhyperelliptic curves, possible since
generic hyperellipticity gives a single Torelli
choice in \cref{sec:setup}. The marking extends
in homology across zero. By strong Torelli there
is for every such $t$ an isomorphism of the curves
at $t,\ii t$ acting on homology by one of $R,-R$.
The sign is unique and constant. Indeed at full
level at least three the two corresponding
equalities of marked moduli points define closed
analytic sets on the punctured disk. They cover it.
At each point strong Torelli gives an exact sign
on integral homology. An isomorphism with the other
sign modulo the level would, by composition, give
a curve automorphism acting as $-I$ modulo that level.
It would act as $-I$ integrally since the principal
congruence subgroup is torsion free. This is impossible
off the hyperelliptic locus. Thus these closed sets
are disjoint and connectedness gives a constant sign.

Composing the isomorphisms at $t$ and $\ii t$
gives an isomorphism at $t,-t$ acting on homology
by the identity. But the two opposite parameters
give the opposite markings of the branched Torelli
lift. This is impossible at a nonhyperelliptic curve.
\end{proof}

\subsection{Reduction at a branch}
\begin{corollary}\label[corollary]{branch}
Suppose $g\ge1000$ and there is interior
ramification. Then each ramified fiber is a star,
possibly smooth, to which \cref{p:prim} applies.
We have
\[
           u/g<0.061,\qquad h\ge0.6g,\qquad d/g\le0.4
\]
at each such fiber, where $d=g-h$ is the number of tails.
\end{corollary}
\begin{proof}
Choose a component of largest genus $h$. If the fiber is singular
and has no retained positive vertex, its genus is at most fourteen
by \cref{manytails}. Otherwise \cref{diam} leaves at most two
retained positive vertices. Each has at most $h+1$ marks by
\cref{valence}. Each mark accounts for at most two elliptic leaves,
including those attached through a sphere. Thus $g\le6h+4$,
also true for a smooth fiber. In particular $h\ge100$.
By \cref{p:sparse} the component satisfies $10a-3w_0>h-40$,
so $a>0$ and by \cref{star} it is the center of
a star. We have $g\le2h+1$ by \cref{valence},
so $h\ge500$ and \cref{p:prim} applies.
Finally \cref{tails} gives $3d\le g+3u+3$,
proving the bounds on $d,h$.
\end{proof}

\section{Koszul cycles and the first derivative of multiplication}\label{sec:cycles}

Our next task is to bound the number of canonical Koszul cycles
that can extend through a branch. Ordinary multiplication on
a hyperelliptic curve gives too many cycles for the degree
comparison in \cref{sec:degree}. Requiring a lift through first
order gives a second product condition. We exploit it by lifting
the cycles to pairs of polynomials, then specializing the two
entries to complete linear series on $\PP^1$.

The calculations in this section concern a single component and
are independent of the family once the first deformation $\eta$
has been fixed.
\subsection{The two product conditions}
Write the component $C$ of genus $h=n+1$ at a branch as $y^2=D(x)$, with infinity unbranched.
Use $S_n$ for the central canonical sections via $f\,dx/y$.
The quadratic differentials split into $S_{2n}$ and $S_{n-2}$,
with factors $(dx/y)^2$ and $(dx)^2/y$ respectively.
A symmetric relation
$Q(x,z)=\sum F_i(x)G_i(z)$ with $Q(x,x)=0$ is divisible
by $(x-z)^2$. The odd first derivative of its product is,
up to a common nonzero factor,
\[
  \eta_z\big[ Q(x,z)/(x-z)^2\big]\in S_{n-2}.
\]
Indeed represent the odd first deformation by opposite simple
Schiffer changes on the two sheets over points $p$ away from
branching. These realize a spanning set of evaluations by the
residue pairing. The first change of a canonical form on the
exterior, modulo holomorphic forms, is a constant times
$F_i(p)\,d(1/(x-p))/y(p)$ for such a change, by matching the
principal part of its primitive. Multiplication and summation
give the formula. Varying the lifts changes only even products.
An even first deformation gives zero odd derivative by equivariance.

These conditions apply also on the central component of a ramified
star with elliptic tails. Indeed, modulo $t^2$ all its nodes persist.
Dualizing differentials restrict to holomorphic differentials on
the components since the residues vanish at separating nodes.
In a product relation that extends modulo $t^2$, changes of the
coefficients of the relation contribute only even products.
Consequently the odd derivative must vanish.

For a vector space $T_1$ with symmetric multiplication
to $T_2$, and a subspace $V\subset T_1$, write
$k=2p+1$ for an integer $p\ge50$ and
\[
 Z(V,T)=\ker\left(\bigwedge^p V\otimes T_1
             \longrightarrow\bigwedge^{p-1} V\otimes T_2\right)
\]
for the kernel of the alternating Koszul differential. Explicitly
the map sends
\[
  (v_1\wedge\cdots\wedge v_p)\otimes f
   \longmapsto
  \sum_{i=1}^p(-1)^{i-1}
  (v_1\wedge\cdots\wedge\widehat v_i\wedge\cdots\wedge v_p)
  \otimes(v_i f).
\]
Take $R_\eta$ with first piece $S_n$ and second piece
$\Sym^2 S_n$ modulo the symmetric relations satisfying
\begin{equation}\label{eq:odd}
      Q(x,x)=0,\qquad \eta_z[Q(x,z)/(x-z)^2]=0 .
\end{equation}
We will use
\[
   N=\binom{2p}p,\qquad
   \beta=\frac{p}{4p-2},\qquad
   \theta=\frac12-\beta=\frac{p-1}{4p-2}.
\]
\begin{proposition}\label[proposition]{p:cycles}
Let $A_0\subset S_n$ have codimension $u_0$ and take
an integer $1\le m\le a$. There exist nonnegative
integers $c_1,c_2$ with $c_1+c_2=u_0$ giving the
following bounds. When $m=a$ we can take
$c_1=\operatorname{codim}(A_0+I)$ as in \eqref{eq:metric2}.
The same $c_1,c_2$ work for every integer $p\ge50$.
Suppose
\[
 \ell=2p+1,\quad \ell'\ge4p,\quad
 \ell\le m-c_1,\quad \ell'\le n-m-c_2 .
\]
Put $a_1=m-\ell$, $a_2=n-m-\ell'$. For a general
$k$-plane $V\subset A_0$ we have
\[
  \frac{\dim Z(V,R_\eta)}N
     \le \theta\ell'-2\beta\ell+6.6+a_1+a_2-\frac{|a_1-a_2|}2 .
\]
If in addition
\begin{equation}\label{eq:strong}
           \ell'\ge5p+a_1+4,\qquad a_1\le p-5,
\end{equation}
then we have
\[
 \frac{\dim Z(V,R_\eta)}N
     \le\theta\ell'-2\beta\ell+3+a_1+\frac{a_2}2
                                    -\frac{\max(a_1-a_2,0)}2 .
\]
\end{proposition}

Here $m,n-m$ will be the degrees of the two entries after
specialization. The numbers $c_1,c_2$ record the conditions imposed
on those entries by $A_0$. We first estimate cycles in degrees
$\ell,\ell'$ and then allow poles at infinity of orders $a_1,a_2$.
The choice $\ell=2p+1$ makes the first row a basis of a complete
series and leads to the Wronskian calculation of \cref{lem:single}.

\subsection{Lifting cycles to pairs of rational functions}
Here is a linear model for the odd test. In this section $\xi$
denotes the Laurent polynomial of moments of $\eta$.
Write $[\,\cdot\,]_+$ for the nonnegative powers of
a Laurent polynomial and put
\[
       \xi=\sum_{j=0}^{n-2}\eta(z^j)x^{-j-1},\qquad
       S(f)=[\xi f]_+,\qquad N_-(f)=\xi f-S(f).
\]
Here $N_-$ takes the negative part of $\xi f$.
Use these operations entrywise on vectors and rows.
For $f\in S_n$ one has
\[
    S(f)'=\eta_z\left[\frac{f(z)-f(x)-f'(x)(z-x)}
                                {(z-x)^2}\right]
\]
by summing on monomials. Take a basis of $V$ given by a
row $v$ of $k$ polynomials, with $s=S(v)$.
Write $\iota$ for contraction by a row. For a $p$-vector
$G$ with entries in $S_n$ put $F=S(G)$. The cycle tests
\eqref{eq:odd} are
\[
                 \iota_v G=0,\qquad
                 \iota_{s'}G+\iota_v F'=0 .
\]
Indeed the symmetric relation has coefficients given by
$(\iota_{v(x)}G(z)+\iota_{v(z)}G(x))/2$, whose constant
and linear terms in $z-x$ vanish by the first equation.

Consider the space of pairs
\[
             E=\{(S(f)+c,f):f\in S_n,\ c\in\CC\},
             \qquad L=(1,0).
\]
Lift the generators to $(s,v)$ and adjoin $L$ as generator
$e_0$, giving the rows $u_*=(1,s)$ and $v_*=(0,v)$.
We seek cycles with coefficients in $E$, that is, pairs
of $p$-vectors $F_*,G_*$ with entries together in $E$
satisfying
\begin{align}
 \iota_{u_*} F_*=\iota_{v_*}G_*=
       \iota_{u_*}G_*+\iota_{v_*}F_*&=0,\notag\\
                 \iota_{u_*'} G_*+\iota_{v_*} F_*'&=0 .
                 \label{eq:pairtests}
\end{align}

\begin{lemma}\label[lemma]{pairlift}
The space of solutions of \eqref{eq:pairtests} has dimension
at least $\dim Z(V,R_\eta)+\binom{k}{p}$.
\end{lemma}
\begin{proof}
Every original cycle lifts. In fact put
\begin{equation}\label{eq:lift}
 H=\iota_sG+\iota_v F,\qquad
 F_*=F-e_0\wedge\iota_s F,\qquad G_*=G-e_0\wedge H .
\end{equation}
Since $\iota_vG=0$ one has
\[
 H=-\iota_{N_-(v)}G-\iota_v N_-(G),\qquad
 \iota_{N_-(v)} N_-(G)=-\xi H+\iota_s F .
\]
The first identity bounds the degree of $H$ by $n-1$,
and taking polynomial parts of the second gives
$S(H)=\iota_s F$. Thus the entries belong to $E$.
The first three tests in \eqref{eq:pairtests} follow
by anticommutation of contractions. In the last test,
the part without $e_0$ is $\iota_{s'}G+\iota_v F'$.
The coefficient of $e_0$ is
\[
    \iota_{s'}H+\iota_v(\iota_s F)'
               =-\iota_s(\iota_{s'}G+\iota_v F'),
\]
so that too vanishes. The lift is injective by projection
to $G$.

We can count a further space of cycles among the pairs,
disjoint from the image of this lift. Take the usual
Koszul boundaries of $e_0\wedge\bigwedge^p V$. That
is, remove one factor in turn with alternating signs
and use its generator pair as coefficient. These solve
\eqref{eq:pairtests} by symmetry in each product test.
They are independent by the term obtained by removing
$e_0$, and this term has second entry zero. Their
projection onto the original $G$ is thus zero. We can
therefore subtract
\[
         \binom{k}p/N=(2p+1)/(p+1)>1.98
\]
from any normalized upper bound on the space of cycles
of the pairs.
\end{proof}

\subsection{Specializing the space of pairs}
The tests \eqref{eq:pairtests} make sense for any space
of pairs of rational functions. They are invariant under
rational changes of frame in the two entries and changes
of coordinate on the sphere. Indeed the first three say
the pointwise symmetric product vanishes. On their
kernel, twice the last test can be written
\[
       \iota_{u_*'}G_*-\iota_{v_*'}F_*+
                   \iota_{v_*}F_*'-\iota_{u_*}G_*' .
\]
The terms in which the derivative hits a change of frame
give a symmetric bilinear expression in the two pairs, which
vanishes by the first three tests. The remaining alternating
products acquire the determinant of the change of frame.
A change of variable gives the chain rule factor. The
dimension of the cycle space can only increase under
specialization in a fixed space of Laurent polynomials,
since the tests are linear equations on the coefficients
with entries polynomial in the chosen frames of the
spaces of pairs.

Let $\widetilde A_0$ be the inverse image of $A_0$ under $E\to S_n$,
$(u,f)\mapsto f$. A $k$-plane in $A_0$ is equivalent to a
$(k+1)$-plane in $\widetilde A_0$ containing $L$, by taking the
full inverse image. The distinguished line must therefore be
retained throughout the following specialization.

\ltitle{Specialization for $m<a$}
For the given $m<a$ we can take the affine
coordinate so that the matrix
\[
                   (\eta(z^{i+j}))_{0\le i,j<m}
\]
is invertible. Indeed in homogeneous notation put $l=m-1$.
The polynomials in a linear form $T$ given by
$\eta(v T^{n-2-l})$ for a basis $v$ of $S_l$
are independent by minimality of $a$ and spanning
by powers. Their Wronskian is nonzero. Taking derivatives
through order $l$ in an affine parameter gives the
matrix of $\eta(vw T^{n-2-2l})$ on $S_l$ up to basis
changes and nonzero factors. Take the zero of such
a general $T$ for infinity.

Consequently on $S_{m-1}$ the first $m$ coefficients of
$N_-(f)$ in powers of $x^{-1}$ give coordinates. Choose
a basis $f_i$ there, $1\le i\le m$, with
$N_-(f_i)=x^{-i}+O(x^{-m-1})$. Complete it with
$f^{[j]}=x^j+\text{terms of degree below }m$,
$m\le j\le n$, chosen so that
$N_-(f^{[j]})=O(x^{-m-1})$.
Use the frame change $(S(f)+c,f)\mapsto(c-N_-(f),f)$
and then, for $t\ne0$, replace the pairs by
\[
              \big(x^m(c-N_-(f)(x/t)),\ t^{2m}x^{-m} f(x/t)\big).
\]
With $c=0$, multiply the pair for $f_i$ by $t^{-i}$.
Its limit is $(-x^{m-i},0)$. Multiply the pair for
$f^{[j]}$ by $t^{j-2m}$. Its limit is $(0,x^{j-m})$.
The distinguished element $L$ becomes $(x^m,0)$.
These limits are independent. After reversing the
coordinate and reversing polynomials in each entry
we have therefore specialized $(E,L)$ to
\[
                  (S_m\oplus S_{n-m},(1,0)).
\]

The inverse image of $A_0$ in $E$ specializes along
with $E$, by properness of the Grassmannian, keeping
its codimension and the distinguished line. Any
$(k+1)$-plane in the limiting subspace containing
that line lifts to such a plane before specialization
by lifting a basis. Thus bounds for general planes
after specialization are upper bounds for general planes in the
original space. This uses the fact that the dimension of a kernel
of a matrix of regular functions is minimal on a dense open set
of an irreducible parameter space. By scaling the second entry
to zero we may next specialize the limiting subspace
to a split one. The distinguished section stays fixed.

\ltitle{Controlling the first projection when $m=a$}
In this case we can pass directly to a split bundle.
Write $D_0$ as the zero divisor of a polynomial $D_1$
of degree $a$, avoiding infinity. There is a polynomial
$R$ of degree less than $a$, coprime to $D_1$, such that
\[
     \eta(H)=\sum_{D_1(p)=0}
           \operatorname{Res}_p \frac{H(x)R(x)}{D_1(x)}\,dx .
\]
Indeed this is the perfect residue pairing on the
quotient by $D_1$. Locally at a point of multiplicity
$l$ it pairs complementary Taylor indices adding to
$l-1$ up to a unit. Minimality of the support gives
coprimality. Consequently the expansion of $R/D_1$
at infinity agrees with $\xi$ through $x^{-(n-1)}$
by the sum of residues. We may use $R/D_1$ in place
of $\xi$ to describe the space of pairs $E$, since
$S(f)$ changes by at most a constant for $f\in S_n$.

Choose $B_1$ of degree less than $a$ inverse to $R$
modulo $D_1$. Make the rational frame change
\[
 (u,f)\longmapsto (w,(f+B_1w)/D_1),\qquad w=D_1u-R f .
\]
This takes $E$ isomorphically onto $S_a\oplus S_{n-a}$.
Indeed for $u=S(f)+c$ the degree of $w$ is at most $a$,
and the second entry is polynomial by the congruence
and of degree at most $n-a$ since $2a\le n$. Now use
injectivity and dimension. The distinguished section
becomes $(D_1,B_1)$.

The first projection of the inverse image of $A_0$
has codimension $\operatorname{codim}(A_0+I)$ in $S_a$.
It contains $D_1$, and modulo $D_1$ its image is
that of $A_0$ multiplied by the unit $-R$. Scale
the second entry to zero as above. The limiting
subspace is the sum of this first projection and
the original intersection with the second summand,
as is seen by taking an adapted basis. The
distinguished section becomes $(D_1,0)$.

\ltitle{Final specialization in both cases}
In each summand take a simultaneous
coordinate limit at a general point using its ordinary
vanishing sequence, by the Wronskian again. Specifically
move a general point to zero by translation, scale
$x$ toward zero and retain the lowest monomials.
The distinguished section becomes a nonzero multiple
of $(1,0)$. A subspace of codimension $c$ in $S_j$
limits to $S_{j-c}$, interpreted as zero if $c=j+1$.
Consequently the limiting subspace is
$S_{m-c_1}\oplus S_{n-m-c_2}$ where the sum of
the two codimensions is $u_0$. Use these $c_1,c_2$
in the proposition. All specializations of the
ambient subspace to this point depend only on
$A_0,\eta,m$, independently of $k$.

For $\ell,\ell'$ as in the statement it now suffices
to bound the cycle dimension for a general $(k+1)$-plane
containing $(1,0)$ in the space of sections of
\[
                    E'=\OO(\ell)\oplus\OO(\ell').
\]
We include its sections as affine polynomials
in the limiting subspace just obtained. We first bound
cycles with coefficients in $H^0(E')$, and then allow
coefficients in $S_m\oplus S_{n-m}$. In the frames
of $E'$ the latter change permits poles at infinity.
We will bound the additional dimension directly
using their leading coefficients. The tests can
always be checked on the affine chart.

\subsection{Separating the two summands}\label{sec:split}
Write $V_*=\CC^{k+1}$ with basis $e_0,\ldots,e_k$.
Specify the generators by two rows $u,v$ on $V_*$
of sections of $\OO(\ell)$ and $\OO(\ell')$, respectively.
In affine coordinates $u(e_0)=1$, $v(e_0)=0$.
Subject to this condition the two rows are general.
Here $u,v$ stand for rows, independently of our notation
for the unitary rank. Write $\iota$ for contraction
on the exterior algebra by a row. A cycle has two
parts
\[
      F\in\bigwedge^p V_*\otimes S_\ell,\qquad
      G\in\bigwedge^p V_*\otimes S_{\ell'}.
\]
By \eqref{eq:pairtests} we have
\[
 \iota_u F=\iota_v G=\iota_u G+\iota_v F=0
\]
and
\begin{equation}\label{eq:fg}
                         \iota_{u'}G=-\iota_v F'.
\end{equation}

Let $\mathcal K$ denote the common kernel of
$u,u',v$, that is, the kernel of the map
\[
 V_*\otimes\OO\longrightarrow
        J^1\OO(\ell)\oplus\OO(\ell')
\]
where $J^1$ denotes first jets.

\begin{lemma}\label[lemma]{jetlemma}
For general rows subject to the given constraint the map is
surjective and
\begin{align}\label{eq:jetbundle}
 \frac{h^0\big((\textstyle\bigwedge^{p-1}\mathcal K)(2\ell-4)\big)}N
       &\le \tfrac32,\notag\\
 \frac{h^0\big((\textstyle\bigwedge^p\mathcal K)(\ell')\big)}{N}
      &\le \theta\ell'-2\beta\ell+2+2\beta .
\end{align}
Under \eqref{eq:strong}
we also have
\begin{equation}\label{eq:strongjet}
 H^0\big((\textstyle\bigwedge^{p-1}\mathcal K)(2\ell-4+a_1+1)\big)=0 .
\end{equation}
\end{lemma}

\begin{proof}
The general $u$ is a basis of $S_\ell$ with the
given first entry. In the monomial basis the kernel
of $u,u'$ is $\OO(-2)^{2p}$, generated by
\[
       x^2 e_i-2x e_{i+1}+e_{i+2},\qquad 0\le i\le\ell-2 .
\]
Indeed these are killed by the two rows and, after
homogenization, are independent on the affine chart
by the last terms and at infinity by the first
terms. The same splitting holds in any basis.
The general $v$ is nonzero on this kernel at every
point, since vanishing on the fiber at a given
point has codimension at least $2p-1$ in the
space of rows with $v(e_0)=0$. Thus the map to the
jet and value bundle is surjective.

For $t=3,4$ we have for general $v$
\[
 h^0(\mathcal K(t))\le\max(0,2p(t-1)-\ell'-1).
\]
In fact the space of sections of the jet kernel
twisted by $t$ has dimension $2p(t-1)$. Fix any
nonzero section up to scalar. It has a nonzero
entry away from index zero since $u(e_0)=1$ on the
affine chart. So vanishing of its product with
$v$ imposes at least $\ell'+1$ independent conditions,
by varying that one entry of $v$. The assertion
follows by bounding the dimension of the incidence
variety and then of its general fiber over $v$.

Write $\mathcal K=\bigoplus_{i=1}^{2p-1}\OO(-d_i)$
by the splitting theorem on the line. We have
$d_i\ge4$ by the case $t=3$, since $\ell'\ge4p$.
Hence any $p-1$ sum to at least $4p-4$, and as
$2\ell-4=4p-2$ each line in the first bundle of
\eqref{eq:jetbundle} has at most three sections.
By Serre duality its space of sections is dual
to the first cohomology of the second bundle,
since $\det\mathcal K=\OO(-2\ell-\ell'+2)$.
Both bundles have rank $N/2$. The Euler characteristic
of the second is
\[
  \binom{2p-1}p(\ell'+1)-
        \binom{2p-2}{p-1}(2\ell+\ell'-2).
\]
The binomial coefficients are $N/2$ and $\beta N$.
This proves \eqref{eq:jetbundle}.

Finally suppose \eqref{eq:strong} holds. By $t=4$ at most $\max(0,6p-\ell'-1)$ of
the $d_i$ are four. Any $p-1$ of them therefore
sum to at least
\[
    5(p-1)-\max(0,6p-\ell'-1)\ge4p+a_1 .
\]
\end{proof}

To apply this lemma, consider $\iota_{u'}F'$.
This expression
is killed by $\iota_{u'}$ and by $\iota_u$ since
$\iota_u F'=-\iota_{u'} F$. It is also killed by
$\iota_v$ by \eqref{eq:fg}. Under multiplication of
both $u$ and $F$ by the same frame-change function
the terms involving its derivative cancel by
$\iota_u F=0$ and its derivative. Under coordinate
changes there are two differential factors. Hence
this expression is a global section of the first bundle
in \eqref{eq:jetbundle}. It depends only on $F$.
Moreover the kernel of the projection of cycles
onto $F$ consists of sections of the second bundle
by \eqref{eq:fg} and the product conditions.
Thus beyond the two bounds in \eqref{eq:jetbundle}
we need only bound the dimension of the solutions of
\begin{equation}\label{eq:onlyF}
                      \iota_u F=\iota_{u'}F'=0 .
\end{equation}

\subsection{The single-row equation}\label{sec:finite}

Here we use the Wronskian argument for syzygies of
the tangent developable of a rational normal curve,
as in \cite{AF}. We include the needed vanishing
argument to specify the exterior degree and all maps.
For general $u$ its $2p+2$ entries form a basis of
$S_\ell$ since $\ell=2p+1$, even with the first
entry specified.
\begin{lemma}\label[lemma]{lem:single}
For such a basis the space of solutions $F$ of
\eqref{eq:onlyF} has dimension $\binom{2p+2}{p+1}<4N$.
\end{lemma}
\begin{proof}
Identify the coordinate space with $S_\ell$ using
the basis $u$. Then $F$ is a polynomial
$\Phi(x_1,\ldots,x_p,z)$ alternating in the first
$p$ arguments, of degree at most $\ell$ in each
variable. The last variable is the argument of
the coefficients of $F$. Evaluation of one of
the first $p$ entries at $z$ is contraction by
$u(z)$, up to a nonzero factor. Hence the first
equation implies divisibility by the Vandermonde
$\Delta$ in \emph{all} $p+1$ variables, since
the alternating condition already gives divisibility
by the differences among the $x_i$.

Put $d=p+1$. Thus $\Phi=\Delta G$, where $G$
is symmetric in its first $d-1$ variables and
has degree at most $\ell-p=d$ in each variable.
The second equation tests
$\partial_{x_1}\partial_z\Phi$ at $x_1=z$.
Since $\Delta/(x_1-z)$ is symmetric in this
pair of variables, this is equivalent to
\[
                (\partial_{x_1}-\partial_z)G
                               \big|_{x_1=z}=0 .
\]
We show that the solutions are exactly the fully
symmetric $G$.

\ltitle{The Wronskian map}
In the rest of this proof write $V=S_d^*$. The linear
map just imposed has domain $\Sym^{d-1}S_d\otimes S_d$
and target $\Sym^{d-2}S_d\otimes S_{2d-2}$.
On a symmetrized product in the first $d-1$ variables
it takes the Wronskian of one factor with the last
one and averages over the choices of that factor.
The Wronskian
\[
 \bigwedge^2 S_d\longrightarrow S_{2d-2},\qquad
                      f\wedge h\longmapsto f'h-fh'
\]
is surjective by using monomials, and nonzero on
every nonzero decomposable vector. Denote by $D$
the image of its dual in $\bigwedge^2 V$.
The transpose of the test thus has image that of
\[
 D\otimes\Sym^{d-2}V\longrightarrow
                       \Sym^{d-1}V\otimes V,\qquad
             (a\wedge b)\otimes s\longmapsto
                              (sa)\otimes b-(sb)\otimes a
\]
where the formula denotes restriction from the full
exterior square. We claim its image is the whole
kernel of multiplication into $\Sym^d V$.

\ltitle{The flag calculation}
Use the Grassmannian of rank-two quotients of $V$
with universal quotient $\mathcal Q$, writing
$\OO(1)=\det\mathcal Q$. The $2d-1$ sections
$D$ generate this line bundle, by nonvanishing of
the Wronskian on independent pairs in $V^*$.
We show that
\begin{equation}\label{eq:acyclic}
  (\Sym^{d-2}\mathcal Q)(-i)
    \text{ has zero cohomology in all degrees for }1\le i\le2d-2 .
\end{equation}
Use the flag space of successive quotients
$V\to\mathcal Q\to L$ with $L$ a line, and put
$M=\ker(\mathcal Q\to L)$. The pushforward of
$L^{d-2-i}M^{-i}$ to the Grassmannian is the
bundle in \eqref{eq:acyclic}, with higher direct
images zero, since $LM$ is the determinant and
$d-2\ge0$. Products of line bundles here denote
tensor products.

In the other direction use the projective space
of quotient lines of $V$ with tautological sequence
\[
           0\longrightarrow\mathcal R
           \longrightarrow V\otimes\OO
           \longrightarrow L\longrightarrow0 .
\]
The flag space is the projective bundle of quotient
lines $M$ of $\mathcal R$, of relative dimension $d-1$.
For $1\le i<d$ the negative twist $M^{-i}$ gives
zero in every direct image. For $i=d+j$, $0\le j\le d-2$,
the only possible direct image of $L^{d-2-i}M^{-i}$
is in degree $d-1$ and is
\[
              \Sym^j\mathcal R^\vee\otimes
                        (\det V)^{-1}\otimes L^{-j-1}
\]
by relative duality. It too has zero cohomology,
since the dual tautological sequence gives the
presentation
\[
 0\to L^{-1}\otimes\Sym^{j-1} V^*
       \to \Sym^j V^*\otimes\OO
       \to \Sym^j\mathcal R^\vee\to0
\]
with zero first term for $j=0$. After twisting,
the line bundle powers $-j-2,-j-1$ lie between
$-d$ and $-1$, acyclic on $\PP^d$.
This proves \eqref{eq:acyclic}.

Tensor the exact Koszul complex of the generating
sections $D$ by $(\Sym^{d-2}\mathcal Q)(1)$. The
terms to the left of $D\otimes\Sym^{d-2}\mathcal Q$
are acyclic by \eqref{eq:acyclic}. Hence
\[
 D\otimes H^0(\Sym^{d-2}\mathcal Q)
       \longrightarrow H^0((\Sym^{d-2}\mathcal Q)(1))
\]
is surjective. The flag description identifies the
two spaces of sections with $\Sym^{d-2}V$ and
$H^0(\mathcal R\otimes L^{d-1})$, respectively,
using $L^{d-2}$ and $L^{d-1}M$. The second is
the kernel of multiplication in the claim.
On a line quotient the section $a\wedge b$ gives,
up to sign, the vector $a_L b-b_L a$ with $a_L,b_L$
the images in $L$. Hence the map on sections
is exactly the indicated transpose up to sign.

Dualizing proves that $G$ must be fully symmetric.
Conversely every fully symmetric $G$ passes the
test. This gives dimension
$\dim\Sym^d S_d=\binom{2d}d<4N$ as asserted.
\end{proof}

\subsection{The dimension estimate}
\begin{proof}[Conclusion of the proof of \cref{p:cycles}]
For general rows both \eqref{eq:jetbundle} and the basis
condition hold by irreducibility. Combining
\cref{jetlemma,lem:single}, we see that the dimension for
coefficients in $H^0(E')$ divided by $N$ is at most
\[
             \theta\ell'-2\beta\ell+4+3+\tfrac12+2\beta .
\]
\ltitle{Allowing poles at infinity}
Set $a_1=m-\ell$, $a_2=n-m-\ell'$.
Allow coefficients in $S_m\oplus S_{n-m}$, as required
at the end of the specialization argument. Near infinity
use the frames of $E'$ and the parameter $z=1/x$.
The coefficient vectors $F,G$ are now allowed poles
of orders $a_1,a_2$, respectively. The generator
rows $u,v$ remain regular, with $u,u',v$ independent
by \eqref{eq:jetbundle}. We also take $u,v,v'$ independent
at infinity, another nonempty open condition since
the rows away from entry zero have arbitrary first
jets there. The tests in these frames are unchanged
by their invariance, with prime now denoting
differentiation in $z$.

Filter the cycle space by common pole order $j$.
For $j\ge1$ let $F_j,G_j$ denote the coefficients
of $z^{-j}$ at this step. The coefficient of
$z^{-j-1}$ in \eqref{eq:fg} gives $\iota_v F_j=0$
at zero. By the three product tests both coefficients
therefore lie in the $p$-th exterior power of
the common kernel of $u,v$ at zero, of dimension
$\binom{2p}p=N$ for this exterior power. There are at most
$a_1$ such coefficients for $F$ and $a_2$ for $G$.

When $j>\min(a_1,a_2)+1$ there is a third constraint.
If $j>a_1+1$, then $F$ has no terms at pole orders
$j,j-1$. Thus \eqref{eq:fg} at order $j$ gives
$\iota_{u'}G_j=0$. If $j>a_2+1$, differentiate
$\iota_u G+\iota_v F=0$ and use \eqref{eq:fg} to
obtain $\iota_{v'} F=-\iota_u G'$. Hence
$\iota_{v'}F_j=0$. By triple independence
we get at most $\binom{2p-1}p=N/2$ parameters
at each such order.
Thus the extra dimension divided by $N$ is bounded by
\[
                      a_1+a_2-\frac{|a_1-a_2|}{2}+\frac12 .
\]
Combining with the bound for coefficients in $H^0(E')$
and subtracting the additional boundaries of \cref{pairlift}
gives the first bound of \cref{p:cycles}, since
$4+3+1+2\beta-1.98<6.6$.

\ltitle{The stronger estimate}
Assume \eqref{eq:strong}. The expression $\iota_{u'}F'$
has at most a pole of order $a_1+1$ at infinity
in the first bundle in \eqref{eq:jetbundle}. Thus
it is zero by \eqref{eq:strongjet}. The kernel of
projection onto $F$ consists of sections of
$(\bigwedge^p\mathcal K)(\ell'+a_2)$. This bundle
has vanishing first cohomology by the same duality
and \eqref{eq:strongjet}, so its normalized section
count is
\[
             \theta\ell'-2\beta\ell+\tfrac12+2\beta+a_2/2 .
\]
Now filter just the projection onto $F$ by pole order.
At pole order zero its dimension is at most
$(4-2/(p+1))N$ by \cref{lem:single}.
At each positive order $j$,
$\iota_u F=\iota_{u'}F'=0$ implies that the leading
coefficient is killed by $u,u'$ at zero, giving at
most $N$ parameters. For $j>a_2$ it is also killed
by $v$ by the coefficient of $z^{-j-1}$ in
\eqref{eq:fg}, giving at most $N/2$ parameters.
Subtract the additional boundaries once more from
the total bound. The resulting constant is
\[
    4-\frac{2}{p+1}+\frac12+2\beta-
       \left(2-\frac{1}{p+1}\right)
           =\frac52+2\beta-\frac{1}{p+1}\le3 .
\]
This gives the second bound.
\end{proof}

\section{Filtered cycles in the family}\label{sec:compare}

We return to the family $f:S\to B$ of \cref{sec:setup}. Our aim in
this section and the next is to prove the following theorem.

\begin{theorem}\label{th:ramification}
If $g\ge1000$, the sign lift of the Shimura curve has no interior
ramification.
\end{theorem}

Assume throughout the two sections that $g\ge1000$ and $b>0$.
By \cref{branch}, $u/g<0.061$. We will compare two inequalities
for the surface $S$. One is \eqref{bmy}. The other comes from
the degree of a direct image whose general fiber consists of
Koszul cycles. For the latter we need two ranks, the normalized
dimension $D$ of the cycles and a weighted dimension $D'$ coming
from the splitting $E=A\oplus U$. The main estimate of this
section is \eqref{eq:up}. It bounds both ranks in terms of the
data at a single branch.

\subsection{Interior stars}
All ramified fibers are stars by \cref{branch}. We first
describe the other interior singular fibers.

\begin{lemma}\label[lemma]{interiorstars}
Every singular unramified interior fiber has a component of
gonality greater than three. It is a star with this component
as center and with elliptic tails.
\end{lemma}
\begin{proof}
The second assertion follows from \cref{star}. Suppose for a
contradiction that all components have gonality at most three.
Delete the elliptic leaves as in \cref{ordinarytree}.
The retained tree is nonempty since otherwise the
genus would be at most two. It is a star. Choose
a center so that at each of the other retained
vertices mode two is missing on the edge to the center.
This is possible by the proof of \cref{ordinarytree},
since on a retained edge just one end misses mode two
and that end is a leaf of the retained tree.
In particular each such outer vertex has a pencil of
degree two, and all its marks are branch points of
that pencil. Its valency is at most its genus plus
one. Indeed the normalized differential with a double
pole at the mark of the retained edge vanishes at
every other mark by \cref{valence}. It is anti-invariant
under the pencil involution by its principal part and
normalization, so each of these zeros has order at
least two. This includes the genus-one case with the
involution used in \cref{ordinarytree}.

Let $h_0$ be the genus of the center and $m$ the
number of retained vertices. Then $h_0\le12+3u$
by \cref{metric}, and $m-1\le2h_0+1$ by \cref{valence}.

\ltitle{A fifth-mode test}
Suppose $h_0\ge5$. We show that every retained outer
vertex together with its elliptic leaves contributes
at most two to the genus. Fix a retained edge.
At the center, mode three is missing in the sense of
\cref{ordinarytree}. In particular three is a
nongap at the mark. Two is a gap since otherwise
the hyperelliptic gap sequence supplies three.
Five is a gap as well, since the semigroup generated
by three and five leaves only four positive integers
outside it. If the outer genus is at least three,
the gaps on that side include one, three and five
by the double cover.

We can also supply these three modes on an outer
vertex of genus two with another mark. Indeed let
$p$ be the mark of the retained edge and $q$ the
other mark. Use the double-pole differential from
$q$ as in \cref{ordinarytree}, with integral mode
coefficients at $p$ and input allowed over $\CC((t))$.
It vanishes at $p$ and is anti-invariant. Subtract a
multiple of a holomorphic differential vanishing to
order two there to cancel the second-order coefficient
in an odd coordinate. The zero now has order at least
four by parity, hence exactly four since there is
just one double pole and the genus is two.
Thus five is available along with one and three.

In either case choose on the two capped sides
inputs whose first coefficients are identically
zero and fifth coefficients identically one.
On the center side set the second coefficient to
zero and do the same for the fourth if four is a gap.
On the outer side set the third coefficient to zero.
These prescriptions can be met by linear combinations
over $\CC[[t]]$, since the indicated rows are
independent at $t=0$ on the inputs just described.
On the center side the third and fourth coefficients
are $O(t)$ by the gap sequence. On the outer side the
second and fourth are $O(t)$ by the construction
using initial orders zero, two and four.

The direct transmission in \cref{sec:cross} now
starts in order five with a nonzero coefficient.
The first three terms vanish and the fourth has
order at least six. Additional crossings start
in order at least $4+1+3$, by the costs from the
two inputs at the ends. Include a second input on
each side with nonzero evaluation. The corresponding
mixed entries have orders at least four and three,
while the evaluation pivot has order one. The
determinant thus has order six, contradicting
rank one.

Thus a genus-two outer vertex has no elliptic leaf,
and higher outer genus is impossible. A genus-one
outer vertex has at most one elliptic leaf by the
valency bound. The center has valency at most $h_0+u$ by
\cref{completion}. Thus it has at most $h_0+u-(m-1)$
elliptic leaves. Also $m-1\le h_0+2$. Indeed
three is a nongap at each mark of a retained edge
on the center, giving a totally ramified trigonal
map there. All such maps give the same pencil.
Two distinct pencils would give a birational map
to a curve of bidegree $(3,3)$ in the product of two
lines, since three is prime, whereas such a curve
has arithmetic genus four. Each mark thus uses two
of the $2h_0+4$ ramification units of one map.
It follows that
\[
   g\le 2h_0+u+(m-1)\le3h_0+u+2\le38+10u,
\]
which is impossible.

\ltitle{Small center}
Let $h_0\le4$, so that $m-1\le9$.
Remove the center with its own elliptic leaves.
There remain $m-1$ pieces, each consisting of a
retained outer vertex with its elliptic leaves.
The restriction of $P$ to these pieces is block
diagonal by distances. The cross block between their
union and the removed part has rank at most $m-1$,
since across each joining edge there is only the
first transmission. Therefore, writing $P_i$ for
the diagonal blocks, we have
\[
          \sum_i \rk(I-P_i\bar P_i)\le u+m-1 .
\]
Indeed the direct sum of the indicated errors is
the compression of $I-P\bar P$ plus the product
of the cross block with its adjoint.
Apply \cref{metric} to each remaining retained
vertex, since its compressed error rank is at most
the residual rank of the piece. The sum $M_0$ of
the genera of all retained vertices satisfies
\[
 M_0\le h_0+8(m-1)+3(u+m-1)=h_0+11(m-1)+3u .
\]
The sum of the valencies of the retained vertices in the original
tree is at most $M_0+h_0+m$, using $2h_0+1$ at the center
and genus plus one elsewhere. Of these $2(m-1)$
are used internally. Thus
\[
  g\le2M_0+h_0+2-m\le3h_0+21(m-1)+6u+1\le202+6u ,
\]
a contradiction.
\end{proof}

For any of the stars write $d$ for the number of
tails and $h=g-d$ for the genus of the center,
allowing $d=0$ at a smooth branch. At a ramified
fiber we have $d/g\le0.4$ and $4a\ge h-4-3u$ by
\cref{branch,metric}. Write $e_1,e_2$ for the
total numbers of tails of the unramified and
ramified stars, respectively, as in \eqref{bmy}.

\subsection{Choosing the exterior degree}
Among the ramified fibers choose one with the fewest
tails. In this subsection use $h,d,a$ from that fiber.
Write $s=e_2/(gb)$, so $d/g\le s\le0.4$ by
\cref{branch}, and $h\ge(1-s)g$. Divide the range
of $s$ into the three intervals
\[
 I_1=[0,0.04],\qquad I_2=(0.04,0.09],\qquad I_3=(0.09,0.4].
\]
In each case \cref{p:prim,branch} give an upper bound $\tau_*$
for $u/g$. The table specifies $m$ for \cref{p:cycles}, the
constants $\alpha,C_0$ in
\eqref{eq:Ah} and $1000\tau_*$ in the column selected by $s$.
\begin{equation}\label{eq:parameters}
\begin{array}{c|ccc|ccc}
 a/h & m&\alpha&C_0 & I_1 & I_2 & I_3\\\hline
 (0,0.29] &\min(a,\lfloor (h+u)/4\rfloor)&1/4&4.8&26^*&30&37\\
 (0.29,0.313] &\lfloor\alpha h\rfloor&0.29&8.3&46&47&56\\
 (0.313,1/2] &\lfloor\alpha h\rfloor&0.313&8.3&61&61&61
\end{array}
\end{equation}
In the starred entry use $26$ when $u\le26$. For
the exceptional case $27\le u\le29$ use $29$ there
and the refined estimate \eqref{eq:exception} below.
In all cases $m\le a$.

Write $n=h-1$ and let $A_0\subset S_n$ be the
projection of $A$ to the center, of codimension
$u_0\le u$. Obtain $c_1,c_2$ from \cref{p:cycles} with
this $m$, using \eqref{eq:metric2} for $c_1$
when $m=a$. Put $\ell'=n-m-c_2$ and take
\[
     \ell=2p+1=\text{largest odd integer at most }
                   \min(m-c_1,1+\ell'/2).
\]
Here $h\ge600$ and $u/h<0.107$. In the first row
$u\le37$ and
\[
                  m\ge h/4-1-3u/4+c_1.
\]
Indeed for $m=a$ this follows from \eqref{eq:metric2}
and for $m=\lfloor(h+u)/4\rfloor$ it follows from
$c_1\le u$. In this row $\ell'\ge h-1-(h+u)/4-u>2m$.
In the other rows $m-c_1\ge0.29h-1-u$ and
$\ell'\ge0.687h-1-u$. These bounds give
\[
     p\ge P,\qquad
     P=\begin{cases}
           100 & s\in I_1,\\
            80 & s\in I_2,\\
            50 & s\in I_3 .
        \end{cases}
\]
Indeed, in each column substitute $h\ge(1-s)g$ and $g\ge1000$,
using $u\le29,30,37$, respectively, in the first row and
$u<0.061g$ in the last two rows.
In particular $\ell'\ge4p$.

Fix this $p$ for the entire family. Use $k=2p+1$,
$N=\binom{2p}p$, $\beta=p/(4p-2)$ and
$\theta=1/2-\beta$ as in \cref{sec:cycles}. Put
\[
 \nu_*=\frac{\binom{2p-3}p}N,\qquad \zeta=1-\frac pk .
\]

\begin{lemma}\label[lemma]{centralcycles}
For a general $k$-plane $V_0\subset A_0$ we have
$\dim Z(V_0,R_\eta)/N\le A_h$, where
\begin{equation}\label{eq:Ah}
 \begin{split}
 A_h&=c h+c' u+C_0,\qquad c=\theta-(\theta+2\beta)\alpha,\\
 c'&=\begin{cases}
  \tfrac14+\beta+\tfrac34(\theta+2\beta)&\text{first row},\\
  1+\beta-\theta/2&\text{other rows}.
 \end{cases}
 \end{split}
\end{equation}
For the exceptional entry in \eqref{eq:parameters}, with $27\le u\le29$,
we can use the sharper bound
\begin{equation}\label{eq:exception}
                         A_h=ch+31.7 .
\end{equation}
\end{lemma}
\begin{proof}
Put $a_1=m-\ell$, $a_2=c_2$ as in \cref{p:cycles}.
\ltitle{First row}
We have $a_1=c_1+\epsilon$ with $\epsilon=0$ or $1$,
so $a_1\le38\le p-5$. Also
\[
 \ell'-5p-a_1=h+\tfrac32-\tfrac72 m-c_2+\tfrac32 a_1
                \ge h/8+\tfrac32-15u/8\ge4 .
\]
Thus we have the stronger bound in \cref{p:cycles}.
It is
\[
 \theta n-(\theta+2\beta)m+3+
     (1+2\beta)a_1+\beta c_2-\tfrac12\max(a_1-c_2,0).
\]
Use the lower bound on $m$ in this row. After
subtracting $ch+(\tfrac34(\theta+2\beta)+\beta)u+3+2\beta$
we have at most
\[
 \tfrac12 c_1+(1+2\beta)\epsilon
              -\tfrac12\max(c_1+\epsilon-c_2,0)
       \le \tfrac14 u+(\tfrac34+2\beta)\epsilon .
\]
This proves \eqref{eq:Ah} since $3.75+4\beta<4.8$.

For \eqref{eq:exception} we have $m=a$ and $c_1\le9,5,2$ respectively for
$u=27,28,29$ by \cref{p:prim}. Omitting the negative
maximum term gives an additive bound beyond $ch$ of
$(c'-1/4)u+c_1/2+4+4\beta<31.7$ in all three cases.

\ltitle{The other rows}
The first bound in \cref{p:cycles} is
\[
 \theta n-(\theta+2\beta)m+6.6+
 (1+2\beta)a_1+(1-\theta)c_2-|a_1-c_2|/2 .
\]
If $a_1\le c_1+1$, the last three terms are at most
$c'(u+1)$ since the two coefficients have average $c'$
and differ by less than one. Otherwise $\ell>\ell'/2-1$
and
\[
 a_1\le1.5m-n/2+c_2/2+1
       \le c_2/2-0.023h+1.5\le0.4c_2,
\]
using $c_2/h<0.107$ and $h\ge600$. In this case
the last three terms are bounded by
$[0.4(1+2\beta)+1-\theta-0.3]c_2\le c'u$.
The additive constant is bounded by $6.6+c'+2\beta<8.3$.
This proves \eqref{eq:Ah}.
\end{proof}

\subsection{Subbundles on auxiliary covers}
Set $j=\min(2,u)$ and take a general
$k$-plane $V$ in the Hodge space of a general fiber
projecting with rank $j$ to $U$. Its intersection
with $A$ has dimension $k-j$, and the $j$ generators
projecting to $U$ can have arbitrary lifts. The closure
of this choice contains the planes in $A$.

At any given interior point, a general plane subject to this
projection condition generates the canonical bundle on a smooth
fiber, or on every positive component of a singular fiber. The two evaluation rows
at any interior node on the stable model are independent
on the plane. To see this, each such evaluation is
nonzero on $A$. Indeed the cross block in $P$ is a
nonzero multiple of the product of these evaluations.
Since $A=(\ker P)^\perp=\operatorname{im}\bar P$, the projection
of $A$ to the component contains the Riesz representative
of this evaluation, by considering inputs supported
on the neighbor. Here the Hodge space is the direct
sum of the canonical spaces of the components.

Thus a general section in $A$ restricts to a nonzero section
on each component and is nonzero at all the indicated marks. We can include this section and a general section of
the full Hodge space in the plane, completing to the specified
projection rank because $j=\min(2,u)$ and $k-j\ge1$. The second section can avoid the
finitely many zeros of the first one by canonical
generation, and can ensure independence at the nodes.
All the required conditions are open.

Write $V_A=V\cap A$. On a general fiber $F$ put
\[
  M_V=\ker(V\otimes\OO_F\to K_F),\qquad
  D=\frac1N h^0(F,\bigwedge^p M_V\otimes K_F).
\]
This section space is the kernel of the alternating
multiplication map from $\bigwedge^p V\otimes H^0(K_F)$
to $\bigwedge^{p-1}V\otimes H^0(2K_F)$, even with a
base divisor, by taking the evaluation sequence onto
the image line bundle. Filter $\bigwedge^p V$ by
\[
   \mathcal F_q\bigwedge^p V=
   \operatorname{im}\left(\bigwedge^{p-q}V_A\otimes
                         \bigwedge^q V\longrightarrow\bigwedge^p V\right).
\]
Thus at most $q$ entries come from outside $V_A$.
For $0\le q<j$ write $ND_{\le q}$ for the dimension of
the part of the kernel in
$\mathcal F_q\bigwedge^p V\otimes H^0(K_F)$. Put
\[
                 D'=\sum_{0\le q<j}D_{\le q} .
\]
This sum will measure the possible loss in the
slope estimate.

\begin{lemma}\label[lemma]{auxiliary}
There are finite covers $\pi:B'\to B$ of smooth curves and
subbundles $V\subset\pi^* E$ of rank $k$ with constant
projection rank $j$ to $\pi^*U$ such that
\[
           \frac{\deg V}{\deg\pi}\longrightarrow(k-j)\mu .
\]
We can take all the covers unramified above any fixed finite
set, including the singular fibers and all interior branches.
At each point of this set we can require every plane above it
to satisfy any prescribed nonempty Zariski open condition among
planes of projection rank $j$. The dimensions $ND,ND_{\le q}$
on the generic fiber can be taken to be the general values
defined above.
\end{lemma}
\begin{proof}
We first choose the intersection with $A$ and the image in $U$.
For subspaces of dimension $m$ in a semistable bundle of slope
$\nu$ consider the relative Grassmannian, with tautological
subbundle $V_0$. The class
\[
                   -c_1(V_0)+m\nu F_0
\]
with $F_0$ the pullback of a point on the base, is
nef by semistability after finite pullback and relatively
ample. Its top intersection is zero. Indeed after
finite pullback normalize the slope to zero by twisting.
The pushdown to codimension one is then a multiple of
the first Chern class of the ambient bundle by the
Grassmannian bundle formula. On the fiber product of
the Grassmannians for the intersection in $A$ and the
projection to $U$, the sum of the two such classes
has the same properties by expansion. Denote the sum by $H_0$
and the relative dimension of the product by $l$. Since
$H_0$ is nef and relatively ample, $H_0+\epsilon F_0$ is
ample for every rational $\epsilon>0$ by the Nakai--Moishezon
criterion. Take smooth general complete intersection curves
in sufficiently divisible multiples of this class. For each
such curve $C'$,
\[
   \frac{H_0\cdot C'}{F_0\cdot C'}
     =\frac{H_0(H_0+\epsilon F_0)^l}
             {F_0(H_0+\epsilon F_0)^l}=l\epsilon .
\]
Both summands therefore have ratios tending to zero by nefness.
These curves dominate the base, and by general position they
meet each specified fiber transversally within the prescribed
open set. This gives the desired covers for the two subspaces.
A Grassmannian of fiber dimension zero requires no choice.

For $j>0$, denote the projected subbundle by $V_U$.
To realize general lifts it suffices to
construct maps $V_U\to A$ taking general values at
the finitely many points in question, also including
a general smooth point. Indeed this leaves $\det V$
unchanged. On the auxiliary base the bundle
$U^*\otimes A$ is semistable of positive slope.
By the same Grassmannian construction for lines,
on a further cover we can find finitely many positive
degree line subbundles spanning its fibers at all the
specified points. Use a fiber product of the projective
bundles of lines and impose independence there as an
open condition on the complete intersection curve.
Each positive line bundle has a section on a further
cover nonzero at all the specified points, by taking
a root of a general section of a sufficiently high
power. All covers may be chosen unramified there.
Linear combinations of the resulting maps $U\to A$
therefore attain arbitrary values at any one specified
point on the final cover. Restrict to $V_U$.
A general combination simultaneously satisfies every
one of finitely many nonempty open conditions, since
each holds on a dense open in this parameter space.
For a joint open condition on planes and lifts we choose the
planes first where the open set of lifts is nonempty. We also
include one general smooth point and impose maximal rank for
each of the finitely many cycle maps there. This ensures the
generic dimensions in the lemma by semicontinuity.
\end{proof}

\subsection{Restrictions on reductions of cycles}\label{subsec:restrictions}
\begin{proposition}\label[proposition]{filtered}
At the chosen ramified fiber with the fewest tails, take
$A_h$ from \cref{centralcycles}. Then
\begin{equation}\label{eq:up}
 D\le A_h+\theta d,\qquad
 D'\le j\zeta A_h+j\nu_* d+\tfrac12\beta\min(u,2d).
\end{equation}
\end{proposition}
\begin{proof}
Use a cover as in \cref{auxiliary}, with the prescribed
fibers including all singular fibers and branches. Work at
any point over the chosen branch.

\ltitle{The central component}
Choose a lattice basis in the cycle kernel on the generic
fiber, saturated in $\bigwedge^p V\otimes E$ over the
local discrete valuation ring. The reductions are
independent in this ambient space. In detail the
lattice is the intersection of the generic kernel
with the free module over the local ring. Its
quotient in the free module is torsion-free. The
product equations hold identically on the stable
family for each lattice element, since they hold on
the generic fiber and $\omega_f^2$ is flat. This
procedure does not require base change for the direct
image of the evaluation kernel. Project the reductions
to the center. The image is bounded in dimension by
$N A_h$. Indeed, transmissions from the tails start in order
two. The product equations to first order on the center
therefore give \eqref{eq:odd}, since variation of the coefficients
adds only even products. The image of $A$ on the center
has codimension $u_0\le u$, and \cref{centralcycles} applies to a general
plane in that image. The passage to a plane of projection rank
$j$ is explained below. We also require the plane to project
injectively to the center, an open condition possible since
$\dim A_0\ge h-u\ge k$.

For $D_{\le q}$ take separately the saturated lattice
in the corresponding filtered part. Its reductions
meet the stated filtration condition, since $V_A$
is a subbundle with locally free quotient. On projection
to the center we bound the sum of the resulting
dimensions by $Nj\zeta A_h$ as follows.

\ltitle{Averaging over subspaces}
For any subspace $Z_0\subset\bigwedge^p V\otimes S_n$
and general $(k-j)$-plane in $V$ in place of $V_A$,
the sum of the dimensions of its intersections with
$\mathcal F_q\bigwedge^p V\otimes S_n$ for $0\le q<j$
is at most $j\zeta\dim Z_0$. To see this choose bases
of $V,S_n$ and a set of $\dim Z_0$ coordinates giving
an injective projection on $Z_0$. For a coordinate
$(k-j)$-plane any one of the intersection dimensions
is bounded by the number of chosen coordinates using
at most $q$ indices outside it. A coordinate using
$i$ such indices is counted $j-i$ times in the sum.
Averaging over coordinate planes gives $j-pj/k=j\zeta$
per coordinate. By upper semicontinuity the general
sum is at most this average bound.

Apply this first to a general flag of dimensions
$k-j,k$ in $A$. Its projection to the center is
a general flag in the image of $A$. Use the cycle
space in \cref{p:cycles} as $Z_0$. Then perturb the
last $j$ basis elements of the $k$-plane by adding
small multiples of independent vectors of $U$. The
smaller plane remains fixed. All upper bounds on
dimensions persist by openness and hold for general
choices with projection rank $j$.

\ltitle{The three rows at a tail}
For the kernel of this projection we need three
rows at each tail. We record the calculation also
for an unramified star, where it will be used
for torsion. In a frame for $V$ write $v$ for the
row of sections, $F_1$ for a cycle with differential
coefficients in $\bigwedge^p\CC^k$, so
$\iota_v F_1=0$ by contraction. Use $xy=t^m$ on
the stable model with $x$ on the center and $m=e$.
In the frame $dx/x=-dy/y$, expand $v$ and $F_1$
in positive powers of $x$ and positive powers of
$y$ with coefficients depending on $t$. As in
\cref{sec:cross} the constant term vanishes by the
residue condition. Denote the coefficients by
$v_{x,i},v_{y,i},F_{x,i},F_{y,i}$. Put
$\alpha=v_{x,1}(0)$, $\gamma=v_{y,1}(0)$.
Suppose the reduction of the cycle is supported on
the tails. On this tail it is determined by
$c=F_{y,1}(0)$. The tail equation gives
$\iota_\gamma c=0$. The constant Laurent coefficient
of the product in order $t^m$ gives $\iota_\alpha c=0$.
The coefficient of $x$ gives
\[
     0=\sum_{l\ge1}t^{ml}\left(\iota_{v_{x,l+1}} F_{y,l}
                              +\iota_{v_{y,l}} F_{x,l+1}\right).
\]
For $m=1$ the coefficient of $t$ forces
$\iota_{v_{x,2}(0)}c=0$. For $m=2$, use odd
coordinates at $t=0$. We have $v_{x,2}(0)=0$
and $F_{x,2}=O(t^2)$, since the central reduction
is zero, tail transmissions start at order two,
and first-order changes of the central coefficients
multiply canonical forms with second mode zero.
Thus $\iota_{v'_{x,2}(0)}c=0$ in this case.
The third row in either test together with
$\alpha,\gamma$ is independent on the full Hodge
space by \cref{star}. In the derivative test the
vanishing of the second mode at $t=0$ ensures that varying
the lift of the plane has no effect on that row.

Every such triple remains independent
on the general $V$ at the specified points.
Indeed $\alpha$ is nonzero on $A$ as shown above.
Two further independent directions on a triple are
available from the general lifts, or the plane is
unrestricted when $u\le2$.

\ltitle{The sum of the rank deficits}
For the filtered estimates we show that the sum of the
rank deficits of these triples on $A$ at a ramified
star is at most $u$. In fact any $m$
triples with $2m\le\min(a,h-1-a)$ are independent
on the full space. The elliptic rows are separate.
Write $n=h-1$ and the distinct branch images of the
marks as $p_i$ in a common affine coordinate. Test
a possible relation of the central rows on
$\prod_i(x-p_i)^2 G(x)$ with $G\in S_{n-2m}$.
The test in \cref{star} for the derivative row gives
\[
 \eta\left(G\sum_i\lambda_i
                    \prod_{j\ne i}(x-p_j)^2\right)=0 ,
\]
where the $\lambda_i$ are the coefficients of the
derivative rows up to nonzero local factors. The
polynomial multiplying $G$ is of degree at most
$2m-2<a$ and is apolar to $\eta$, so it vanishes.
Evaluation at each $p_i$ kills the corresponding
coefficient, and the remaining evaluation rows are
independent. We have $2(u+1)\le\min(a,h-1-a)$, using
$a\le(h-1)/2$, $u/h<0.107$ and $h\ge600$. For the
lower bound on $a$ use $4a\ge h-4-3u$ for $u\le37$
and $a>0.29h$ otherwise by \cref{p:prim}. Thus any collection of at
most $u+1$ triples is independent. If the deficits on
$A$ summed to more than $u$, one could choose at most
$u+1$ triples giving $u+1$ independent forms in the
annihilator of $A$. This proves the bound. Each rank
on $A$ is preserved on the general subspace $V_A$.

\ltitle{Counting the wedges}
At each tail the three contractions leave at most $\binom{2p-2}p=\theta N$ parameters.
If the rank on $V_A$ is $3-\epsilon$,
the common kernel in $V$ has dimension $2p-2$ and
its intersection with $V_A$ has codimension
$j-\epsilon$ in that kernel. Thus $\epsilon\le j$.
In an adapted basis the exterior power has a basis
of coordinate wedges. Summing the filtered dimensions
counts each wedge once for each of the $j$ outside
indices it omits. Of these, $\epsilon$ indices are
absent from every wedge and each other index is
omitted in $\binom{2p-3}p$ wedges. Thus the sum
divided by $N$ is
\[
          \epsilon\theta+(j-\epsilon)\nu_*
              =j\nu_*+\epsilon\beta/2 .
\]
Since $\epsilon\le j\le2$, the sum of the deficits
is also at most $2d$. Adding the central bounds and dividing by $N$
proves \eqref{eq:up}.
\end{proof}

\section{The degree comparison}\label{sec:degree}
We continue under the assumptions $g\ge1000$ and $b>0$. We first
compute the degree of the derived direct image of the bundle
of cycles and estimate the same degree by semistability. Their
comparison gives \eqref{eq:global} below. To make the estimate
sufficiently sharp we include contributions from torsion, which
we compute on the special fibers and their first infinitesimal
neighborhoods.

\subsection{The degree formula}
Use the covers of \cref{auxiliary}, unramified above all singular
fibers and branches, and keep the notation $f:S\to B$ for the
pulled-back family. Until we pass to the limit we use actual
degrees on the covers. The class $K$ and the bundle $E$ pull back, and
$\mu,\kappa,\delta$ are multiplied by the cover degree.
Here $\mu$ on the cover is the slope of the pulled-back
moving bundle. We will apply
\eqref{bmy} only to the original family.

Let $Z$ be the fixed divisor of evaluation from $f^*V$ and $z$
the length of the residual base scheme. Write
\[
 v=f^*c_1(V),\qquad M=\ker(f^*V\to\omega_f),\qquad
                  W=\bigwedge^p M\otimes\omega_f .
\]
The sheaves $M,W$ are locally free since a kernel presenting
a torsion-free sheaf on the regular surface is locally free.
The general smooth fiber has no base points, so $Z$ is vertical.
The rank of $W$ is $N$ and the generic rank of $f_*W$ is $ND$.
We use
\[
       \deg Rf_*W = \deg f_*W-\deg R^1 f_*W
\]
with torsion counted in the degree on the right.

\ltitle{Riemann--Roch}
The exact sequence onto the image ideal tensored with
$\omega_f(-Z)$ gives
\[
 c_1(M)=v-K+Z,\qquad c_2(M)=(K-Z)^2-v(K-Z)-z.
\]
For a bundle of rank $2p$, a fixed formal Chern
root occurs in $\binom{2p-1}{p-1}$ of the $N$ terms
of its $p$-th exterior power and a fixed pair of
roots occurs in $\binom{2p-2}{p-2}$ of them. The fractions
are $1/2$ and $1/2-\beta$, respectively.
By the splitting principle this gives
\begin{align*}
 c_1(W)/N&=(v+K+Z)/2,\\
 \operatorname{ch}_2(W)/N&=((v+Z)^2+K^2)/4-\beta c_2(M).
\end{align*}
The relative Todd class has first term $-K/2$ and
second term integrating to $r\mu$ by relative
Riemann--Roch for $\OO_S$. Consequently
\begin{align}
 \frac{\deg Rf_*W}{N}
 &=r\mu-\beta\kappa+(\beta-\tfrac14)K v+\beta z
     \notag\\
 &\quad +(2\beta-\tfrac14)K Z+(\tfrac14-\beta)Z^2
       +(\tfrac12-\beta)v Z. \label{eq:grr}
\end{align}

\ltitle{Duality and the filtration}
Write $T$ for the torsion in $R^1 f_*W$.
We have $W^\vee\otimes\omega_f=W(-Z)\otimes
f^*(\det V)^{-1}$. Both $f_*W$ and $f_*(W(-Z))$
have rank $ND$ and embed in $\bigwedge^p V\otimes E$,
by the kernel presentation and the projection formula. Intersect
each with the filtration by $\mathcal F_q$.
The graded terms of the ambient bundle are
\[
 \bigwedge^{p-q}V_A\otimes\bigwedge^q(V/V_A)\otimes E
 \qquad(0\le q\le j).
\]
They have maximum slope at most $(p+1-q)\mu$, since
$V_A\subset A$ and $V/V_A\subset U$ are subbundles,
and tensor and exterior powers of the semistable
summands are semistable in characteristic zero.
For either direct image the cumulative ranks at
$q<j$ are at most $ND_{\le q}$ by the description
on the generic fiber. Thus for either one, say
$\mathcal P$, we have
\[
       \deg\mathcal P\le (p+1-j)\mu\operatorname{rk}\mathcal P
                              +N\mu D'.
\]
Indeed each rank in the graded term $q$ gets
$j-q$ extra copies of $\mu$ beyond $(p+1-j)\mu$.

By relative duality $(R^1 f_*W/T)^\vee$ is
$f_*(W(-Z))\otimes(\det V)^{-1}$. Therefore
\begin{align}
 \deg Rf_*W/N
 &\le 2D(p+1-j)\mu+2D'\mu-D\deg V
         -\operatorname{length}(T)/N . \label{eq:dual}
\end{align}
When we combine the two estimates we will divide by the cover
degree and let the normalized degree of $V$ tend to $(k-j)\mu$
with $\mu$ in its original meaning. All the ranks are independent
of these choices.

\subsection{The fixed divisor and base scheme}
At a node with independent $\alpha,\gamma$ the
evaluation ideal on the stable model is $(x,y)$.
This follows from the expansions with zero constant
Laurent coefficient and independence of the leading
rows. For $m=1$ the residual length here is one.
For $m=2$ the pullback of this ideal to the resolution
is the exceptional ideal with coefficient one and
no residual base point. Indeed on a resolution chart
$y=xw^2,\ t=xw$ the ideal is $(x)$, with the analogous
description on the other chart. The exceptional
curve has square $-2$ and canonical intersection zero.
Separate these exceptional curves at ramified stars
from $Z$, writing $Z'$ for the remainder. They are
disjoint from $Z'$ and each contributes
$2(\beta-1/4)$ to the correction in \eqref{eq:grr}.
For the remaining vertical divisor $Z'$ we have
$(Z')^2\le0$ by Hodge index, $KZ'\ge0$ by nefness
and $v Z'=0$, so all its terms are nonnegative.

By our choice of plane, $\alpha,\gamma$ are independent
at every interior node on the stable model. We thus count
$\beta$ per unramified interior node from $z$ and
$2(\beta-1/4)$ per ramified tail from the exceptional
curves, in addition to the node terms coming from $\kappa$.

\subsection{Torsion and reductions of sections}
Let $W_0$ denote the restriction to a reduced fiber. For a local parameter $t$
on the base, put $W_i=W/(t^{i+1}W)$
near this fiber. Multiplication by $t^{i+1}$ gives the exact
sequence
\begin{equation}\label{eq:basechange}
  0\longrightarrow (f_*W)/t^{i+1}(f_*W)
    \longrightarrow H^0(W_i)
    \longrightarrow T[t^{i+1}]\longrightarrow0 ,
\end{equation}
where brackets denote the kernel of multiplication. In
particular, the image of family sections in $H^0(W_0)$ has
dimension $ND$. If the local torsion factors have lengths
$n_i$, then $h^0(W_0)-ND$ is the number of these factors.
Moreover,
\[
    \dim\operatorname{im}\big(H^0(W_1)\to H^0(W_0)\big)-ND
             =\#\{i:n_i\ge2\}.
\]
Indeed, reduction induces multiplication by $t$ from $T[t^2]$
to $T[t]$. The sum of the two excesses gives a lower bound
for the local torsion length.

\begin{lemma}\label[lemma]{unramtors}
At an unramified interior star with $d$ tails the local
length of $T$ is at least $\beta Nd$.
\end{lemma}
\begin{proof}
At each tail we obtain $\binom{2p-1}p=N/2$
independent sections of $W_0$ supported there by using
$c\in\bigwedge^p(\ker\alpha\cap\ker\gamma)$ times an
elliptic differential. To see the gluing inside $W$,
write the evaluation row locally as
$x a(x,t)+y b(y,t)$ with $a(0,0)=\alpha,b(0,0)=\gamma$.
The common kernel of the two rows is a subbundle
contained in $M$. In a local frame completing these
rows, $M$ is the direct sum of this kernel and the
free module generated in the two remaining coordinates
by $(y,-x)$. Along $x=0$ the row $a$ is constant
and $b$ is proportional to $\gamma$, by restriction
to the elliptic tail. Thus our wedge times the elliptic
differential, which has a factor $y$ in the relative
frame, vanishes at the node as a section of $W_0$.
It glues to zero on the center. This construction
applies simultaneously on the different tails.

The intersection of this space with reductions of family
sections has dimension at most $\binom{2p-2}p d=\theta N d$, by
the three-row test in \cref{subsec:restrictions} on their images in the ambient
differential space. The tail sections in question have
independent images there. Reductions of family sections
have dimension $ND$ by \eqref{eq:basechange}.
Hence $h^0(W_0)-ND\ge(N/2-\theta N)d=\beta Nd$.
\end{proof}

\begin{lemma}\label[lemma]{ramtors}
At a ramified fiber with $d$ tails we have
\begin{equation}
 \operatorname{length}(T)_{\rm local}/N\ \ge\
 (g+d)/2-D+\beta d .\label{eq:tors}
\end{equation}
\end{lemma}
\begin{proof}
First count sections on the reduced fiber. On the
center $C$ of genus $h$ the bundle $M|_C$ is the
evaluation kernel for the projected sections of $K_C$.
Indeed the plane generates $K_C$ and at each mark
the exceptional curve in $Z$ removes the simple
zero in the dualizing frame. In the resolution chart
$y=xw^2,\ t=xw$ the row divided by $x$ is
$a(x,t)+w^2 b(y,t)$, restricting to $a(x,0)$ on
the center. This kernel is the pullback of a
bundle of rank $2p$ and degree $-(h-1)$ on the sphere,
since evaluation uses polynomials of degree $h-1$.
Its $p$-th exterior power twisted by
$\OO(h-1)$ has slope $(h-1)/2$, so by
Riemann--Roch has at least $N(h+1)/2$ sections.
Pull these back and extend by zero across the marks,
using $\omega_f|_C=K_C(\text{marks})$.
Each tail supplies $N$
sections. In fact on the resolution chart
$x=yw^2,\ t=yw$ the evaluation row, after division
by $y$, is $w^2 a(x,t)+b(y,t)$, with the rows
as in the unramified calculation. This has full
rank one near the exceptional curve by independence.
On the tail $w=0$ the kernel is the constant
$2p$-plane annihilated by $\gamma$, as it is
everywhere else on the tail by elliptic evaluation.
Taking arbitrary $p$-fold wedges of this plane times
a holomorphic elliptic differential gives sections
vanishing at the mark in the relative dualizing
bundle. They extend by zero on the rest of the
reduced fiber. Thus the center and the tails
together give at least $N(h/2+d)$ sections, yielding
the first two terms of \eqref{eq:tors} by base change.

\ltitle{Extension through first order}
It remains to find enough sections lifting to $W_1$.
On each tail at least $N/2$ of our sections lift
through first order. In the local expression
$x a(x,t)+y b(y,t)$ for the evaluation row on the
stable model, use an integral coordinate $y$ on the capped
elliptic family. We may choose $x$ so that $xy=t^2$ by
absorbing an invertible factor. Then $b(y,t)=b(0,t)$
modulo $t^2$, since all transmissions have order
at least two. Work modulo $t^2$ and take
\[
  c(t)\in\bigwedge^p\big(\ker a(0,t)\cap\ker b(0,t)\big)
\]
lifting an arbitrary member of this exterior power
at $t=0$, possible by independence of the two rows.
Use $c(t)$ times the elliptic differential on the tail
and zero off the tail. In the local dualizing frame
this gives, up to sign, $y c(t)$ in the ambient
bundle. The construction glues in that bundle on
the stable model over $\CC[t]/(t^2)$ since $xy=0$ there.
It pulls back to the resolution, which is crepant.

It lies in $W$ modulo $t^2$. Indeed on the chart
$y=xw^2$, $t=xw$, the divided row is $a+w^2 b$,
and its contraction with $y c(t)$ is $y\,O(x)=0$
modulo $t^2$. On the chart $x=yw^2$, $t=yw$, the
row is $w^2a+b$, giving $yw^2 O(x)=0$ modulo $t^2$.
Both rows are surjective near the exceptional curve,
so their kernels are subbundles and the contraction
test suffices also over the nonreduced fiber. Away
from these charts the test follows immediately from
elliptic evaluation and vanishing off the tails.

The reductions thus obtained have dimension
$\binom{2p-1}p d=Nd/2$ with independent images
in the ambient bundle. Their intersection with
reductions of family sections has dimension at
most $\theta Nd$ by the three-row test. This supplies
the additional $\beta d$ in \eqref{eq:tors}.
\end{proof}

\subsection{Two inequalities on the original base}
Return to the notation of \cref{sec:setup}. Put
\[
 d_1=\frac{e_1}{g\mu},\qquad z_c=\frac{\delta_c}{g\mu},
 \qquad s=\frac{e_2}{gb},\qquad x=\frac Dg,\qquad
 \rho=\frac b\mu,\qquad \tau=\frac ug.
\]
The number $s$ is the mean number of tails per branch divided
by $g$, as in \cref{sec:compare}. We abbreviate $\sigma=3d_1+z_c$.

\begin{proposition}\label[proposition]{deginequalities}
With $j=\min(2,u)$ and $\tau_*$ as in \eqref{eq:parameters},
the degree comparison and the log surface inequality give
\begin{align}
  (12\beta-1)(1-\tau)
  &-2(\beta-\tfrac14)(k-j)(1-1/g)
                +(1-j)x+2D'/g \notag\\
  &\hspace{9mm}\ge (\tfrac12-x+5\beta s)\rho+\beta\sigma ,
       \label{eq:global}\\
  L:=8-12\tau_* &\le R\rho+\sigma,\qquad
                  R:=2+\tfrac72 s .\label{eq:surf}
\end{align}
\end{proposition}
\begin{proof}
Substitute \eqref{eq:grr} in \eqref{eq:dual}, use
$\kappa=12r\mu-\delta$, and divide by the cover degree.
As the normalized degree of $V$ tends to $(k-j)\mu$, the
normalized $Kv$ tends to $(2g-2)(k-j)\mu$. The coefficient of
$D\mu$ on the right becomes $2(p+1-j)-(k-j)=1-j$.

The following table gives the contributions on the surface
after moving the torsion term to the same side as the node and
base scheme corrections. Each entry is a lower bound before
division by $g\mu$. The torsion column uses \cref{unramtors,ramtors}.
\[
\begin{array}{l|ccc|c}
 &\beta\delta &\text{base scheme or divisor}&
       \operatorname{length}(T)/N&\text{sum}\\\hline
 \text{unramified tail} &\beta&\beta&\beta&3\beta\\
 \text{ramified tail} &2\beta&2(\beta-1/4)&1/2+\beta&5\beta\\
 \text{branch} &0&0&g/2-D&g/2-D\\
 \text{cusp node} &\beta&0&0&\beta
\end{array}
\]
The third row is counted once per branch, including smooth
branches, in addition to the second row for each of its tails.
All the remaining corrections are nonnegative. The covers are
unramified at these fibers, so after normalization each point
on the original base is counted once. Division by $g\mu$ gives
\eqref{eq:global}.

For \eqref{eq:surf} apply \eqref{bmy} to all the interior tails.
We have $\delta_f=e_1+2e_2$. Thus the coefficients of $e_1,e_2$
are $3$ and $8-9/2=7/2$, respectively. Dividing by $g\mu$, the left
side is $8-12\tau+4/g>L$ and the coefficient $2-2/g$ of
$\rho$ from the branch count is at most two.
\end{proof}

\subsection{The numerical comparison}
\begin{proof}[Conclusion of the proof of \cref{th:ramification}]
We will bound the left side of \eqref{eq:global} above by a
number $H$ and show that the coefficients on its right exceed
the corresponding coefficients in \eqref{eq:surf} after
normalizing by $H,L$.

\ltitle{The ranks}
Use \eqref{eq:Ah} and the selected entry of \eqref{eq:parameters}.
Put
\[
   M(\tau,g)=c(1-s)+c'\tau+C_0/g,\qquad
   M_*=M(\tau_*,1000).
\]
In the exceptional case of \eqref{eq:exception} use
$M(\tau,g)=c(1-s)+31.7/g$ instead, again with
$M_*=M(\tau_*,1000)$. Set
\[
 \lambda(\tau,s)=\begin{cases}
   2s & 0\le s\le0.04,\\
   \tau & 0.04<s\le0.4 .
 \end{cases}
\]
In \eqref{eq:up} we may increase $d/g$ to $s$ and
decrease $h/g$ to $1-s$ after dividing by $g$,
since $\theta>c$ and $\nu_*>\zeta c$. Hence
\[
 x\le M(\tau,g)+\theta s\le Y:=M_*+\theta s,\qquad
 \frac{D'}g\le j\zeta M(\tau,g)+j\nu_*s+\tfrac12\beta\lambda(\tau,s) .
\]

\ltitle{A uniform upper bound}
For the numerical check write $q=1/(4p-2)$. Then
\[
 \beta=\tfrac14+\tfrac q2,\quad
 \theta=\tfrac14-\tfrac q2,\quad
 \nu_*=\tfrac18-\tfrac34 q,\quad
 \zeta=\tfrac12+\frac{q}{1+4q}.
\]
In particular
\[
 c=\frac{1-3\alpha}{4}-\frac{1+\alpha}{2}q,\qquad
 c'=\begin{cases}
     17/16+7q/8&\text{first row},\\
     9/8+3q/4&\text{other rows}.
 \end{cases}
\]
Write $E_*$ for the value of $M_*$ at $q=0$.
The coefficient of $q$ in $M_*$ is negative since
$s\le0.4$ and $\tau_*\le0.061$.
Thus $4\zeta M_*\le 2M_*+4qE_*$. Put
$\tau_-=\tau_*$ except for \eqref{eq:exception},
where $\tau_-=27/1000$. Define
\begin{align*}
 C_*&=\tfrac12-x+5\beta s,\\
 H&=\tfrac32+6q-x+4\nu_* s+2M_*+4qE_*\\
  &\qquad -(12\beta-1)\tau_-+\beta\lambda(\tau_*,s)+0.53/1000 .
\end{align*}
Then \eqref{eq:global} implies
\begin{equation}\label{eq:comp}
       H\ \ge\ C_*\rho+\beta\sigma .
\end{equation}
Indeed, denoting the left side of \eqref{eq:global} by $H_0$,
we obtain
\begin{align*}
 H_0 &\le \tfrac32+(4+j)q+(1-j)x+2j\nu_*s+2j\zeta M(\tau,g)\\
     &\qquad\quad -(12\beta-1)\tau+\beta\lambda(\tau,s)+0.53/g
       \ \le\ H .
\end{align*}
Here $2(\beta-1/4)(k-j)=1/2+(2-j)q<0.53$.
The middle expression is nondecreasing in $j$ since
$\theta-2\nu_*=q$ and
\[
 q-x+2\nu_*s+2\zeta M(\tau,g)
       \ge q(1-s)+(2\zeta-1)M(\tau,g)\ge0 .
\]
At $j=2$, outside the exceptional case, it increases
with $\tau$ and $1/g$, using $4\zeta c'>12\beta-1$.
In the exceptional case use $\tau\ge27/g$. The
combined coefficient of $1/g$ after this substitution
is $4\zeta\cdot31.7-27(12\beta-1)+0.53>0$. Thus we
can use $1/1000$ as upper bound for $1/g$ also here.
The estimate on $4\zeta M_*$ now gives the last
inequality.

\needspace{34\baselineskip}
\ltitle{The two margins}
We have $L>R$ and $H>0$. Indeed $R\le3.4$, $L\ge7.268$ and
$x\le Y<1/2$ by the displayed bounds, so \eqref{eq:comp} and
$\rho>0$ give the last assertion. We check that
\begin{equation}\label{eq:margins}
             LC_*-RH>0,\qquad L\beta-H>0 .
\end{equation}
To bound the first expression below take $x=Y$, since $L>R$.
For the second take $x=0$. The two resulting
expressions are affine in $q$ for fixed $s$.
For fixed $q$, on each interval in $s$ the second is affine in $s$
and the first is concave. Indeed $R$ has positive slope and $H$
at $x=Y$ is affine of slope at least
$4\nu_*-\theta-c-q(1-3\alpha)>0$.
Thus it suffices to use the four corners for each entry,
taking the endpoints of its interval in $s$ with the
formula of that interval, and $q\in\{0,1/(4P-2)\}$.
The table gives the minima of $LC_*-RH$ and $L\beta-H$
at those corners, each multiplied by $10^4$ and rounded
down. The first three rows and three columns correspond
to \eqref{eq:parameters}. The last row gives the separate
check for \eqref{eq:exception}.
\[
\begin{array}{c|ccc}
 & [0,0.04] & [0.04,0.09] & [0.09,0.4]\\\hline
 1&(106,2457)&(392,2266)&(524,876)\\
 2&(163,2281)&(542,2110)&(197,453)\\
 3&(67,2125)&(393,1934)&(1080,486)\\
 \text{exception}&(76,2403)&-&-
\end{array}
\]
For example, the smallest first margin occurs in row three,
column one. At $\alpha=313/1000$, $\tau_*=\tau_-=61/1000$,
$C_0=8.3$, $s=0$, $q=1/398$, and $x=Y$, we find
\[
           LC_*-RH=\frac{6686367}{995000000}.
\]
The smallest second margin is $448853/9900000$, in row two,
column three at $s=2/5$, $q=1/198$, $x=0$.

Since $\rho>0$ and $\sigma\ge0$, combining \eqref{eq:comp},
\eqref{eq:margins} and \eqref{eq:surf} gives
\[
       LH\ \ge\ LC_*\rho+L\beta\sigma
            >\ H(R\rho+\sigma)\ \ge\ HL .
\]
This contradiction proves \cref{th:ramification}.
\end{proof}

\begin{proof}[Proof of \cref{main}]
Suppose a Shimura curve is generically in the smooth
Torelli locus for $g\ge1000$. Construct the family
of \cref{sec:setup}. By \cref{th:ramification}
there is no interior ramification. By
\cref{th:unram} we must then have $g\le21$,
a contradiction.
\end{proof}

\clearpage
\section{Reduction to a compact Shimura surface}\label{min}

We turn to \cref{red}. The argument below proves the required
preliminary reductions directly. For earlier reductions of the
Coleman--Oort problem see \cite{Hain,Moonen}. We return to local
notation in this and the remaining sections. In particular $S$
will denote a locally symmetric variety.

\subsection{Minimality}

Suppose a $Z$ as in \cref{red} is given. Choose a special subvariety
of least positive dimension in $Z$ meeting $\TT_g^\circ$. Use a
connected smooth locally symmetric parametrization $S=\Gamma\backslash
\mathcal D$ of it at sufficiently high symplectic level, finite over
its image and locally immersive. Denote the level by $N\ge3$ and
the dimension by $n$.
Write $G$ for the generic Mumford--Tate group on the domain. We use
the standard descriptions of special subvarieties, intersections,
and level changes as in \cite{Milne,MO}. In particular $\mathcal D$
is a closed totally geodesic subdomain of Siegel space. The
parametrization avoids any assumption that the image is smooth at
a point of self-intersection.

There is no proper positive-dimensional special subvariety of $S$.
Indeed any such subvariety has a subdomain whose rational
translate by $G(\QQ)^+$ can
be made to meet the nonempty open set lying over $\TT_g^\circ$,
giving a smaller special subvariety in $Z$. Here rational points
are dense in the real identity component. One proof uses finitely
many maximal rational tori whose Lie algebras span $\Lie G$
(take regular semisimple rational elements spanning it). Each torus
is a quotient of a quasi-trivial torus, so the closure of its
rational points contains its real identity component. Products
then give a neighborhood of the identity in the closure for $G$.
Consequently $G^\Ad$ is $\QQ$-simple. With several factors one
could vary one factor and fix special points on the others, using
the adjoint datum. Each rational simple factor contributes a
positive-dimensional domain for the generic group.

A fact used here and below is that if a rational reductive subgroup
contains the Hodge homomorphism at a point of the domain, its
connected orbit there is special, with factors acting trivially
discarded. This follows by restriction of the Shimura axioms.
The adjoint Hodge types restrict, and the Cartan involution
restricts since it stabilizes the subgroup. Equivalently one can
take the generic group on the orbit. Also, a special subdomain of
the adjoint datum lifts by taking the inverse image of its defining
group.

If $n=1$, the image is the desired Shimura curve. Assume
henceforth that $n\ge2$.

\begin{proposition}\label[proposition]{surface}
The variety $S$ is a compact surface. The inverse image $P$ of
the decomposable locus is a nonempty finite set of special points.
Every point of $P$ is a limit of smooth hyperelliptic Jacobians
on $S$.
\end{proposition}

\subsection{A special subdomain at a cusp}\label{cusp}
We first prove the compactness assertion of \cref{surface}.

Suppose $S$ is noncompact. Choose an algebraic arc tending to
the boundary in a compactification, with general point in $S$.
It leaves compact subsets of $\AAc_g[N]$ by finiteness of the
parametrization. The semistable reduction theorem and the
weight-one monodromy theorem give, after a finite base change,
unipotent monodromy with logarithm $N_0$ on rational homology $V$
and $N_0^2=0$. If $N_0=0$ the period map lifts to Siegel space on
the punctured disk. In bounded coordinates it extends across the
puncture and stays in the domain by the maximum principle applied
to linear functionals of norm one. This contradicts escape to the
boundary. Thus $N_0\ne0$, and $N_0\in\Lie G^\der(\QQ)$ by taking
the algebraic one-parameter subgroup of the unipotent element.

Use the rational Jacobson--Morozov theorem in characteristic zero
to place $N_0$ in a homomorphism
$\rho:\SL_2\longrightarrow G^\der$ over $\QQ$, with $N_0$ the
upper root vector. Only the standard and trivial representations
occur on $V$ since $N_0^2=0$. The weight $1$ and $-1$ spaces of the
diagonal torus pair perfectly under the polarization, orthogonally
to the fixed space. Choose a rational symplectic basis adapted to
them, with the highest weight space first in the first Lagrangian.
In the Siegel coordinate $Z$ the unipotent then acts by translation
by $B'=\diag(B,0)$ where $B$ is symmetric and invertible. The
diagonal torus with entries $t,t^{-1}$ acts by congruence with
$\diag(tI,I)$.

Write $q=\exp(2\pi\ii z)$ near the puncture. The lifted arc satisfies
\[
           Z(z)=zB'+Z_1(q),\qquad Z_1\text{ holomorphic at }0.
\]
To see this directly, take an integer $m>0$ clearing denominators
of $B'$ and $u\in\ZZ^g$. The bounded holomorphic function
$\exp(2\pi\ii m u^t Z(z)u)$ on the punctured disk extends with order
$m u^t B'u$ by its winding. Removing this power of $q$ and
taking a logarithm proves the assertion by polarization and also
gives $B>0$. The lower diagonal block $Z_*$ of $Z_1(0)$ has positive
definite imaginary part by the minimum principle applied to each
real quadratic value. A block of size zero can be omitted.

Now apply the torus with $t=y^{-1/2}$ to $Z(\ii y)$ and let
$y\to\infty$. The limit $\diag(\ii B,Z_*)$ belongs to
$\mathcal D$ by closedness. On the nontrivial summand it is the
usual elliptic Hodge structure with positive multiplicity form $B$.
Indeed the lower root matrix there has lower block $B^{-1}$, so
the complex structure is the standard quarter-turn in
$\rho(\SL_2(\RR))$, up to the homology convention. On the remaining
summand $\rho$ is trivial. Hence the Hodge homomorphism factors
through the rational reductive subgroup
\[
        H=\rho(\SL_2)\, C_G(\rho(\SL_2))^\circ .
\]
For the circle this follows from the two blocks, and the weight
homotheties are central. The orbit has positive dimension since the
$\SL_2$ moves the first block. If it were all of $\mathcal D$,
genericity would force $H=G$. Then $\QQ$-simplicity of $G^\Ad$,
which has the image of this split $\SL_2$ as a normal factor,
would give $n=1$. Thus the orbit is a proper positive-dimensional
special subdomain, a contradiction. This proves compactness.

\subsection{Period coordinates and a metric obstruction}\label{pneq}
We record two facts about a totally geodesic subdomain
$\mathcal D$ of Siegel space arising from a Shimura datum. At a
point of $\mathcal D$ take the graph coordinates of \cref{sec:setup},
in which the ambient domain is the open unit ball in the symmetric
matrices for the operator norm. Write $T$ for the image of the
holomorphic tangent space of $\mathcal D$ at the origin.

\begin{lemma}\label[lemma]{linearD}
Near the origin $\mathcal D$ is an open subset of $T$.
If $\dim T\ge2$, then $\mathcal D$ contains a disk
$\zeta\mapsto\zeta Q$, $|\zeta|<1$, for a symmetric partial
isometry $Q$ of rank at least two.
\end{lemma}
\begin{proof}
For $A\in T$ we have $(A\bar A)^k A\in T$ for each $k\ge0$.
Indeed the holomorphic and antiholomorphic tangent blocks are the
opposite off-diagonal Hodge pieces of $\Lie G_\CC$. Repeated
brackets of the holomorphic block with their diagonal commutator
give $2^k(A\bar A)^k A$ up to sign. Write
$A=U\diag(\sigma_i)U^t$ in a unitary basis, with $\sigma_i\ge0$.
The real geodesic with tangent $A$ has graph
\[
                 U\diag(\tanh(s\sigma_i))U^t,\qquad s\in\RR ,
\]
by exponentiating the off-diagonal blocks. For each fixed $s$
this is a linear combination of the preceding matrices, by
interpolation on the nonzero $\sigma_i^2$. The exponential map
thus gives the first assertion. If $\dim T\ge2$, some $A$ has rank
at least two, since the sum of two independent symmetric matrices
of rank one has rank two. Interpolating $1/\sigma_i$ at
$\sigma_i^2>0$ gives $Q=U\diag(1_{\sigma_i>0})U^t\in T$.
The real geodesics for $e^{\ii\theta}Q$ fill the stated disk by
completeness and total geodesy.
\end{proof}

\begin{lemma}\label[lemma]{metricdisk}
For $\dim\mathcal D\ge2$ its inclusion in Siegel space has no
holomorphic lift to Teichm\"uller space.
\end{lemma}
\begin{proof}
Restrict such a lift to the disk of \cref{linearD}. By Royden's
theorem \cite{Roy}, with the disk norm equal to $|d\zeta|$ at
zero, the Teichm\"uller norm of its tangent there is at most one.
Choose a Beltrami representative $\nu$ of norm at most one, using
weak-star compactness. In orthonormal Hodge coordinates the first
period derivative is the pairing with $\nu$ on products of
differentials. This follows by differentiating the $(0,1)$ component
of a varying holomorphic differential in the graph chart. Since two
singular values of $Q$ are one, we have orthonormal forms
$\alpha,\beta$ on the central curve with
\[
  \left|\int \nu\alpha^2\right|=\int|\alpha|^2=1,\qquad
  \left|\int \nu\beta^2\right|=\int|\beta|^2=1.
\]
We use area $\frac{\ii}{2}dz\wedge d\bar z$ in both pairings.
Equality gives constant argument for $(\alpha/\beta)^2$ almost
everywhere. The meromorphic function $\alpha/\beta$ is then
constant, a contradiction.
\end{proof}

\subsection{The hyperelliptic locus}
\begin{proof}[Conclusion of the proof of \cref{surface}]
The decomposable locus is a finite union of special subvarieties
given by polarized products. Its inverse image $P$ in $S$ is a
proper finite union of special subvarieties. By minimality $P$
is finite and consists of CM points.

Let $H_{\rm hyp}\subset S\setminus P$ denote the inverse image of
the smooth hyperelliptic Jacobians. It is closed there and affine.
Indeed the smooth hyperelliptic locus in curve moduli is a finite
quotient of $\MM_{0,2g+2}$, hence affine, and the same holds at
finite level. Its image in the smooth Jacobian locus is closed
and affine by finiteness of Torelli over that locus and descent
of affineness for finite surjective maps. Now use the
finite parametrization over a closed image. Since $S$ is projective
and $\overline{H_{\rm hyp}}\setminus H_{\rm hyp}$ is finite, every
component of $H_{\rm hyp}$ has dimension at most one. Otherwise
regular functions on that component extend to its projective
normalization across a subset of codimension at least two, which
would make them constant. If $P$ is empty, $H_{\rm hyp}$ is finite.

If $n\ge3$ or $P$ is empty, the smooth nonhyperelliptic locus
upstairs in $\mathcal D$ has complement of complex codimension at
least two. It is simply connected by general position applied to
a stratification of the complement. Over this open set there is a
lift to curve moduli at level and then to Teichm\"uller space.
Indeed the first map to be lifted through is a covering of degree
two by \cref{sec:setup}, and the Teichm\"uller covering is unramified.
The lift extends across the complement by Hartogs. To see this,
use the Stein property of Teichm\"uller space \cite{BE}, embed it
as a closed complex submanifold of affine space, and extend the
coordinates. By closedness the result takes values in that
submanifold. After adjustment of the marking, the marked period
map agrees with the prescribed inclusion, since they lift the
same level map. This contradicts \cref{metricdisk}.

Thus $n=2$ and $P\ne\varnothing$. If some $x\in P$ were outside
$\overline{H_{\rm hyp}}$, the same lifting and extension argument
on a punctured ball about $x$ would give a smooth Jacobian at $x$.
This proves the last assertion.
\end{proof}

\section{The graph at a decomposable point}\label{periods}

Fix $x\in P$. All the following local arguments take place on the
smooth source and in a flat symplectic marking. Write the unique
indecomposable polarized product at $x$ as
\[
  A_x=\prod_{i=1}^{m} A_i,\qquad
  V_i=H^0(A_i,\Omega^1)^\vee,\qquad g_i=\dim A_i,\quad m\ge2 .
\]
Each $A_i$ is the Jacobian of a fixed smooth curve $C_i$, by
compact type and Torelli. Put $T=T_xS$ and let
$L_{ij}:T\to V_i\otimes V_j$ be the off-diagonal blocks of
the differential of the period map. By \cref{linearD} we can take
straight lines in $T$ as
period arcs through $x$.

\subsection{Mixed blocks and the stable tree}\label{support}
For $v\in T\setminus\{0\}$ join $i,j$ in $\mathcal G_v$ when
$L_{ij}(v)\ne0$. Let $\mathcal G$ be the graph in a general
direction, whose edges are all pairs with $L_{ij}\ne0$.
Every $\mathcal G_v$ is connected. Otherwise the line in direction
$v$ would be block diagonal in a nontrivial partition of the
integral polarized summands at $x$. This contradicts isolation
of $x$ in $P$.

Take any arc at $x$ with leading term $t^a v$ in graph coordinates,
including any base change needed to obtain a stable lift. Give a
node of its compact-type central fiber length equal to the order
of its smoothing parameter. The positive-genus vertices of the
dual tree are labeled by the $A_i$. In comparing different arcs,
the canonical images of the components in $\PP V_i$ are independent
of the marking ambiguity by strong Torelli. The tree is spanned by
its positive-genus vertices, since each rational vertex has valency
at least three.

By the crossing formula of \cref{sec:cross}, a mixed period block
has order at least the distance between its vertices, with equality
if all intermediate vertices are rational. Indeed the unique
shortest passage gives the evaluation tensor at the endpoints
times a nonzero factor for each intervening sphere. The minimum
distance between distinct positive vertices is therefore exactly
the least order of a mixed block, namely $a$. Hence the edges of
$\mathcal G_v$ are the pairs at distance $a$, and each surviving
first tensor has rank one with factors the canonical directions
of the two attachments.

For a straight line in direction $v$ we can take $a=1$ or $2$
by the local argument of \cref{sec:setup}. That argument and the
weighted tree description of \cref{sec:necks} use only the sign of
the lift and the linearity of the period arc. They apply to any
such line, regardless of the singular values of its tangent.
Consequently $\mathcal G_v$ is obtained from a tree by keeping the
edges between positive vertices and replacing each rational vertex
and its incident edges by the complete graph on its neighbors.
Rational vertices are pairwise nonadjacent. In particular we have
the following properties.
\begin{enumerate}
\item Every edge belongs to a unique maximal clique, and each cycle
lies in such a clique. A clique of size at least three comes from
one rational component.
\item Every connected spanning subgraph induces a connected subgraph
on each maximal clique. Indeed replacing the edges of each maximal clique by a star with
one new central vertex recovers a subdivision of the original tree.
\end{enumerate}
We use these properties for $\mathcal G$ by taking a general line.
In particular, each $\mathcal G_v$, being a connected spanning
subgraph of $\mathcal G$, is connected on every maximal clique
of $\mathcal G$.

For every edge of $\mathcal G$, $\PP(\operatorname{im} L_{ij})$ lies in the
Segre product of the fixed canonical images, by the calculation
in general directions and closedness. A linear space in this
product lies in a ruling, since adding two simple tensors with
both pairs of factors independent gives rank two. The canonical
images are points or curves. Thus $\rk L_{ij}\le 2$, and rank
two forces a varying end of genus two. Here $\rk L_{ij}$ denotes the dimension of the image
of the linear map. Each nonzero value has tensor rank one.

\subsection{Specializing directions and bounding the cliques}\label{four}

By \cref{surface} and algebraic curve selection, there is an arc
through $x$ with general point a smooth hyperelliptic Jacobian.
On this arc the involution of the smooth curves extends on the
stable model after base change. It induces $-1$ on homology.
Thus it fixes all positive vertices, hence the whole tree and every
attaching point. On a rational component it would fix at least
three points and be the identity. At the interface with a
positive-genus component the two local multipliers would be
$1,-1$. Such a node cannot smooth over an invariant base, since
the smoothing line has character $-1$ (average a defining
function of the node divisor to make it anti-invariant). This
also works for an elliptic component with a fixed attachment.
Thus there are no rational components. Each component of genus
at least two is hyperelliptic with Weierstrass attachments.
The shortest pairs are adjacent in this tree, and connectivity
forces the graph in this direction to be the entire tree.

Now suppose that $\mathcal G$ has a maximal clique $K$ with
at least three vertices. A general straight line must have $a=2$,
so the attaching points on each component of genus at least two
are Weierstrass points. In particular, for a given $i\in K$, the
lines on the $i$ side of the tensors for $ij$, $j\in K\setminus\{i\}$,
coincide, since the mark toward the rational component is the same.
This common line is independent of the general direction, since
it takes values in a finite set. This holds also for an elliptic
vertex, where the space itself has dimension one. It follows that
\begin{equation}\label{lines}
       L_{ij}(v)=\ell_{ij}(v) u_i\otimes u_j
       \qquad(i,j\in K,\ i\ne j)
\end{equation}
with fixed nonzero $u_i\in V_i$ and nonzero linear forms $\ell_{ij}$.

\begin{lemma}\label[lemma]{triangles}
Every clique of $\mathcal G$ has at most three vertices.
\end{lemma}
\begin{proof}
Suppose $|K|\ge4$. For a general line the central rational
component of $K$ is joined to its neighbors by edges of length
one. Writing $z_i$ for its distinct attachments in an affine
coordinate, the period formula gives
\[
             \ell_{ij}(v)=c_i c_j/(z_i-z_j)^2
\]
after absorbing common and endpoint scalars into $c_i\ne0$.
A scalar on $v$ also has no effect on this assertion.

For four vertices let $Q_1,Q_2,Q_3$ be the three quadratic
forms obtained by multiplying the $\ell$'s on opposite edges.
The relation on the three products of differences of four
numbers gives
\begin{equation}\label{plucker}
          \frac{\pm1}{\sqrt{Q_1}}+
          \frac{\pm1}{\sqrt{Q_2}}+
          \frac{\pm1}{\sqrt{Q_3}}=0.
\end{equation}
It holds with some signs over the function field after adjoining
square roots. Indeed the product over all signs vanishes on a
dense set and is rational. The three terms are eigenvectors
under the multiquadratic Galois group. Each character must occur
at least twice, so the three square classes agree. By unique
factorization the three unordered pairs of projective linear
factors agree if one pair has distinct members. If all three
quadratics are squares up to constants, any linear factor
occurring in just one of these squares would give an uncanceled
pole in \eqref{plucker}. Thus again the three pairs agree.

Color the edges of $K$ by the projective class of $\ell_{ij}$.
For any one color its indicator $d_{ij}$ has equal opposite
sums on each quadruple. Hence $d_{ij}=a_i+a_j$, since
$(d_{ij}+d_{ik}-d_{jk})/2$ is independent of the auxiliary
pair $j,k$. If some $a_i>a_j$, then $a_i-a_j=1$ by comparison
with any third vertex, and every other $a_k$ equals the same
$c$, with $a_i=1-c$ and $a_j=-c$. There are at least two such
other vertices, so $2c=0$ or $1$. Thus every nonconstant
color class is a star or its complement. In either case some
vertex has all incident edges of the same color. Indeed if
one class is a complement, the other classes partition a star,
and no proper nonempty subset of it is a star or a star
complement on at least four vertices. The same conclusion holds
for a constant coloring. Killing that color contradicts
connectivity on $K$. This proves the lemma.
\end{proof}

\begin{lemma}\label[lemma]{small}
At least one $g_i$ is at most two.
\end{lemma}
\begin{proof}
If all $g_i\ge2$, a triangle would have a vertex with two
surviving edges in the hyperelliptic direction by connectivity
inside the triangle. Their evaluation lines agree by
\eqref{lines}. This is impossible for distinct Weierstrass
attachments since a hyperelliptic canonical map separates
Weierstrass points. We have a tree. Every edge survives in every
direction, so its linear map has rank two and therefore it has
an end of genus two.
\end{proof}

\section{The ball and the weights of the CM torus}\label{ball}

There are two Hermitian symmetric domains of complex dimension
two, the ball and the bidisk. In this section assume the domain
is the ball. We use the usual classification of forms of type
$A_2$ as in \cite{Deligne,MT}. The adjoint group is
$\Res_{F/\QQ}H$ over a totally real field $F$, with a unique
noncompact real place $v_0$ of signature $(2,1)$. Indeed a complex place would give a noncompact real
factor with no Hermitian domain. The local forms at the real
places are all outer, so the quadratic extension $K/F$ defining
the unitary group is CM. For a Hermitian
form on $K^3$, choose a $K$-rational line positive at $v_0$ by
approximation. Its orthogonal plane has signature $(1,1)$ at
that place. The stabilizer gives a proper special disk, since
a Hodge line in the plane gives a Hodge homomorphism in the
stabilizer. This contradicts minimality. It remains to treat
the form becoming $\PGL_1(\Delta)$ over $K$, with $\Delta$ a
central division algebra of degree three.

\subsection{A small Galois orbit}
Take the weight-one representation $V$ in cohomology and split it
orthogonally into the $G^\der$-invariants and the sum $V_{\rm mov}$
of the nontrivial isotypic summands. This splitting is rational.
The projection of $H^1(A_i,\QQ)$ to $V_{\rm mov}$ is nonzero for
every $i$. Otherwise the polarized projector onto that factor
would be Hodge throughout the domain since the invariant part
has constant Hodge structure. It preserves the integral lattice
at $x$ and hence in a flat neighborhood. This splits a genuine
polarized product nearby, contradicting isolation.

Let $M=\MT(x)$ be the rational Mumford--Tate torus at the CM
point, $T_0$ a maximal rational torus of $G$ containing $M$, and
$\mu$ the Hodge cocharacter with weights $0,1$. Use additive
notation for characters. For the factor in \cref{small}, the
nonzero projected subspace is an $M$-module over $\QQ$ of
dimension at most four. The Galois permutation group of its
distinct $M$-weights is a $2$-group. To see this, on weight one
complex conjugation sends $\chi$ to $\nu-\chi$, with $\nu$
the rational similitude character. Indeed $M(\RR)$ centralizes
the complex structure of $x$ and acts by similitudes of the
positive Hodge metric. Thus $|\chi|^2=\nu$ on the identity
component, which is Zariski dense. The conjugation permutation
is fixed-point-free by the Hodge labels, and commutes with
Galois by the formula. Its centralizer on two or four letters
has order two or eight.

Choose one such weight $\chi$ and a $T_0$-weight $\lambda$ of an
absolutely irreducible constituent in $V_{{\rm mov},\CC}$
restricting to it. This is possible even if the projected
subspace is not $T_0$-stable, by decomposing its $M$-weight space
in the ambient representation. Conjugate the two weights
simultaneously so that a nontrivial derived factor of the
constituent is at $v_0$. This retains the small Galois set of
restrictions.

\subsection{An element of three-power order}
The adjoint component of $\mu$ is trivial at the compact places.
At $v_0$ its lift in the rational cocharacter space has exponents
$\pm(2/3,-1/3,-1/3)$ in $\SL_3$, in an appropriate ordering.
An irreducible of highest weight $a\omega_1+b\omega_2$ has
width $a+b$ under this cocharacter, by the two extremal
permutations of $(a+b,b,0)$. Thus the active factor is standard
or dual. In either orientation the three local weights have
two equal Hodge labels and a third different one. This pattern
is the same for every constituent of the same orientation.
The center can only shift all three together and the labels
must be $0,1$.

The projection of $T_0$ to the adjoint group is a maximal torus.
Over $K$ its local factor is associated with a cubic field
$L\subset\Delta$. Indeed the centralizer algebra of the lifted
torus with scalars is \'etale of degree three, and division forces
a field. The three standard weights on the simply connected
cover correspond to the three embeddings of $L/K$, and the
dual weights are their negatives. Fix an embedding of $K$
extending $v_0$. In a finite Galois splitting field containing
the normal closures, the subgroup fixing this copy of $K$
acts transitively on the three embeddings, preserving orientation.
It contains an element $\sigma$ of $3$-power order inducing a
three-cycle (take the $3$-part of any lift of a three-cycle).
But $\lambda,\sigma\lambda,\sigma^2\lambda$ have the same
restriction to $M$ by the $2$-group observation. They must pair
equally with $\mu$, whereas their three local weights give both
Hodge labels. This excludes the ball.

\section{The bidisk and the exclusion of triangles}\label{cliques}

Now $\mathcal D$ is a bidisk. Its $\QQ$-simple adjoint group
is $\Res_{F/\QQ}\PGL_1(D)$, for a quaternion algebra $D$ over
a totally real field $F$ split at exactly two real places.
This uses the classification of forms of $A_1$. Compactness
forces $D$ to be division. Write $d=[F:\QQ]\ge2$.

In orthonormal Hodge coordinates let $A,B$ be the symmetric
tangent matrices of the two disk axes. Then
\begin{equation}\label{ab}
                     A\bar B=B\bar A=0.
\end{equation}
Indeed the corresponding holomorphic and opposite antiholomorphic
root operators in different factors commute. In the weight-one
Hodge decomposition they are in opposite off-diagonal blocks,
so each product vanishes.

\subsection{Conjugacy of the two axes}\label{conjugacy}

Put $H=H^1(A_x,\QQ)$, $H_i=H^1(A_i,\QQ)$, and write $p_i$
for the rational projector to $H_i$. All $p_i$ commute
with $M=\MT(x)$ since they are Hodge endomorphisms.
We identify $H_{i,\CC}=V_i\oplus\bar V_i$ by the polarization.
Holomorphic tangent operators map the barred summands into
the unbarred ones and kill the latter.

Choose a maximal rational torus in the adjoint group containing
the image of $M$. At each split real place its local factor
is the compact centralizer of the Hodge circle. At the other
places it is compact as well. A maximal torus of $\PGL_1(D)$
comes from a quadratic maximal subfield over $F$, here a CM
field. The roots for the rational restriction of scalars are
indexed by the $2d$ embeddings of that field. Each embedding
over a place gives one of the two opposite ratios of characters.
Thus the roots form one Galois orbit. This may also be seen by
splitting the field and the quaternion algebra simultaneously.

Identify the adjoint Lie algebra with that of the derived
group. In each root line choose an algebraic generator $X_e$.
The two holomorphic axes correspond to two such generators
up to scalar, by the description of the torus at the split
places. Their matrices in the nonzero Hodge block are $A,B$.
The antiholomorphic roots give the conjugate operators up to
scalar. The following three consequences are used twice, first for a
triangle and then at a genus-two leaf.
\begin{enumerate}
\item For any $i,j$, including $i=j$, rationality of the
projectors gives
\begin{equation}\label{equal}
       \rk A_{ij}=\rk B_{ij}=\rk(p_i X_e p_j)
                        \qquad\text{for every root }e .
\end{equation}
The right side is computed on all of $H_\CC$. Galois need
not preserve the Hodge decomposition. In particular every
edge is present in both axes.
\item If $M$ acts by scalars on $V_i$ and $A_{ii}\ne0$, then
$d=2$. Indeed at any compact place the root operator has
Hodge type $(0,0)$, so $p_i X_e p_i$ preserves $V_i$ and $\bar V_i$.
It would commute with $M$, which acts by scalars on both.
Its conjugation character on $M$ is nontrivial, being Galois
conjugate to that of a split holomorphic root, nontrivial
already on the Hodge circle. Thus it would be zero, contrary
to \eqref{equal}.
\item If $d=2$, a rational submodule of $H$ for the derived
Lie algebra with nonzero action has dimension at least eight.
Over $\CC$ each nontrivial irreducible is standard on one
split factor and trivial on the other. Indeed highest weight
$k$ contributes width $k$ for the Hodge cocharacter, and
the widths add whereas the total width is at most one.
On the sum of the nontrivial isotypic components let $F$
act on each by the embedding for the acting place. This
descends by Galois equivariance. The trace-zero quaternions
give the Lie algebra over $F$. Extend their action to $D$
by the $F$-action on scalars. This is an associative unital
action as can be checked after splitting, where it is ordinary
matrix multiplication on each standard representation. A
nonzero module over the division algebra $D$ has rational
dimension at least $\dim_\QQ D=8$.
\end{enumerate}

\subsection{A triangle gives an invariant space of dimension six}

\begin{proposition}\label[proposition]{graphistree}
In the bidisk case $\mathcal G$ is a tree.
\end{proposition}
\begin{proof}
By \cref{triangles} and the description of cycles in
\cref{support}, we need only exclude triangles.
Suppose a maximal clique
is a triangle $K$. In the hyperelliptic direction at least
two edges of $K$ survive. Their common endpoint must be
elliptic, since the two attachments have the same canonical
image by \eqref{lines}. Call that vertex $1$.
Put
\[
               U_K=\bigoplus_{i\in K}\CC u_i,\qquad
               N_\CC=U_K\oplus\bar U_K ,
\]
using unit vectors in \eqref{lines}. We claim that $A,B$
send $\bar U_K$ to $U_K$.

In fact each edge belongs to just one maximal clique by
\cref{support}. A vertex outside $K$ is adjacent
to at most one member of $K$. For $i\ne j$ in $K$, project
the $ij$ block of $A\bar B=0$ on the left modulo $\CC u_i$.
Only $A_{ii}\bar B_{ij}$ can contribute, since every common
neighbor lies in the triangle and \eqref{lines} applies.
Now $B_{ij}$ is a nonzero multiple of $u_i u_j^t$ by
\eqref{equal}. This proves $A_{ii}\bar u_i\in\CC u_i$.
For $k$ outside the triangle adjacent to $i$, the only
path of length two from $k$ to $j$ passes through $i$.
Indeed any other such path together with $ki,ij$
would give a cycle outside a single clique. The $kj$ block thus gives $A_{ki}\bar B_{ij}=0$,
so $A_{ki}\bar u_i=0$. The same proof with $A,B$
interchanged proves the claim.

The two restricted symmetric matrices of size three still
satisfy $A|_{\bar U_K}\bar B|_{U_K}=0$. If $A_{11}=0$ then
$B_{11}=0$ by \eqref{equal}. Each restricted matrix would
have rank at least two by its principal minor at $1$ and
any other triangle vertex. This is impossible for two
size-three maps with zero product. Thus $A_{11}\ne0$.
Since $V_1$ is one-dimensional, the second consequence above
gives $d=2$.

All roots are now accounted for by the two axes and their
conjugates. It follows that
\[
       N_\CC=\sum_{\substack{i,j\in K,\ i\ne j\\e\text{ a root}}}
                                      p_i X_e p_j H_\CC .
\]
This expression descends to $\QQ$, since Galois permutes
the root lines. The claim and its conjugate show invariance
under the four root operators, hence under the derived Lie
algebra they generate. Its action is nonzero on this
six-dimensional space, contradicting the third consequence.
\end{proof}

\section{The genus-two vertices of the bidisk graph}\label{tree}

Each edge must survive for every nonzero $v$, so it has rank
two and varies at a unique genus-two end. Orient the edge
from that end to the other. We need the following consequence
of having an entire surface of deformations.

\begin{lemma}\label[lemma]{attachments}
For any vertex $i$ with outgoing edges $ij$, there is a smooth
projective curve $E$ and isomorphisms $s_j:E\to C_i$, one per
outgoing edge. Their graphs are pairwise disjoint. The projective
isomorphisms $\alpha_j:\PP(T)\to\PP V_i$ from the varying
factors of $L_{ij}$ satisfy
\[
           \varphi_i s_j=\alpha_j\pi
\]
for a single map $\pi:E\to\PP(T)$ of degree two, where
$\varphi_i$ is the canonical map of $C_i$.
\end{lemma}

\begin{proof}
Fix $i$ and use a common identification of its component with
$C=C_i$ on each straight period arc at $x$. An edge $ij$ with
varying end at $i$ determines the projective isomorphism
$\alpha_j$ by the rank-two calculation in \cref{support}.
Every such arc has graph $\mathcal G$, since the graph is a tree
and all directions give connected spanning subgraphs. There are
no rational vertices.

Write $\mathcal B$ for the symmetric bidifferential of
\cref{sec:cross} on $C$, normalized by zero projection to
$H^{1,0}(C)$. If $p_j,p_k$ are the marks toward two different
neighbors, then
\[
                        \mathcal B(p_j,p_k)=0 .
\]
Indeed the $jk$ block vanishes identically along the straight
line. Its coefficient in order $2a$ is a nonzero multiple of
the evaluation tensor times this bidifferential, by the unique
path through $i$. The normalization is intrinsic to the polarized
Hodge decomposition, so the equation holds on the fixed $C$.
The zero locus of $\mathcal B$ in $C\times C$ is closed and avoids
the diagonal, since its double-pole coefficient is nonzero
everywhere on the diagonal.

Put $\pi_j=\alpha_j^{-1}\varphi_i:C\to\PP(T)$. All these maps
have degree two. In the fiber product of the $\pi_j$ impose
the preceding closed condition for every pair of indices.
There is a point over every direction by the arc calculation.
Take an irreducible component dominating $\PP(T)$ and normalize
it to obtain $E$. Each pairwise projection of $E$ into the fiber product
$C\times_{\PP(T)} C$ formed with $\pi_j,\pi_k$ avoids
the diagonal of $C\times C$. The full pairwise
fiber product meets the diagonal, since
$\alpha_k\alpha_j^{-1}$ has a fixed point on $\PP V_i$.
The fiber product is finite flat over $\PP(T)$, so all of its
components dominate the line. The image of $E$ is a closed
curve in this fiber product missing at least one of its points.
The fiber product is therefore reducible.

Two quadratic extensions of the same function field have
reducible tensor product precisely when they coincide in an
algebraic closure. Thus the function field of $E$, generated
by the fields of the factors, is this single quadratic extension.
The same is immediate for one outgoing edge. The projections
$s_j:E\to C$ have degree one and hence are isomorphisms. Their
graphs are disjoint by construction.
\end{proof}

\begin{lemma}\label[lemma]{free}
A fixed-point-free automorphism of a genus-two curve has
projective order three on the canonical line. For a given
such projective automorphism there is just one fixed-point-free
lift.
\end{lemma}
\begin{proof}
The reduced automorphism cannot be the identity, since the
hyperelliptic involution fixes the Weierstrass points. It has
two fixed points on the line and none among the six branch
points. All other orbits have size its order, which must thus
be $2,3$ or $6$. In order two use $z\mapsto-z$ and an equation
$y^2=\prod_{h=1}^3(z^2-c_h)$. Both lifts have order two, and
Riemann--Hurwitz forbids a free involution in genus two.
In order six write $y^2=z^6-c$. The lift preserving $y$ fixes
the points at zero and the one negating $y$ fixes the points
at infinity, as seen on $y/z^3$. In order three the lift of
order three fixes each point over the two fixed values since
it acts on each two-element fiber. The other lift exchanges
the points in both fibers and is free.
\end{proof}

\subsection{A source of the oriented tree}\label{source}

The oriented tree has a source $i$. Its component has genus
two. Set $U=H^1(C_i,\QQ)$, $W=U^\perp$ inside rational
cohomology at the CM point. Use the same letters with a
subscript on matrices to denote their diagonal blocks.
The $U$-side of a mixed block in orthonormal coordinates
is in the two-dimensional space $V_i$. All
projections used here are projections of rational Hodge
structures.

We will use a two-dimensional matrix observation. If a pair
of symmetric $2\times2$ matrices $A_U,B_U$ with equal ranks
satisfies
\begin{equation}\label{nonorth}
             A_U\bar B_U=\lambda a\bar b^t\ne0 ,
\end{equation}
then both have rank one. Indeed their ranks are positive and
cannot both be two. Their image lines are $\CC a,\CC b$,
respectively, by taking also the adjoint product. Symmetry
then makes them nonzero multiples of $aa^t,bb^t$ and
\eqref{nonorth} implies $\langle a,b\rangle\ne0$.

\subsection{A source of degree at least two}\label{many}

Write the mixed blocks to a neighbor $j$ in the form
$a_j w_j^t,b_j w_j^t$ for $A,B$ respectively, with $w_j$
a unit vector in the neighbor. The linear map $T_j:T\to V_i$
sending $A,B$ to $a_j,b_j$ is an isomorphism lifting
$\alpha_j$, where we identify the disk axes with their
tangent vectors. The $w_j$ for distinct neighbors are
orthogonal. Suppose there are at least two neighbors,
and number one of them $1$. Put $a=a_1$, $b=b_1$.
By \cref{attachments,free}, for $j\ne1$,
\[
 T_j=c_j R_j T_1,\qquad c_j\ne0,
\]
where $R_j$ is the unitary action on $V_i$ induced by
$s_js_1^{-1}$. Its projective order is three.

For any distinct neighbors $j,k$, the only possible term
in the $jk$ block of $A\bar B$ goes through $i$.
Equation \eqref{ab} gives
$\langle a_j,b_k\rangle=\langle b_j,a_k\rangle=0$.
In particular $R_j b\perp a$ and $R_j a\perp b$ for
$j\ne1$. By unitarity $R_j^2 a\perp R_j b$, so $R_j^2 a$
is proportional to $a$, and similarly for $b$.
As the projective order is three, $a,b$ are distinct
eigenlines of each $R_j$, and $a\perp b$. The projective
actions are all diagonal in that pair of lines and their
eigenvalue ratios belong to the cube roots of unity.
Two neighbors cannot give the same projective action,
since the quotient of their lifts would fix a point.
Three neighbors would require the two inverse generators
of the reduced cyclic group of order three. Writing $h$
for an order-three lift and $\iota$ for the involution,
the two free lifts are $\iota h,\iota h^2$. Their quotient
has fixed points, contrary to disjointness. Thus there are
exactly two neighbors.

Let $\lambda,\mu$ be the eigenvalues of $R_2$ on $a,b$.
The total mixed blocks from the neighbors to the source
are $a w_A^t,b w_B^t$ with
\[
     w_A=w_1+c_2\lambda w_2,\qquad
     w_B=w_1+c_2\mu w_2.
\]
Their Hermitian product $w_A^t\bar w_B=1+|c_2|^2\lambda\bar\mu$
is nonzero since $\lambda\bar\mu$ is a primitive cube root.
The $UU$ block of \eqref{ab} now gives
$A_U\bar B_U=-(w_A^t\bar w_B)a\bar b^t\ne0$.
By \eqref{equal} and the observation at \eqref{nonorth} this contradicts
$a\perp b$.

\subsection{A genus-two leaf}\label{one}

At a source with one neighbor,
the two mixed blocks are $a w^t,b w^t$, with $a,b$ independent
and $\|w\|=1$. Now
\[
                   A_U\bar B_U=-a\bar b^t.
\]
By \eqref{equal} and the observation at \eqref{nonorth} the two lines are the
images of $A_U,B_U$, and they are nonorthogonal.

Each line is $M$-stable, since each projected root operator is
an eigenvector for conjugation by $M$ and $p_U$ commutes with
$M$. The action of $M(\RR)$ on $V_i$ is unitary up to a common
positive scale. Nonorthogonal eigenlines must carry the same
character, as one sees by pairing their eigenvectors. Because
they span $V_i$, the action is scalar there. Hence $d=2$
by the second consequence in \cref{conjugacy}.

There are now only the two holomorphic and the two
antiholomorphic roots. The space
\[
         N_\CC=U_\CC+\sum_e X_e U_\CC
              =U_\CC+\CC w+\CC\bar w
\]
is defined over $\QQ$ by Galois stability, and has dimension
six. It is invariant under the derived Lie algebra. Indeed
the holomorphic operators kill $w$. The first holomorphic
operator sends $\bar w$ into $N_\CC$ by commuting with the
second antiholomorphic operator. Explicitly choose $u\in U_\CC$
in the Hodge summand killed by the first holomorphic operator
on which the second antiholomorphic operator has a nonzero
$\bar w$ component. Apply the first operator to that image.
The result is zero by commutation, and the contribution from
its $U_\CC$ component is in $N_\CC$. The other cases follow
by interchanging the axes and conjugating. The root operators
and their brackets generate the Lie algebra.

The mixed blocks give nonzero action on this rational
six-dimensional submodule, again contradicting the third
consequence in \cref{conjugacy}.

\begin{proof}[Conclusion of the proof of \cref{red}]
Every orientation of a finite tree has a source. The two contradictions
exclude the bidisk, the last possible domain with $n\ge2$.
Thus the minimal special subvariety has dimension one, as required.
\end{proof}


\end{document}